\documentclass[a4paper,11pt,reqno]{amsart}
\usepackage{amsthm, mathrsfs,amssymb,amsmath,}
\usepackage{enumerate}
\usepackage{mathtools}
\makeatletter
\@namedef{subjclassname@2010}{%
	\textup{2010} Mathematics Subject Classification}
\makeatother

\usepackage{hyperref}
\usepackage[normalem]{ulem}
\usepackage{comment}
\allowdisplaybreaks
\numberwithin{equation}{section}

\usepackage{graphicx}
\usepackage{enumitem}

\newtheorem{theorem}{Theorem}[section]
\newtheorem{lemma}[theorem]{Lemma}
\usepackage{xcolor}

\theoremstyle{definition}

\newtheorem{example}[theorem]{Example}
\newtheorem{proposition}[theorem]{Proposition}

\theoremstyle{remark}
\newtheorem{remark}[theorem]{Remark}

\numberwithin{equation}{section}

\def\bit{\begin{itemize}}
\def\eit{\end{itemize}}

\makeatletter
\providecommand*{\cupdot}{%
  \mathbin{%
    \mathpalette\@cupdot{}%
  }%
}
\newcommand*{\@cupdot}[2]{%
  \ooalign{%
    $\m@th#1\cup$\cr
    \sbox0{$#1\cup$}%
    \dimen@=\ht0 %
    \sbox0{$\m@th#1\cdot$}%
    \advance\dimen@ by -\ht0 %
    \dimen@=.5\dimen@
    \hidewidth\raise\dimen@\box0\hidewidth
  }%
}

\providecommand*{\bigcupdot}{%
  \mathop{%
    \vphantom{\bigcup}%
    \mathpalette\@bigcupdot{}%
  }%
}
\newcommand*{\@bigcupdot}[2]{%
  \ooalign{%
    $\m@th#1\bigcup$\cr
    \sbox0{$#1\bigcup$}%
    \dimen@=\ht0 %
    \advance\dimen@ by -\dp0 %
    \sbox0{\scalebox{2}{$\m@th#1\cdot$}}%
    \advance\dimen@ by -\ht0 %
    \dimen@=.5\dimen@
    \hidewidth\raise\dimen@\box0\hidewidth
  }%
}
\makeatother

\def\F{{\mathcal F}}
\def\what{\widehat}

\def\Int{{\rm int}}

\def\diam{{\rm diam}}
\def\dist{{\rm dist}}
\def\supp{{\rm supp}}

\def\Dh{\dim_{\rm H}}

\def\wtil{\widetilde}
\def\half{\frac{1}{2}}

\newcommand{\lam}{\lambda}
\def\Lam{\Lambda}
\newcommand{\gam}{\gamma}
\newcommand{\om}{\omega}

\def\Om{\Omega}

\newcommand{\sig}{\sigma}

\def\bbe{{\bf e}}

\newcommand{\R}{{\mathbb R}}

\newcommand{\C}{{\mathbb C}}
\def\D{{\mathbb D}}
\def\N{{\mathbb N}}

\def\bp{{\bf p}}

\def\wt{\widetilde}

\def\Lk{{\mathcal L}}

\def\Ck{{\mathcal C}}

\def\bv{{\mathbf v}}

\def\be{\begin{equation}}
\def\ee{\end{equation}}
\newcommand{\Ek}{{\mathcal E}}
\newcommand{\Fk}{{\mathcal F}}

\newcommand{\eps}{{\varepsilon}}

\def\ov{\overline}

\def\a{a}

\def\ve1{\vec{1}}

\def\Ak{{\mathcal A}}

\def\re{{\rm Re}}
\def\im{{\rm Im}}

\def\beq{\begin{equation}}
\def\eeq{\end{equation}}

\def\lam{\lambda}

\def\shalf{{\textstyle{\half}}}
\def\squart{{\textstyle{\frac{1}{4}}}}

\def\blam{\lambda}

\begin{document}
	
	\title[Parametrized Holomorphic IFS: absolute continuity]{Absolute Continuity of Measures Generated by Parametrized Holomorphic IFS}
	
	\author{Subhash Chandra}
	\address{Department of Mathematics, Bar-Ilan University, 5290002 Ramat-Gan, Israel}
	\email{sahusubhash77@gmail.com}
	\author{Boris Solomyak}
	\address{Department of Mathematics, Bar-Ilan University, 5290002 Ramat-Gan, Israel}
	\email{bsolom3@gmail.com}


\thanks{The research of both authors was supported by the Israel Science Foundation grant \#1647/23.}
	
	\begin{abstract} 
	In this paper, we consider families of conformal hyperbolic iterated function systems (IFS) in the complex plane, with a holomorphic dependence on  complex  parameters, and the corresponding family of push-forward Gibbs measures, where the measure in the symbolic space depends on the parameters. Assuming the  transversality condition in the complex  $d$-dimensional parameter domain and H\"older continuous dependence of the measures on the parameters, we obtain almost sure absolute continuity, with an $L^2$-density, in the overcritical parameter region. Among the applications that we consider are natural measures for parametrized families of IFS of M\"obius functions. We build on the work of B\'ar\'any, Simon,  Solomyak, and \'Spiewak \cite{BSSS,BSSS2}, devoted to a similar problem  for hyperbolic families of IFS on the real line. The treatment of families of holomorphic IFS in the complex plane requires many new elements, including a delicate treatment of complex parameter zeros under the assumption of transversality.
	
		\end{abstract}
	\maketitle
	\tableofcontents

  \thispagestyle{empty}

\section{Introduction}

Let $\mathcal{A}=\{1,\ldots,m\}$ and let $\mathcal{I}=\{f_j\}_{j\in\mathcal{A}}$ be a finite family of 
contractions on a nonempty complete metric space $(X,d)$, mapping $X$ into itself. We call the set $\mathcal{I}$ an
iterated function system (IFS) on $X$. By \cite{JEH}, it is well known that there exists a unique non-empty compact set $\Lambda\subseteq X$ which is invariant with respect to the IFS, that is, $\Lambda=\bigcup_{j\in\mathcal{A}}f_j(\Lambda).$
We call the set $\Lambda$ the \textit{attractor} of the IFS.

The paper belongs to the general area of IFS with overlaps, more specifically,
it addresses the question of ``typical'' absolute continuity of invariant/stationary measures in parametrized families.

Spectacular progress has been achieved in the problem of computing the dimension of self-similar, self-affine, and self-conformal measures corresponding to
IFS with overlaps, since the breakthrough work of Hochman \cite{MH}, who introduced multiscale 
entropy techniques and tools of additive combinatorics into the field. We do not review the entire
 body of literature on this topic, which is huge.
Since the 1990's, a central open problem in the field has
been the {\em Exact Overlaps Conjecture} for self-similar sets and measures on the real line;
one of Hochman's amazing
 results has been the confirmation of the conjecture under the assumption of ``exponential separation'' (see \cite{MH} for
the definitions and the statements), which holds, e.g., when all the IFS have algebraic parameters.
In a series of papers by  Varj\'{u} \cite{PV}, Rapaport-Varj\'{u} \cite{ARPV24}, and Rapaport \cite{AR26}, the conjecture 
was verified in greater generality.  
It has recently been 
 verified completely, with the help of AI, see \cite{AIexact} and Kittle-Kogler \cite{SKCK}. 

In the last few years multiscale techniques started to be developed for some classes of non-linear systems as well. Hochman-Solomyak
\cite{MHBS17} showed that the formula for the Hausdorff dimension holds for the Furstenberg measure of a random walk on the projective
line under the exponential separation; a claim which can be interpreted as referring to a stationary measure of an IFS comprised of
linear-fractional transformations on $\R$.
Rapaport \cite{AR24} computed
the dimension of self-conformal measures for real-analytic IFS on the line, under an analog of the exponential separation condition, together with some
natural necessary assumptions. B\'ar\'any, Kolossv\'{a}ry, and Troscheit \cite{BBIKST} showed that exponentially separated
real-analytic IFS on the line are ``generic," using a notion of ``dual IFS'' which they introduced. (Troscheit \cite{Tro_2612} points out that 
the exact overlap conjecture does fails for $\Ck^{1+\alpha}$ smooth hyperbolic IFS on the line) 
And finally, there were extensions to the complex plane: by Ren-Rapaport \cite{RR} for IFS of M\"obius transformations, and by
Feng-Rapaport \cite{FR} for exponentially separated holomorphic IFS on the complex plane. K\"aenm\"aki  \cite{AK_2609}
extended the dual IFS 
construction to higher dimensions and showed genericity of the exponential separation condition in \cite{FR}. All the above-mentioned results are devoted to computing the {\em dimension} of fractal measures and sets.

On the other hand, the progress on the question of {\em absolute continuity} for such measures, based on different
multi-scale techniques and additive combinatorics,
while being spectacular, 
has so far been limited to the self-similar case, see \cite{PS14,PV,SK21,PSBS1,PSBS2,SSPSBS,SS25,SKCK}, with the exception of Kittle's paper \cite{SK} on Furstenberg measures on  the projective line.

The method of {\em transversality} was developed in the mid-1990's -- early 2000's, by Pollicott-Simon \cite{MPKS}, Simon-Solomyak \cite{KSBS}, Solomyak \cite{BS1, BS2}, Peres-Solomyak \cite{YPBS1, YPBS2}, Peres-Schlag \cite{PS}; initially only for families of self-similar and self-affine IFS,
 building, in turn, on the earlier work of Kaufman, Falconer, Mattila, and others.
It had soon been extended to analyze much broader classes of parametrized systems with overlaps. 
Here the literature is also vast; we mention only a small sample: Simon-Solomyak \cite{KSBS} (for hyperbolic horseshoes), Simon-Solomyak-Urba\'nski \cite{SSU1,SSU2}
(for hyperbolic and parabolic, finite and infinite IFS on the line), Mihailescu-Urba\'nski \cite{MU08} (for hyperbolic skew-products), Bara\'nski-B\'ar\'any-Romanowska \cite{KBBBJR} (for the Weierstrass function),
 Nakajima \cite{YN} (for non-autonomous IFS with overlaps).

It  should be mentioned that 
in the problems when both methods (transversality and multiscale techniques) have been applied, the latter has an advantage, since it generally
provides stronger bounds on the size of exceptional set of parameters, and importantly, often yields a class of specific examples for which the results hold (e.g., systems with certain algebraic parameters in \cite{PV,SK21}). On the other hand, the transversality method has more flexibility; in particular, it applies equally well when the 
measures in question are push-forwards of a general ergodic measure, and not just a Bernoulli measure on the symbolic space.

In \cite{BSSS},  typical absolute continuity for push-forward measures, with an $L^2$ density, was obtained for 
parametrized families of contractive conformal IFS on the real line, under the transversality condition, with the measure on the symbolic space depending on a parameter,
unlike in the earlier work on the subject. This required a delicate modification of the highly technical method of Peres-Schlag \cite{PS}. The assumptions on the symbolic measures 
were shown to hold in the important case of Gibbs measures, with a H\"older continuous dependence of the potential on parameter.
This allowed the authors to analyze new kinds of families of measures which arise in applications, including 
natural measures and invariant measures for the IFS families with place dependent probabilities. 
The paper \cite{BSSS2}, which is mainly an exposition, contains the extension of the results of \cite{BSSS} to the multi-parameter case, using a 
careful local ``slicing,'' thus reducing it to the  case of a single parameter. 

In this paper, we extend the results of both \cite{BSSS} and \cite{BSSS2} to the setting of
parametrized families of conformal contractive IFS in the complex plane, with one or several complex  parameters.
 The precise set-up  and statements of our results appear in the next two sections. The proofs follow the general scheme from \cite{BSSS,BSSS2}, but the  
 extension requires many new elements; especially in the  delicate use of transversality and the task of ``isolating zeros'' in the complex parameter region.
 As mentioned above, several recent papers have been devoted to the extension of results on the dimension of measures from the real line to the complex plane, which is highly non-trivial; see \cite{FR, AK_2609, RR}. 
 This is exactly the setting in which we establish typical absolute continuity under the transversality condition in the ``over-critical'' parameter region.

The paper is organized as follows: Section 2 contains preliminaries; the main Section 3 contains statements and proofs of the results in the one-parameter case, and Section 4 is devoted to the multi-parameter extension. In Section 5 we analyze several examples and obtain results on typical absolute continuity of natural measures, for specific families, including non-homogeneous self-similar IFS on the complex plane and IFS's of M\"obius maps.
 

   \section{Preliminaries}\label{Notation}
Let $\mathcal A=\{1,\ldots,m\}$ and $X\subset\mathbb C$ be a compact set with $\operatorname{diam}(X)=1$, and let $U\subset\mathbb C$ be a bounded open parameter domain. Suppose that there exists an open neighbourhood $V\subset\mathbb C$ of $X$ such that, for every $\lambda\in U$ and every $j\in\mathcal A$, the map $f_j^\lambda:V\to \mathbb C$ is holomorphic and injective on $V$, and $f_j^\lambda(V)\Subset V,~f_j^\lambda(X)\subset X$ for all $j \in \mathcal A, \lambda \in U.$
We consider the parametrized holomorphic conformal IFS $\mathcal F^\lambda=\{f_j^\lambda\}_{j\in\mathcal A}.$ We assume the following.
\begin{enumerate}
\item[$( \rm HA1)$]
The maps $z\mapsto f_j^\lambda(z)$ are holomorphic on 
$V$, with  $M_1:=  \sup\limits_{\lambda\in U}\sup\limits_{j\in\mathcal A}
\left\| \partial_z^2 f_j^\lambda
\right\|_\infty <\infty, $ and there exist constants $C_1,C_2>0$ such that
$$ \left|\partial_z^2 f_j^\lambda(z)-\partial_z^2 f_j^\lambda(w)\right| \le C_1|z-w| ~\text{and}~\left|
\partial_z^2 f_j^{\lambda_1}(z) - \partial_z^2 f_j^{\lambda_2}(z) \right| \le C_2|\lambda_1-\lambda_2| $$
hold for all $z,w\in V$, $j\in\mathcal A$, and
$\lambda,\lambda_1,\lambda_2\in U$.

\item[$(\rm HA2)$]
For every $z\in V$ and every $j\in\mathcal A$, the map
$\lambda\mapsto f_j^\lambda(z)$
is holomorphic on $U$. Moreover, there exists a constant $C_3>0$ such that
$\left| \partial_\lambda f_j^{\lambda_1}(z) -
\partial_\lambda f_j^{\lambda_2}(z) \right| \le C_3|\lambda_1-\lambda_2|$
holds for all $z\in V$, $j\in\mathcal A$, and
$\lambda_1,\lambda_2\in U$. 
We also assume that
$M_{\lambda}:= \sup\limits_{\lambda\in U}\sup\limits_{j\in\mathcal A} \left\| \partial_\lambda f_j^\lambda \right\|_\infty <\infty.$

\item[$(\rm HA3)$]
The mixed complex derivatives
$\partial_z\partial_\lambda f_j^\lambda(z)
~\text{and}~\partial_\lambda\partial_z f_j^\lambda(z)$
exist and are continuous on $U\times V$, and 
$\partial_z\partial_\lambda f_j^\lambda
= \partial_\lambda\partial_z f_j^\lambda.$
Furthermore,
$M_2:= \sup\limits_{\lambda\in U}\sup\limits_{j\in\mathcal A}
\left\| \partial_z\partial_\lambda f_j^\lambda
\right\|_\infty <\infty,$
and there exist constants $C_4,C_5>0$ such that
$$ \left| \partial_z\partial_\lambda f_j^\lambda(z)
- \partial_z\partial_\lambda f_j^\lambda(w) \right|
\le C_4|z-w| $$
and $$ \left|
\partial_z\partial_\lambda f_j^{\lambda_1}(z) -
\partial_z\partial_\lambda f_j^{\lambda_2}(z)\right|\le C_5|\lambda_1-\lambda_2| $$
hold for all $z,w\in V$, $j\in\mathcal A$, and
$\lambda,\lambda_1,\lambda_2\in U$.

\item[$(\rm HA4)$]
The system $\{f_j^\lambda\}_{j\in\mathcal A}$ is uniformly conformal and contractive:
there exist constants $0<\gamma_1\le \gamma_2<1$ such that
$0<\gamma_1 \le \left| \partial_z f_j^\lambda(z)
\right| \le \gamma_2<1$
for all $j\in\mathcal A$, $z\in V$, and $\lambda\in U$.
\end{enumerate}

Let $\Omega=\mathcal A^{\mathbb N}$ and let $\sigma$ denote the left shift on $\Omega$. Let $\Omega^*=\bigcup_{n\ge0}\mathcal A^n$ be the set of finite words over $\mathcal A$, and let $|u|$ denote the length of $u\in\Omega^*$. For $u=(u_1,\ldots,u_n)\in\Omega^*$, denote
$$f_u^\lambda = f_{u_1\cdots u_n}^\lambda :=
f_{u_1}^\lambda\circ\cdots\circ f_{u_n}^\lambda.$$
If $u$ is the empty word, we set $f_u^\lambda=\operatorname{id}.$ For a fixed point $z_0\in X$, define the natural projection
$$ \Pi^\lambda:\Omega\to X $$
by
$$ \Pi^\lambda(\omega) := \lim_{n\to\infty}
 f_{\omega_1\cdots \omega_n}^\lambda(z_0),~~  \omega=(\omega_1,\omega_2,\ldots)\in\Omega.$$
The limit exists and is independent of the choice of $z_0\in X$, by the uniform
contraction assumption $(\rm HA4)$. Moreover, for each fixed $\omega\in\Omega$, the map
$\lambda\mapsto \Pi^\lambda(\omega)$ is holomorphic on $U$.
For $u\in\Omega^*\cup\Omega$, let
$u|_n=(u_1,\ldots,u_n)$ denote the restriction of $u$ to the first $n$ coordinates. 
For $u=(u_1,\ldots,u_n)\in\Omega^*$ and $0\le k\le |u|$, let
$\sigma^k u=(u_{k+1},\ldots,u_n).$
For $u,v\in\Omega$, let
$ u\wedge v=(u_1,\ldots,u_n),$
where $n=\sup\{k\ge 1:u_i=v_i \text{ for } i=1,\ldots,k\}.$ Thus $u\wedge v$ is the common prefix of $u$ and $v$. For $u\in\Omega^*$, let $[u]=\{\omega\in\Omega:\omega|_{|u|}=u\}$ be the cylinder corresponding to $u$.
We assume the following complex transversality condition on $U$:

 (\rm T) $\exists\,\eta>0 \text{ such that for all } u,v\in\Omega \text{ with } u_1\neq v_1,\text{ and all } \lambda\in U,$
$$|\Pi^\lambda(u)-\Pi^\lambda(v)|<\eta
 \quad\Longrightarrow\quad
 \left| \partial_\lambda\bigl(\Pi^\lambda(u)-\Pi^\lambda(v)\bigr) \right|
 \ge \eta.$$
Here $\partial_\lambda$ denotes the complex derivative with respect to the complex
parameter $\lambda$.
Let $\{\mu_\lambda\}_{\lambda\in U}$ be a collection of finite Borel measures on
$\Omega$. We will consider the following two continuity assumptions on the family
$\{\mu_\lambda\}_{\lambda\in U}$.

$(\rm M0)$ For every $\lambda_0\in U$ and every $\varepsilon>0$, there exist constants
$C>0$ and $\xi>0$ such that
$$ C^{-1}e^{-\varepsilon|\omega|}
 \mu_{\lambda_0}([\omega]) \le
 \mu_\lambda([\omega]) \le Ce^{\varepsilon|\omega|}
 \mu_{\lambda_0}([\omega])$$
holds for every $\omega\in\Omega^*$, $|\omega|\ge1$, and every
$\lambda\in U$ with
$|\lambda-\lambda_0|<\xi.$

$(\rm M)$ There exist constants $c>0$ and $\theta\in(0,1]$ such that for every
$\omega\in\Omega^*$, $|\omega|\ge1$, and all $\lambda,\lambda'\in U$,
$$ e^{-c|\lambda-\lambda'|^\theta|\omega|}
 \mu_{\lambda'}([\omega])\le
 \mu_\lambda([\omega])\le
 e^{c|\lambda-\lambda'|^\theta|\omega|}
 \mu_{\lambda'}([\omega]).$$
Here $|\lambda-\lambda'|$ denotes the Euclidean distance in $\mathbb C$.

Clearly, (M) implies (M0). Moreover, (M) implies that for every finite word
$\omega\in\Omega^*$,
$\mu_{\lambda_0}([\omega])=0
 \quad\Longleftrightarrow\quad
 \mu_\lambda([\omega])=0$
for all $\lambda\in U$.

For a compact metric space $(Y,d)$, let $\mathcal M(Y)$ denote the set of finite
Borel measures on $Y$, and let $\mathcal P(Y)$ denote the set of Borel probability
measures on $Y$. For $\mu\in\mathcal M(Y)$ and $\alpha>0$, define the
$\alpha$-energy by
\begin{equation}\label{def:energy}
\mathcal E_\alpha(\mu,d):=
\iint d(x,y)^{-\alpha}\,d\mu(x)d\mu(y).
\end{equation}
The correlation dimension of $\mu$ with respect to the metric $d$ is defined by
$$\dim_{\mathrm{cor}}(\mu,d):=
 \sup\{\alpha>0: \mathcal E_\alpha(\mu,d)<\infty\}.$$
For a Borel measure $\nu$ on $\mathbb C\simeq\mathbb R^2$,  its Fourier
transform is given by
$$\widehat{\nu}(\xi) := \int_{\mathbb C} e^{i\langle \xi,z\rangle}\,d\nu(z),\qquad \xi\in\mathbb C,$$
where, writing $z=x+iy$ and $\xi=\xi_1+i\xi_2$, we set
$\langle \xi,z\rangle :=\xi_1x+\xi_2y
 =\operatorname{Re}(\xi\overline z).$
For a finite Borel measure $\nu$ on $\mathbb C$ and $\gamma\in\mathbb R$, we define
the homogeneous Sobolev norm by
$$ \|\nu\|_{2,\gamma}^{2}:=\int_{\mathbb C}
 |\widehat{\nu}(\xi)|^2|\xi|^{2\gamma}\,dA(\xi),$$
where $dA$ denotes planar Lebesgue measure.
The Sobolev dimension of $\nu$ is defined by
$$ \dim_S(\nu):=\sup\left\{\alpha\in\mathbb R:
 \int_{\mathbb C}|\widehat{\nu}(\xi)|^2(1+|\xi|)^{\alpha-2}\,dA(\xi)<\infty\right\}.$$
Note that $0\le \dim_S(\nu)\le\infty$. Moreover, for $\alpha>0$,
$$ \int_{\mathbb C}|\widehat{\nu}(\xi)|^2(1+|\xi|)^{\alpha-2}\,dA(\xi)<\infty \iff \int_{\mathbb C}
 |\widehat{\nu}(\xi)|^2|\xi|^{\alpha-2}\,dA(\xi)
 =\|\nu\|_{2,\frac{\alpha-2}{2}}^{2}
 <\infty.$$
If $0<\dim_S(\nu)<2$, then $\dim_S(\nu)=\dim_{\mathrm{cor}}(\nu),$
where the correlation dimension is taken with respect to the Euclidean metric on
$\mathbb C$. If $\dim_S(\nu)>2,$ then $\nu$ is absolutely continuous with respect to the planar Lebesgue measure, 
with an $L^2$-density. Moreover, $\nu$ has fractional derivatives in $L^2$ of some positive order. For details,  see the book \cite{PM}. 
For an IFS $\{f_j^\lambda\}_{j\in\mathcal A}$ and a family of shift-invariant and
ergodic probability measures $\mu_\lambda$ on $\Omega$, let $h_{\mu_\lambda}$ 
be the entropy of $\mu_\lambda$, given  by
$$ h_{\mu_\lambda} = -\lim_{n\to\infty}
 \frac1n \sum_{\mathbf i\in\mathcal A^n}
 \mu_\lambda([\mathbf i])\log \mu_\lambda([\mathbf i]).$$
The Lyapunov exponent of $\mu_\lambda$ is defined by
$$
 \chi_{\mu_\lambda} = - \int_\Omega \log
 \left| \partial_z f_{\omega_1}^\lambda
 \bigl(\Pi^\lambda(\sigma\omega)\bigr) \right|
 \,d\mu_\lambda(\omega).$$
For $\lambda\in U$, we define a metric $d_\lambda$ on $\Omega$, associated with the IFS, by
\begin{equation}\label{def:metric}
d_\lambda(u,v)
 := \operatorname{diam}
 \left( f_{u\wedge v}^\lambda(X) \right),
 \qquad u,v\in\Omega,\quad u\neq v,
\end{equation}
$d_\lambda(u,u):=0.$
Here $u\wedge v$ denotes the common prefix of $u$ and $v$.
Let $\phi:\Omega\to\mathbb R$ be a continuous function on the symbolic space
$\Omega$. A shift-invariant ergodic probability measure $\mu$ on $\Omega$ is called
a Gibbs measure for the potential $\phi$ if there exist $P\in\mathbb R$ and
$C_G\ge1$ such that for every $\omega\in\Omega$ and every $n\in\mathbb N$,
$$ C_G^{-1} \le \frac{
 \mu([\omega|_n])}{\exp\left(-Pn+\sum_{k=0}^{n-1}\phi(\sigma^k\omega)\right)}\le C_G.$$
 The following estimates will be used in the subsequent sections. 
\begin{lemma}\label{Complexregularity}
There exist constants $C_{11}>0$ and $C_{21}>0$ such that
\begin{equation}\label{2zderivative}
 \left|\partial_z^2 f_u^\lambda(z)\right|
 \le C_{11} \left|\partial_z f_u^\lambda(z)\right|
\end{equation}
and
\begin{equation}\label{mixedderivative}
 \left|\partial_\lambda\partial_z f_u^\lambda(z)
 \right| \le C_{21}|u|\left|\partial_z f_u^\lambda(z) \right|
\end{equation}
hold for all $\lambda\in U$, $z\in X$, and $u\in\Omega^*$.
\end{lemma}

\begin{proof}
    The proof  is the same as that of Lemma 4.1  \cite{BSSS}, and is therefore omitted.
\end{proof}
{\em Bounded distortion property (BDP):}
Since the maps $f_j^\lambda$ are holomorphic and injective on
the fixed neighbourhood $V$ of $X$, and since $f_j^\lambda(V)\Subset V$, there exists
a constant $C_D\ge1$ such that, for every sufficiently small
$J\Subset U$,
\begin{equation} \label{eq:BDP}
 C_D^{-1}
 \le\frac{|\partial_z f_u^\lambda(z)|}{|\partial_z f_u^\lambda(w)|} \le C_D,
\end{equation}
for all $u\in\Omega^*$, all $z,w\in X$, and all $\lambda\in J$. Equivalently,
after increasing $C_D$ if necessary, we also have
\begin{equation}\label{twopointbdp}
 C_D^{-1} |\partial_z f_u^\lambda(z)|\,|z-w|
 \le|f_u^\lambda(z)-f_u^\lambda(w)|\le C_D |\partial_z f_u^\lambda(z)|\,|z-w|,
\end{equation}
whenever $z,w\in X$. In particular, since $\operatorname{diam}(X)=1$,
\begin{equation}\label{diamterderivacomp}
 C_D^{-1}\operatorname{diam}(f_u^\lambda(X))\le
 |\partial_z f_u^\lambda(z)|
 \le C_D\operatorname{diam}(f_u^\lambda(X)).
\end{equation}
The constants are independent of $u,z,w$, and $\lambda\in J$.

\begin{lemma}[Parametric bounded distortion]\label{parametricBD}
Let $J\Subset U$ be a sufficiently small convex parameter neighbourhood. Then there
exist constants $c_{22}>0$ and $C_{22}>1$, depending on $J$ and the constants of
the IFS but independent of $u,z,w,\lambda_1,\lambda_2$, such that
\begin{equation}\label{eqparametricBD}
 \frac1{C_{22}}
 e^{-c_{22}|\lambda_1-\lambda_2||u|} \le \frac{
 \left|\partial_z f_u^{\lambda_1}(z)\right| }{
 \left|\partial_z f_u^{\lambda_2}(w)\right| } \le C_{22}
 e^{c_{22}|\lambda_1-\lambda_2||u|}
\end{equation}
holds for all $\lambda_1,\lambda_2\in J$, $z,w\in X$, and
$u\in\Omega^*$.
\end{lemma}

\begin{proof}
First, we consider the case $\lambda_1=\lambda_2=\lambda$.  Then the standard BDP applies, see \eqref{eq:BDP}.

Now fix $z\in X$ and compare two parameters $\lambda_1,\lambda_2\in J$. Since
$J$ is convex, the line segment joining $\lambda_1$ and $\lambda_2$ is contained in
$J$. Also, by $(\rm HA4)$, $\partial_z f_u^\lambda(z)\neq0$,
hence,
$$\begin{aligned}\left|\log
\frac{\left|\partial_z f_u^{\lambda_1}(z)\right|}{
\left|\partial_z f_u^{\lambda_2}(z)\right|}
\right|&\le\int_{[\lambda_1,\lambda_2]}\left|
\frac{\partial_\lambda\partial_z f_u^\lambda(z)}{\partial_z f_u^\lambda(z)}\right|\,|d\lambda|.
\end{aligned}$$
By Lemma \ref{Complexregularity},
$\left|\frac{\partial_\lambda\partial_z f_u^\lambda(z)}{
\partial_z f_u^\lambda(z)}\right|\le C_{21}|u|.$
Therefore,
$$\left|\log\frac{\left|\partial_z f_u^{\lambda_1}(z)\right|
}{\left|\partial_z f_u^{\lambda_2}(z)\right|}\right|\le
C_{21}|u|\,|\lambda_1-\lambda_2|.$$
Consequently, we get
\begin{equation}\label{eqparameterBD}
 e^{-C_{21}|\lambda_1-\lambda_2||u|}\le\frac{
 \left|\partial_z f_u^{\lambda_1}(z)\right|}{
 \left|\partial_z f_u^{\lambda_2}(z)\right| } \le
 e^{C_{21}|\lambda_1-\lambda_2||u|}.
\end{equation}
Combining \eqref{eq:BDP} with
\eqref{eqparameterBD}, we obtain
$$\frac{\left|\partial_z f_u^{\lambda_1}(z)\right|}{
 \left|\partial_z f_u^{\lambda_2}(w)\right|} =
 \frac{\left|\partial_z f_u^{\lambda_1}(z)\right|}
 {\left|\partial_z f_u^{\lambda_2}(z)\right|}
 \cdot\frac{\left|\partial_z f_u^{\lambda_2}(z)\right|}
 {\left|\partial_z f_u^{\lambda_2}(w)\right|}\le
 C_D e^{C_{21}|\lambda_1-\lambda_2||u|}.$$
The lower bound follows in the same way. Thus
\eqref{eqparametricBD} holds with, for example,
$C_{22}:=C_D, ~ c_{22}:=C_{21}.$
The proof is complete.
\end{proof}

\begin{lemma}\label{metridericomparison}
For every $\beta>0$ and every $\lambda_0\in U$, there exist a convex open
neighbourhood $J\Subset U$ of $\lambda_0$ and a constant $0<c_1<1$ such that
\begin{equation}\label{eqmetricderivativecomparison}
 c_1 d_{\lambda_0}(u,v)^{1+\beta/4}\le\left|
 \partial_z f_{u\wedge v}^{\lambda}(z)\right|\le
 \frac1{c_1}d_{\lambda_0}(u,v)^{1-\beta/4}
\end{equation}
holds for all $z\in X$, all distinct $u,v\in\Omega$, and all $\lambda\in J$.
\end{lemma}
\begin{proof}
For short, write $d=d_{\lambda_0}.$
Let $p=u\wedge v,~ n=|p|.$
Thus $ p=u_1\cdots u_n.$
By the definition of $d_{\lambda_0}$,
$$ d(u,v)=\operatorname{diam}\bigl(f_p^{\lambda_0}(X)\bigr).$$
Since the maps are holomorphic and conformal on a fixed neighbourhood of $X$, the
BDP gives a constant $C_D\ge1$ such that
\begin{equation}\label{eqdiamderivativecomparison} C_D^{-1}d(u,v) \le \left|\partial_z f_p^{\lambda_0}(z)\right| \le C_D d(u,v)
\end{equation}
for all $z\in X$. 
  Choose $J\Subset U$ convex and sufficiently small, so that Lemma \ref{parametricBD} holds.
Combining \eqref{eqparametricBD} (letting $u:=p$, $\lam_1:=\lam$ and $\lam_2: = \lam_0$) with
\eqref{eqdiamderivativecomparison}, we obtain
\begin{equation}\label{eqparametriccomparisonwithd}
 C^{-1}e^{-c_{22}|\lambda-\lambda_0|n}d(u,v)
 \le \left|\partial_z f_p^{\lambda}(z)\right| \le Ce^{c_{22}|\lambda-\lambda_0|n}d(u,v),
\end{equation}
where $C\ge1$ is independent of $u,v,n,z$, and $\lambda$.
On the other hand, by $(\rm HA4)$, since $\operatorname{diam}(X)=1$,
\begin{equation}\label{eqduppergamma}
 d(u,v)\le \gamma_2^n .
\end{equation}
Choose $J\Subset U$ small enough so that $ e^{c_{22}\operatorname{diam}(J)}\gamma_2^{\beta/4}<1 $ and
$e^{-c_{22}\operatorname{diam}(J)}\ge \gamma_2^{\beta/4}.$

Therefore the lower bound in \eqref{eqparametriccomparisonwithd},  together with \eqref{eqduppergamma} gives
$$ \left|\partial_z f_p^\lambda(z)\right|
 \ge c_1 d(u,v)^{1+\beta/4} $$
for some $0<c_1<1$. Similarly, the upper bound in
\eqref{eqparametriccomparisonwithd} yields
$\left|\partial_z f_p^\lambda(z)\right| \le
 \frac1{c_1}d(u,v)^{1-\beta/4}.$
This proves \eqref{eqmetricderivativecomparison}.
\end{proof}

\begin{proposition}\label{Piparameterregularity}
{\em Let $J\Subset U$ be a convex parameter neighbourhood. Then there exists a constant
$C_J>0$ such that
\begin{equation}\left|\partial_\lambda\Pi^{\lambda_1}(u)-\partial_\lambda\Pi^{\lambda_2}(u)\right|\le C_J|\lambda_1-\lambda_2|\end{equation}
for all $\lambda_1,\lambda_2\in J$ and all $u\in\Omega$. In particular,
$\sup_{\lambda\in J}\sup_{u\in\Omega} \left|
\partial_\lambda\Pi^\lambda(u)\right|<\infty.$}
\end{proposition}

\begin{proposition}\label{projectionregularity} {\em
For every $\beta>0$ and every $\lambda_0\in U$, there exist a convex open
neighbourhood $J\Subset U$ of $\lambda_0$ and constants
$C_{\beta,1},C_{\beta,2}>0$ such that
\begin{equation} \label{est1}  \left| \partial_\lambda
\bigl(\Pi^\lambda(u)-\Pi^\lambda(v) \bigr)
\right|\le C_{\beta,1}d_{\lambda_0}(u,v)^{1-\beta}
\end{equation}
holds for all $u,v\in\Omega$ and all $\lambda\in J$, and
\begin{equation}\label{eqprojectionderivativevariation}
\left| \partial_\lambda \bigl(
\Pi^{\lambda_1}(u)-\Pi^{\lambda_1}(v) \bigr)- \partial_\lambda
\bigl(\Pi^{\lambda_2}(u)-\Pi^{\lambda_2}(v)\bigr)
\right|\le C_{\beta,2}|\lambda_1-\lambda_2|\,d_{\lambda_0}(u,v)^{1-\beta}
\end{equation}
holds for all $u,v\in\Omega$ and all $\lambda_1,\lambda_2\in J$.}
\end{proposition}
 The proofs of Propositions \ref{Piparameterregularity} and \ref{projectionregularity} follow the same steps as those of
\cite[Prop.\,4.3]{BSSS} and \cite[Prop.\,4.5]{BSSS}, respectively, using standard complex analysis tools, and so we leave them to the reader.

\begin{proposition}\label{transbeta} {\em
Let $\{f_j^\lambda\}_{j\in\mathcal A}$ be a parametrized holomorphic conformal IFS satisfying Assumptions  {\rm (HA1)-(HA4)} and the transversality condition {\rm (T)}
 on $U\subset\mathbb C$. For every $\lambda_0\in U$ and every $\beta>0$, there exist $c_\beta>0$ and an open  convex neighbourhood $J\Subset U$ of $\lambda_0$ such that
\begin{equation}\label{conditiontransbeta}
 |\Pi^\lambda(u)-\Pi^\lambda(v)|<c_\beta d_{\lambda_0}(u,v)^{1+\beta}
 \quad\Longrightarrow\quad \left|  \partial_\lambda\bigl(\Pi^\lambda(u)
 -\Pi^\lambda(v)\bigr) \right|\ge c_\beta d_{\lambda_0}(u,v)^{1+\beta}
\end{equation}
holds for all $u,v\in\Omega$ and all $\lambda\in J$.}
\end{proposition}
 The proof is repeated verbatim from that of \cite[Prop.\,6.1]{BSSS} and is therefore omitted. 

 \section{Main results}
\begin{theorem}\label{Thmhausdorffdimension}
Let $\{f_j^\lambda\}_{j\in\mathcal A}$ be a parametrized holomorphic conformal IFS satisfying Assumptions {\rm (HA1)-(HA4)} and the transversality condition {\rm (T)} on $U\subset\mathbb C$. Let $\{\mu_\lambda\}_{\lambda\in U}$ be a collection of finite
shift-invariant and ergodic Borel probability measures on $\Omega$ satisfying {\rm (M0)}, such that
$$ \lambda\mapsto h_{\mu_\lambda}  \qquad\text{and}\qquad
 \lambda\mapsto \chi_{\mu_\lambda}$$ are continuous on $U$.
Then
$$ \Dh\bigl((\Pi^\lambda)_*\mu_\lambda\bigr)=\min\left\{2,\frac{h_{\mu_\lambda}}{\chi_{\mu_\lambda}} \right\}$$
for Lebesgue almost every $\lambda\in U$.
\end{theorem}

This theorem is not new: it is a special case of \cite[Th.\,3.12]{BSS}; we include it for completeness.

\begin{proof} Under Assumptions (HA1)-(HA4)
and the transversality condition (T), the family $\{\mathcal F^\lambda\}_{\lambda\in U}$ is a transversal family of conformal IFS in the sense of Theorem $3.12$ of \cite{BSS}. Applying that theorem with $n=2$, we obtain a set $U_0\subset U$ of full planar Lebesgue measure such that, for every $\lambda\in U_0$, the identity
$$ \Dh\bigl((\Pi^\lambda)_*\mu\bigr) =\min\left\{
 2,\frac{h_\mu}{\chi_{\mu,\lambda}}\right\}$$ holds simultaneously for all shift-invariant ergodic probability measures $\mu$ on $\Omega$.
In particular, for every $\lambda\in U_0$, we may take
$ \mu=\mu_\lambda.$
Since $\mu_\lambda$ is shift-invariant and ergodic by assumption,
we get
$$\Dh\bigl((\Pi^\lambda)_*\mu_\lambda\bigr) =
 \min\left\{ 2,\frac{h_{\mu_\lambda}}{\chi_{\mu_\lambda}} \right\}$$
for Lebesgue almost every $\lambda\in U$. This proves Theorem
\ref{Thmhausdorffdimension}.
\end{proof}

\begin{theorem}\label{thmsobolevdimension}
Let $\{f_j^\lambda\}_{j\in\mathcal A}$ be a parametrized holomorphic conformal IFS satisfying Assumptions {\rm (HA1)-(HA4)} and the transversality condition {\rm (T)} on $U\subset\mathbb C$. Let $\{\mu_\lambda\}_{\lambda\in U}$ be a collection of finite
Borel measures on $\Omega$ satisfying {\rm (M)}.  Set
$$ 
\wtil U:= \left\{\lambda\in U:\dim_{\mathrm{cor}}(\mu_\lambda,d_\lambda)>2\right\}.$$

Then
\beq \label{Sob:bound}
 \dim_S\bigl((\Pi^\lambda)_*\mu_\lambda\bigr) \ge
 \min\left\{\dim_{\mathrm{cor}}(\mu_\lambda,d_\lambda),  2+\theta \right\}
 \eeq
for Lebesgue almost every  $\lambda\in \wtil U$, where $d_\lambda$ is the metric on $\Omega$,  associated with the IFS, see \eqref{def:metric}, and $\theta$ is the exponent in {\rm (M)}. Consequently, $(\Pi^\lambda)_*\mu_\lambda$ is absolutely continuous with an $L^2$-density for Lebesgue almost every  $\lambda\in \wtil U$.
\end{theorem}

 \begin{remark}
In fact, \eqref{Sob:bound} holds for a.e.\ $\lam\in U$. For $\lam\in U\setminus \wt U$ the inequality reduces to 
\beq \label{Sob:bound2}
\dim_{\mathrm{cor}}\bigl((\Pi^\lambda)_*\mu_\lambda\bigr) \ge \dim_{\mathrm{cor}}(\mu_\lambda,d_\lambda)\ \ \mbox{a.e.},
\eeq
with the correlation dimension in the left-hand side with respect to the Lebesgue measure. (Then \eqref{Sob:bound2} is actually an equality, since the matching upper bound holds for all $\lam$.) This can be shown using continuity of the correlation dimension, see Lemma \ref{correlationdimcontinuity} below, and the standard 
result on the a.e.\ conservation of correlation dimension under the transversality assumption, when the projected measure is fixed. See \cite[Theorem 3.3(2)]{BSSS2}
for details.
\end{remark}

In the special case of Gibbs measures for potentials with a H\"older continuous dependence on the parameter, we get the following result.

\begin{theorem}\label{thmgibbs}
Let $\{f_j^\lambda\}_{j\in\mathcal A}$ be a parametrized holomorphic conformal IFS satisfying Assumptions {\rm (HA1)-(HA4)} and the transversality condition {\rm (T)} on $U\subset\mathbb C$. Let $\{\mu_\lambda\}_{\lambda\in U}$ be a family of Gibbs measures on $\Omega$ corresponding to a family of H\"older continuous potentials 
$$\phi^\lambda:\Omega\to\mathbb R.$$
Assume that there exist constants $0<\alpha<1$ and $b>0$ such that
\begin{equation}\label{eqpotentialsymbolicregularity}
 \sup_{\lambda\in U}\operatorname{var}_k(\phi^\lambda) \le  b\alpha^k,
\end{equation}
where
$$ \operatorname{var}_k(\phi):=\sup\left\{|\phi(\omega)-\phi(\tau)|:
 |\omega\wedge\tau|=k \right\}.$$
Furthermore, suppose that there exist constants $c_0>0$ and $0<\theta\le1$ such that
\begin{equation}\label{eqpotentialparameterregularity}
 |\phi^\lambda(\omega)-\phi^{\lambda'}(\omega)| \le
 c_0|\lambda-\lambda'|^\theta
\end{equation}
for every $\omega\in\Omega$ and every $\lambda,\lambda'\in U$. Then
$\{\mu_\lambda\}_{\lambda\in U}$ satisfies {\em (M)}, and hence the conclusions of Theorem \ref{thmsobolevdimension} hold.

 In particular, $(\Pi^\lambda)_*\mu_\lambda$ is absolutely continuous with respect to the planar Lebesgue measure for 
Lebesgue almost every $\lambda$ in the set
$$ \left\{ \lambda\in U: \frac{h_{\mu_\lambda}}{\chi_{\mu_\lambda}}>2
 \right\}.$$
\end{theorem}


We next turn to the preparation for the proof of the theorems. The key task is separating the contribution of complex zeros in the parameter region, under the transversality assumption.

\subsection{Isolating complex zeros}

When  transversality is used, it is important to have a good control of the location of zeros of holomorphic functions of the form
$$
\lam\mapsto \Pi^\lam(u) - \Pi^\lam(v)\ \ \ \mbox{for}\ \ u,v\in \Om,\ u\ne v.
$$
For a compact set $\Lam\subset \C$ we are going to use the notation
$$
N_R(\Lam) = \{\lam\in \C:\ \dist(\lam,\Lam)< R\}.
$$

\begin{proposition} \label{prop:isolate}
{\em 
Let $\{f_j^\lambda\}_{j\in\mathcal A}$ be a parametrized holomorphic conformal IFS satisfying Assumptions {\rm (HA1)-(HA4)} and the transversality condition $(T)$ on $U\subset\mathbb C$. Fix $\lam_0\in U$ and $\beta>0$. Let $J\Subset U$ be a convex open neighbourhood of $\lam_0$
on which the estimates \eqref{est1} and \eqref{eqprojectionderivativevariation}, as well as the $\beta$-transversality condition \eqref{conditiontransbeta} are satisfied.
 Let $I\Subset J$ be a compact neighbourhood of $\lam_0$, so that
$\lam_0\in \Int (I)$.
Choose $K\ge 1 $ so large that
$ N_{2K^{-1}}(I)\subset J$.

Let $\omega,\tau\in\Omega$, $\omega\neq\tau$, set
$r=d_{\lambda_0}(\omega,\tau),~ 0<r\le 1$, and define
$$ \Phi(\lambda)=\Phi_\lambda(\omega,\tau) :=
 \frac{\Pi^\lambda(\omega)-\Pi^\lambda(\tau)}{r}.$$
Recall that $\Phi(\lam)$ is holomorphic in $\lambda$ on $J$. Let
$$ \mathcal J_\beta  :=\left\{
 \lambda\in J: |\Phi(\lam)|\,  \le \, K^{-1}c_\beta r^\beta \right\}$$
 be the {\em ``small-value set''}.
Set 
\beq \label{def:abeta}
 d_\beta:=K^{-1}C_{\beta,1}^{-1}c_\beta \ \ \mbox{and}\ \ 
a_\beta  :=  \min\left\{   K^{-1},  \frac{K^{-1}C_{\beta,1}^{-1}c_\beta}{2}, \, \frac{c_\beta}{2C_{\beta,2}} \right\}.
\eeq
Define the {\em ``very small-value set''} by 
$$  S_\beta  :=  \left\{ \lambda\in I: |\Phi(\lam)|\le  \squart a_\beta c_\beta\, r^{3\beta} \right\}.
$$
Then for every $\lambda_*\in S_\beta$, there exists a point
$\lambda_*^0\in J$
such that $ \Phi(\lambda_*^0)=0$ and
\begin{equation*}
 |\lambda_*^0-\lambda_*|< \half a_\beta r^{2\beta}.
\end{equation*}
Thus, the set $S_\beta$ is covered by finitely many disks
$
 D_k:=B(\lambda_k^0, \shalf a_\beta r^{2\beta}),
 \ k=1,\ldots,N_\beta$: 
 $$S_\beta\subset \bigcup_{k=1}^{N_\beta}D_k,\ \ \mbox{where}\ \ 
\Phi(\lambda_k^0)=0,\ k=1,\ldots, N_\beta.
$$
Furthermore,
\begin{equation}\label{eqCjbnd}
     N_\beta\le C_J a_\beta^{-2}r^{-4\beta},
\end{equation}
where $C_J>0$ depends only on $J$. On each disk $D_k$, we have
\begin{equation} \label{esti}
   |\Phi(\lam)|\le \half K^{-1}c_\beta r^\beta
\end{equation}
and
\begin{equation} \label{derest}
   \frac12 c_\beta r^\beta \le
 |\partial_\lambda\Phi(\lambda)|  \le  C_{\beta,1}r^{-\beta}. 
\end{equation}
Moreover, the map
$\lambda\mapsto \Phi(\lambda) $
is biholomorphic on each $D_k$, that is, for each $k$, there exists a local
holomorphic inverse branch $$ H_k:\Phi(D_k)\to D_k $$
such that $ \Phi(H_k(w))=w$ for all $w\in \Phi(D_k)$, and
$H_k(0)=\lambda_k^0.$}
\end{proposition}

The proof of the proposition relies on the following lemma.

\begin{lemma}[Lemma on complex zeros]\label{Comlexzero}
Let $U\subset \mathbb C$ be an open set and let $F:U\to\mathbb C$ be holomorphic. Let $\lambda_*\in U$, and suppose that there exist constants $R>0$, $m>0$, and $M>0$ such that
$$ \overline{B(\lambda_*,R)}\subset U, \ \ \ \ |F'(\lambda_*)|\ge m,$$
and $$|F''(\lambda)|\le M
 \ \ \ \text{for all }\  \lambda\in \overline{B(\lambda_*,R)}.$$
Assume further that $$  |F(\lambda_*)|\le \frac14\, mR \ \ \  \text{and}\ \ \ MR\le \frac12 m.$$
Then $F$ has a unique zero $\lambda_*^0$ in $B(\lambda_*,R)$, satisfying
$$  |\lambda_*^0-\lambda_*|<\frac{R}{2}.$$
Furthermore, this zero is simple, that is, $F'(\lambda_*^0)\neq 0. $

\end{lemma}

\begin{proof}
Consider the linear part of $F$ at $\lambda_*$:
$$ \mathcal L(\lambda):= F(\lambda_*)+F'(\lambda_*)(\lambda-\lambda_*).$$
The function $\Lk$ has exactly one zero, namely,
$$  \lambda_{\mathrm{lin}}  =
 \lambda_*-\frac{F(\lambda_*)}{F'(\lambda_*)},$$
and this zero lies in $\ov{B(\lambda_*, \frac{R}{4})}$.
Indeed,
$ |F(\lambda_*)|\le \frac14 mR~\text{and}~ |F'(\lambda_*)|\ge m,$
hence
$$  |\lambda_{\mathrm{lin}}-\lambda_*|  \le  \frac{|F(\lambda_*)|}{|F'(\lambda_*)|} \le \frac{R}{4}. $$
Now let $\lambda\in \partial B(\lambda_*, \frac{R}{2})$. Then
 $$|\mathcal L(\lambda)|  \ge  |F'(\lambda_*)|\,|\lambda-\lambda_*|-|F(\lambda_*)|
\ge  \frac12mR-\frac14mR =\frac14mR,
$$
by our assumptions.
Write $F(\lambda)=\mathcal L(\lambda)+\mathcal E(\lambda),$
so that
$$ \mathcal E(\lambda) = F(\lambda)-F(\lambda_*)-F'(\lambda_*)(\lambda-\lambda_*).$$
By Taylor's formula and the bound on $F''$, we have
$$ |\mathcal E(\lambda)|  \le  \frac12 M|\lambda-\lambda_*|^2 = \frac18 MR^2,\ \ \lam\in \partial B(\lambda_*,\textstyle{\frac{R}{2}}).$$
Since $ MR\le m/2, $
we obtain
$$  |\mathcal E(\lambda)|  \le   \frac{1}{16}mR
 < \frac14mR  \le  |\mathcal L(\lambda)|,\ \  \lam\in \partial B(\lambda_*,\textstyle{\frac{R}{2}}).$$
Therefore, by Rouch\'e's theorem, $F= \mathcal L+ \mathcal E$ and $\mathcal L$ have the same number of zeros in $B(\lambda_*,R/2)$, counted with multiplicity. Since $\Lk$ has exactly one zero in this disk, $F$ also has exactly one zero in $B(\lambda_*,R/2)$, counted with multiplicity. Denote it by $\lambda_*^0$. We obtain
$$  F(\lambda_*^0)=0,\ \ \ |\lambda_*^0-\lambda_*|< \frac R2,\ \ \ \mbox{and}\ \ \ F'(\lambda_*^0)\neq 0,
$$
as desired. 
We can repeat the Rouch\'e's theorem argument in the disk $B(\lam^*,R)$: for $\lam\in \partial B(\lam^*,R)$ we have
$$
|\mathcal L(\lambda)|  \ge  |F'(\lambda_*)|\,|\lambda-\lambda_*|-|F(\lambda_*)|
\ge  mR-\frac14mR =\frac34mR,
$$
whereas
$$
|\Ek(\lam)|\le \half \,M|\lam- \lam^*|^2 = \frac{MR^2}{2} \le \frac{m}{2}\cdot \frac{R}{2} = \frac{mR}{4}.
$$
Thus, $\lam^*$ is the unique zero of $F$ in $B(\lam^*,R)$ as well.
\end{proof}

\begin{proof}[Proof of Proposition~\ref{prop:isolate}] 
Let $\lambda_*\in S_\beta$, so that
$|\Phi(\lambda_*)|\le \squart a_\beta c_\beta r^{3\beta}$ by definition.
We apply Lemma \ref{Comlexzero} to
$F(\lambda)=\Phi(\lambda) $
in the disk $B(\lambda_*,R)$, with $R:=a_\beta r^{2\beta}$ and $U=J.$
Since $a_\beta\le K^{-1}$ and $r\le 1$, we have 
$$\overline{B(\lambda_*,R)}\subset N_{2K^{-1}}(I)\subset J.$$
Furthermore,
$ \squart a_\beta c_\beta r^{3\beta} \le \squart \a_\beta c_\beta \le \frac{1}{4} K^{-1}c_\beta$,
hence 
$$
S_\beta\subset \mathcal J_\beta\subset J.
$$
Since $\lambda_*\in S_\beta$, the transversality estimate \eqref{conditiontransbeta} yields
$$ |F'(\lambda_*)| = |\partial_\lambda\Phi(\lambda_*)| \ge c_\beta r^\beta.$$
Thus we take
$  m:=c_\beta r^\beta$ in the lemma.
By the inequality \eqref{eqprojectionderivativevariation} in Proposition \ref{projectionregularity}, 
$$ |F''(\lambda)|\le C_{\beta,2}r^{-\beta}$$
on $\ov{B(\lambda_*,R)}$, hence we take
$M:=C_{\beta,2}r^{-\beta}.$
Since
$$ |F(\lambda_*)|=|\Phi(\lambda_*)|
 \le \frac14 a_\beta c_\beta r^{3\beta}=
 \frac14 mR,$$
and
$$  MR  =  C_{\beta,2}r^{-\beta}a_\beta r^{2\beta}  =
 C_{\beta,2}a_\beta r^\beta \le
 \frac12 c_\beta r^\beta  =\frac12 m,$$
the hypotheses of Lemma \ref{Comlexzero} are satisfied. Therefore there exists a unique
$ \lambda_*^0\in B(\lambda_*,a_\beta r^{2\beta})$
such that $$\Phi(\lambda_*^0)=0,$$
and in fact,  $$|\lambda_*^0-\lambda_*|< \frac 12a_\beta r^{2\beta}.$$
Now apply the above construction to every point of $S_\beta$. 
 From the above, it follows that the distance between two distinct zeros, corresponding to points in $S_\beta$, is
greater than $\half a_\beta r^{2\beta}$.
The set $S_\beta$ is compact, hence there are finitely many such zeros; enumerate them $\lam_k^0,\ k=1,\ldots,N_\beta$.
Since each point of $S_\beta$ lies within the distance $\half a_\beta r^{2\beta}$ of a zero,  we have
\beq\label{contain}
S_\beta \subset \bigcup_{k=1}^{N_\beta} D_k\subset N_{a_\beta r^{2\beta}}(S_\beta),
\ \ \mbox{where}\ \ D_k = B(\lam_k^0, \textstyle{\half}a_\beta r^{2\beta})
\eeq
(recall that $N_R(S_\beta)$ denotes the open $R$-neighbourhood of $S_\beta$). Since
$$
|\lam_k^0-\lam_\ell^0| > \half a_\beta r^{2\beta},\ \ k\ne \ell,
$$
we obtain that concentric disks of half-radius $\half D_k := B(\lam_k^0, \textstyle{\frac{1}{4}}a_\beta r^{2\beta})\subset D_k$ are disjoint. Thus
\eqref{contain} yields the area estimate
$$
N_\beta\cdot \pi (\textstyle{\frac{1}{4}}a_\beta r^{2\beta})^2 \le A(N_{a_\beta r^{2\beta}}(S_J)),
$$
where $A$ denotes the planar Lebesgue measure. This implies the desired bound \eqref{eqCjbnd}:
$$
N_\beta\le C_J a_\beta^{-2}r^{-4\beta}.
$$
Recall that $a_\beta \le K^{-1}$, see \eqref{def:abeta}, hence \eqref{contain} implies
$$
D_k\subset N_{2K^{-1}}(I)\subset J.
$$
Let $\lambda\in D_k$. Since $\Phi(\lambda_k^0)=0$, we have, using the upper bound on the derivative in \eqref{est1}:
$$  |\Phi(\lam)|  = |\Phi(\lam)-\Phi(\lambda_k^0)|\le C_{\beta,1}r^{-\beta}|\lambda-\lambda_k^0|
\le C_{\beta,1}a_\beta r^\beta.
$$
Since
$$ a_\beta\le  \frac12 K^{-1}C_{\beta,1}^{-1}c_\beta,$$
we get
$ |\Phi(\lambda)|\le\frac12 K^{-1}c_\beta r^\beta$, which is \eqref{esti}; in particular,
$ D_k\subset \mathcal J_\beta.$
Similarly, for $\lambda\in D_k$, in view of \eqref{eqprojectionderivativevariation},
$$|\partial_\lambda\Phi(\lambda)-\partial_\lambda\Phi(\lambda_k^0)|
 \le C_{\beta,2}r^{-\beta}|\lambda-\lambda_k^0| \le C_{\beta,2}a_\beta r^\beta.$$
Since
$$ a_\beta\le \frac{c_\beta}{2C_{\beta,2}},$$
we obtain
\beq \label{est2}
|\partial_\lambda\Phi(\lambda)-\partial_\lambda\Phi(\lambda_k^0)|
 \le \frac12 c_\beta r^\beta.
 \eeq
As $\lambda_k^0\in \mathcal J_\beta$, the lower transversality estimate gives
\beq \label{est3}
|\partial_\lambda\Phi(\lambda_k^0)|\ge c_\beta r^\beta.
\eeq
Therefore,
$$ |\partial_\lambda\Phi(\lambda)| \ge \frac12 c_\beta r^\beta $$
on $D_k$, and the upper bound
$$ |\partial_\lambda\Phi(\lambda)|\le C_{\beta,1}r^{-\beta} $$
is already assumed in \eqref{est1}. This gives \eqref{derest}.

Next, we claim that the map
$ \lambda\mapsto \Phi_\lambda $
is injective on each disk $D_k$. Fix $k\in\{1,\ldots,N_\beta\}$, and let
$\lambda,\lambda'\in D_k$ be distinct. Since $D_k$ is a disk, it is convex; hence the line segment
$$ \lambda_t:=\lambda'+t(\lambda-\lambda'), \qquad 0\le t\le1, $$
is contained in $D_k$. We have
$$ \Phi(\lambda)-\Phi(\lambda') = (\lam-\lam')\int_0^1  \partial_\lambda\Phi(\lambda_t)\,dt. $$
We rewrite this as
$$ \frac{\Phi(\lam)-\Phi(\lam')}{\lam-\lam'}=\partial_\lambda\Phi(\lambda_k^0) + \int_0^1 \left( \partial_\lambda\Phi(\lambda_t)
 -\partial_\lambda\Phi(\lambda_k^0)\right)\,dt.$$
 Therefore,
\beq \label{est4}
\left|\frac{\Phi(\lam)-\Phi(\lam')}{\lam-\lam'}\right| \ge
|\partial_\lambda\Phi(\lambda_k^0)|
-\int_0^1\left|\partial_\lambda\Phi(\lambda_t)-
\partial_\lambda\Phi(\lambda_k^0)\right|\,dt.
\eeq
Recall that $|\partial_\lambda\Phi(\lambda_k^0)|\ge c_\beta r^\beta$ by \eqref{est3} and  
$$|\partial_\lambda\Phi(\lam_t)-\partial_\lambda\Phi(\lambda_k^0)|
 \le \frac12 c_\beta r^\beta$$
 by \eqref{est2}, since $\lam_t\in D_k$. Substituting this into \eqref{est4} yields
$$ |\Phi(\lambda)-\Phi(\lam')| \ge \shalf c_\beta r^\beta|\lambda - \lambda'|>0,$$
hence $\Phi$ is injective on $D_k$.
Since $\Phi$ is holomorphic and
$$ |\partial_\lambda\Phi_\lambda|\ge \frac12 c_\beta r^\beta>0,
 \ \ \text{for} \ \lam\in D_k,$$
it follows that
$\Phi:D_k\to \Phi(D_k)$
is biholomorphic. Consequently, there exists a holomorphic inverse branch
$ H_k:\Phi(D_k)\to D_k$
such that $$ \Phi(H_k(w))=w\ \ \text{for all }\ w\in\Phi(D_k).$$
Since
$ \Phi(\lambda_k^0)=0,$
we also have
$H_k(0)=\lambda_k^0.$
This completes the proof.
\end{proof}

\subsection{Average Sobolev norm estimates}

\begin{theorem}\label{EnergyTHM}
Let $\{f_j^\lambda\}_{j\in A}$ be a parametrized holomorphic conformal IFS satisfying smoothness Assumptions {\rm (HA1)-(HA4)} and the transversality condition {\rm (T)} on $U \subset \mathbb {C}$.
Let $\{\mu_\lambda\}_{\lambda\in U}$ be a collection of finite Borel measures on $\Omega$ satisfying {\rm (M)}. Fix $\lambda_0\in U$, $\beta>0$, $\gamma>0$, $\varepsilon>0$, and $q>1$ such that
$$
2+2\gamma+\varepsilon < q < 2+\theta.
$$
Here $\theta$ is from Condition {\em (M)}.
Then there exists a sufficiently small open neighborhood $J\subset U$ containing $\lambda_0$ such that for every smooth function $\rho \in C_c^\infty (\mathbb{C})$  with
$$ 0\le \rho \le 1 \qquad \text{and} \qquad
\operatorname{supp}(\rho)\subset J,$$
there exist constants $\widetilde{C}_1>0$ and $\widetilde{C}_2>0$ such that
\beq \label{want:est} \int_J \|\nu_\lambda\|_{2,\gamma}^{2}\,\rho(\lambda)\, dA(\lambda)
\le \widetilde{C}_1\, \Ek_{q(1+5\beta)}(\mu_{\lambda_0},d_{\lambda_0})
+\widetilde{C}_2,
\eeq
where $\nu_\lambda = (\Pi^\lambda)_*\mu_\lambda$.
\end{theorem}

 We follow the approach of \cite{BSSS, PS} (see also \cite{BSSS2}),
 with the modifications needed for complex parameters and complex-valued projections.

Throughout the section, for two non-negative quantities $X$ and $Y$, we write
$ X\preceq Y $ if there exist constants $A,B>0$, depending only on the fixed parameters of the theorem, such that $ X\le AY+B.$
We write $ X\asymp Y $ if $X\preceq Y$ and $Y\preceq X$. The constants may depend on 
 the parameters in the statement of the theorem, as well as on $\lam_0, U, J$, the constants defined in the course of the proof using the latter, and on the fixed constants of the IFS, but they must be
 independent of $j,\omega_1,\omega_2$, and $r=d_{\lambda_0}(\omega_1,\omega_2)$.

Let $\psi$ be a Littlewood-Paley function on
$\mathbb C\simeq\mathbb R^2$. More precisely, we choose
$\psi\in \mathcal S(\mathbb C)$
such that $\widehat{\psi}(\xi)\ge 0,$
$ \operatorname{supp}(\widehat{\psi}) \subset
 \{\xi\in\mathbb C:1\le |\xi|\le 4\},$
and $ \sum_{j\in\mathbb Z}\widehat{\psi}(2^{-j}\xi)=1$
 for every  $\xi\in\mathbb C\setminus\{0\}.$
Here $\mathcal S(\mathbb C)$ denotes the Schwartz class on
$\mathbb C\simeq\mathbb R^2$.
Since $\psi$ is a Schwartz function, for every $p>0$ there exists a constant $C_p>0$ such that
\begin{equation} \label{rapid}
 |\psi(z)| \le C_p(1+|z|)^{-p} \qquad\text{for all } z\in\mathbb C.
\end{equation}
We also note that $0\notin \operatorname{supp}(\widehat{\psi})$ implies
\begin{equation}\label{eqpsizeromean}
 \int_{\mathbb C}\psi(z)\,dA(z)  =  \widehat{\psi}(0)  =  0.
\end{equation}
Finally, since $\psi\in\mathcal S(\mathbb C)$, all its first-order real partial derivatives are bounded, hence there exists $L>0$ such that
\begin{equation} \label{Lip-bound}
 |\psi(z)-\psi(w)|  \le  L|z-w|
 \qquad\text{for all } z,w\in\mathbb C.
\end{equation}
By the Littlewood-Paley decomposition on $\mathbb C\simeq \mathbb R^2$,  see \cite[Lemma 4.1]{PS} or \cite[Lemma 18.6]{PM}, we have
\begin{eqnarray}\notag
\int_J \|\nu_\lambda\|_{2,\gamma}^{2}\rho(\lambda)\,dA(\lambda)
& \preceq & \int_J
\sum_{j=-\infty}^{\infty} 2^{2j\gamma}
\int_{\mathbb C} (\psi_{2^{-j}}*\nu_\lambda)(z)\,d\nu_\lambda(z)\,
\rho(\lambda)\,dA(\lambda),  \\
& = &  \sum_{j=-\infty}^{\infty} 2^{2j\gamma} \int_J \int_{\mathbb C} (\psi_{2^{-j}}*\nu_\lambda)(z)\,d\nu_\lambda(z)\,
\rho(\lambda)\,dA(\lambda) \label{eqLPenergy},
\end{eqnarray}
where
$$ \psi_{2^{-j}}(z):=2^{2j}\psi(2^jz), \qquad z\in\mathbb C.$$
Exchanging the order of summation and integration is justified, since 
$$
\int_{\mathbb C} (\psi_{2^{-j}}*\nu_\lambda)(z)\,d\nu_\lambda(z) = \int_\C \what \psi(2^{-j}\zeta)\,|\what\nu(\zeta)|^2\,d\zeta\ge 0,
$$
see \cite[Lemma 4.1]{PS}.
Let $\gamma_2<1$ be the uniform upper contraction constant from Assumption (\rm HA4), and denote
$$ \kappa:=-\log_2\gamma_2>0, \qquad Q:=\log_2 e$$
for convenience.
Choose $\xi>0$ small enough so that
$$  2(5+Qc)\xi<\varepsilon $$
and
\begin{equation}\label{eqxichoice}
 0<\frac{5+2\gamma}{\kappa-Q\xi}< \frac{\varepsilon}{2(5+Qc)\xi}.
\end{equation}
Choose a convex neighbourhood $J\Subset U$ of $\lambda_0$ so small that
\beq \label{def:J}
J\subset B(\lambda_0,\xi),\ \ \  2c(\operatorname{diam}J)^\theta\le \xi,
\eeq
and the estimates from Proposition \ref{projectionregularity} 
and the transversality bound \eqref{conditiontransbeta} hold on $J$.
Here the constants $c$ and $\theta$ are from Condition (M).

It is enough to consider in \eqref{eqLPenergy} the sum over $j\ge0$. Indeed, since
$$ |(\psi_{2^{-j}}*\nu_\lambda)(z)|\le C2^{2j},\qquad j<0,$$
the sum in \eqref{eqLPenergy} over negative $j$ is dominated by $\sum_{j<0}2^{2j\gamma}2^{2j}<\infty$,
which  is absorbed into $\wt C_2$.
We now calculate for $\lambda\in J$ and $j\ge0$:
\begin{align}
\int_{\mathbb C} (\psi_{2^{-j}}*\nu_\lambda)(z)\,d\nu_\lambda(z)
&= 2^{2j}\int_{\mathbb C}\int_{\mathbb C}
\psi(2^j(z-y))\,d\nu_\lambda(y)\,d\nu_\lambda(z) \notag\\
&=2^{2j}\int_{\Omega}\int_{\Omega}\psi\!\left(
2^j(\Pi^\lambda(\omega_1)-\Pi^\lambda(\omega_2))\right)
\,d\mu_\lambda(\omega_1)\,d\mu_\lambda(\omega_2). \notag
\end{align}
For a fixed symbol $1\in\mathcal A$, denote by $1^\infty$ the infinite sequence $1^\infty=(1,1,1,\ldots).$
 We are going to perform a ``truncation'' at some level $n=\wt c j$, to be specified later, replacing $\om_1$ and $\om_2$ by
$\om_1|n\,1^\infty$ and $\om_2|n\, 1^\infty$ respectively, and estimating the error using the Lipschitz bound \eqref{Lip-bound}.
We have
\begin{align}
&\int_{\mathbb C} (\psi_{2^{-j}}*\nu_\lambda)(z)\,d\nu_\lambda(z)
\notag\\ &\le 2^{2j} \int_{\Omega}\int_{\Omega} \psi\!\left(
2^j(\Pi^\lambda(\omega_1|n\,1^\infty)
-\Pi^\lambda(\omega_2|n\,1^\infty))\right)
\,d\mu_\lambda(\omega_1)\,d\mu_\lambda(\omega_2)\notag\\
&\quad+2^{2j}\int_{\Omega}\int_{\Omega}\Bigl|\psi\!\left(
2^j(\Pi^\lambda(\omega_1)-\Pi^\lambda(\omega_2))\right)
\notag\\&\hspace{4.2cm}
-\psi\!\left(2^j(\Pi^\lambda(\omega_1|n\,1^\infty)
-\Pi^\lambda(\omega_2|n\,1^\infty))\right)\Bigr|
\,d\mu_\lambda(\omega_1)\,d\mu_\lambda(\omega_2). \notag
\end{align}
Using the Lipschitz estimate for $\psi$, we get that the last expression is bounded by
\begin{align} 
&2^{2j} \sum_{\mathbf i\in\mathcal A^n} \sum_{\mathbf k\in\mathcal A^n} \psi\!\left(2^j(\Pi^\lambda(\mathbf i1^\infty)-\Pi^\lambda(\mathbf k1^\infty))\right)
\mu_\lambda([\mathbf i])\mu_\lambda([\mathbf k])\notag\\
&\quad+ 2^{2j} \int_{\Omega}\int_{\Omega} L2^j
\Bigl( |\Pi^\lambda(\omega_1)-\Pi^\lambda(\omega_1|n\,1^\infty)|
+|\Pi^\lambda(\omega_2)-\Pi^\lambda(\omega_2|n\,1^\infty)|\Bigr)
\,d\mu_\lambda(\omega_1)\,d\mu_\lambda(\omega_2). \notag
\end{align}
By the uniform contraction assumption (\rm HA4), we have
$$|\Pi^\lambda(\omega)-\Pi^\lambda(\omega|n\,1^\infty)|
 \le C2^{-\kappa n}.$$
Therefore, absorbing constants into $C$, we obtain
$$
\int_{\mathbb C}
(\psi_{2^{-j}}*\nu_\lambda)(z)\,d\nu_\lambda(z) \le
2^{2j} \sum_{\mathbf i\in\mathcal A^n} \sum_{\mathbf k\in\mathcal A^n} \psi\!\left(
2^j(\Pi^\lambda(\mathbf i1^\infty)-\Pi^\lambda(\mathbf k1^\infty))
\right) \mu_\lambda([\mathbf i])\mu_\lambda([\mathbf k]) \notag
+ C2^{3j-\kappa n}.
$$
Choose $\widetilde c\ge1$ such that
\begin{equation}\label{ctildechoicecomplex}
 \frac{5+2\gamma}{\kappa-Q\xi} < \widetilde c <
 \frac{\varepsilon}{2Q(2+c)\xi}.
\end{equation}
Such a choice is possible by \eqref{eqxichoice}, since $2Q = 2\log_2 e<5$. We emphasize that ``generic'' constants in the proof below are allowed
to depend on $\xi$ and $\wt c$. Set
$$n=n(j):=\widetilde c j.$$
If necessary, one may replace $\widetilde c j$ by its integer part; this only changes the constants.

We now define  the ``adjustment kernel,'' in order to reduce the integration with respect to $\mu_\lam$ to the integration with respect to $\mu_{\lam_0}$,
independent of the parameter. (This is a key innovation introduced in \cite{BSSS}.)
Define
$$ e_j:\Omega\times\Omega\times J\to\mathbb R $$
by
\begin{equation} \label{def:error}
e_j(\omega_1,\omega_2,\lambda) :=
\begin{cases}
\dfrac{ \mu_\lambda([\omega_1|n])\mu_\lambda([\omega_2|n])
}{ \mu_{\lambda_0}([\omega_1|n])\mu_{\lambda_0}([\omega_2|n])
}, & \text{if }
\mu_{\lambda_0}([\omega_1|n])\mu_{\lambda_0}([\omega_2|n])\neq0,
\\[3mm] 1, & \text{otherwise}.
\end{cases}
\end{equation}
Recalling (M),  \eqref{def:J}, and $n=\widetilde c j$, we have
\begin{align}\label{Errorbnd}  e_j(\omega_1,\omega_2,\lambda)
 &\le e^{2c|\lambda-\lambda_0|^\theta n}
 \notag\\ &\le e^{\xi n} = 2^{Q\xi n}= 2^{Q\xi \widetilde c j}
\end{align}
for all $\omega_1,\omega_2\in\Omega$ and all $\lambda\in J$.
Note also that by (M), if $\mathbf i\in \Omega^*$ is a fixed finite word, then
$$ \mu_{\lambda_0}([\mathbf i])=0  \quad\Longleftrightarrow\quad
 \mu_\lambda([\mathbf i])=0 $$
for all $\lambda\in J$. Denote
$$\mathcal A_n'  := \left\{ \mathbf i\in\mathcal A^n:
 \mu_{\lambda_0}([\mathbf i])\neq 0 \right\}.$$
We have, therefore, noting that now the integral is with respect to $\mu_{\lambda_0}$,
\begin{align}
\int_{\mathbb C} (\psi_{2^{-j}}*\nu_\lambda)(z)\,d\nu_\lambda(z)
&\le 2^{2j} \sum_{\mathbf i\in\mathcal A_n'} \sum_{\mathbf k\in\mathcal A_n'} \psi\!\left( 2^j(\Pi^\lambda(\mathbf i1^\infty)-\Pi^\lambda(\mathbf k1^\infty)) \right)
\frac{\mu_\lambda([\mathbf i])\mu_\lambda([\mathbf k])}
{\mu_{\lambda_0}([\mathbf i])\mu_{\lambda_0}([\mathbf k])}
\mu_{\lambda_0}([\mathbf i])\mu_{\lambda_0}([\mathbf k])
\notag\\&\quad+C2^{3j-\kappa\widetilde c j}\notag\\
&=2^{2j} \int_\Omega\int_\Omega
\psi\!\left(2^j(\Pi^\lambda(\omega_1|n\,1^\infty)
-\Pi^\lambda(\omega_2|n\,1^\infty))\right)
e_j(\omega_1,\omega_2,\lambda)\, d\mu_{\lambda_0}(\omega_1)d\mu_{\lambda_0}(\omega_2)
\notag\\[1ex] &\quad+ C2^{3j-\kappa\widetilde c j}. \notag
\end{align}
This implies
\begin{align}
\int_{\mathbb C} (\psi_{2^{-j}}*\nu_\lambda)(z)\,d\nu_\lambda(z)
&\le 2^{2j} \int_\Omega\int_\Omega
\psi\!\left(2^j(\Pi^\lambda(\omega_1)-\Pi^\lambda(\omega_2))
\right)e_j(\omega_1,\omega_2,\lambda)\,
d\mu_{\lambda_0}(\omega_1)d\mu_{\lambda_0}(\omega_2)\notag\\
&\quad+2^{2j}\int_\Omega\int_\Omega \Bigl|
\psi\!\left(2^j(\Pi^\lambda(\omega_1)-\Pi^\lambda(\omega_2))
\right)\notag\\&-\psi\!\left(2^j(\Pi^\lambda(\omega_1|n1^\infty)
-\Pi^\lambda(\omega_2|n1^\infty))\right)
\Bigr|\times e_j(\omega_1,\omega_2,\lambda)\,
d\mu_{\lambda_0}(\omega_1)d\mu_{\lambda_0}(\omega_2)
\notag\\&\quad+C2^{3j-\kappa\widetilde c j}.
\end{align}
Estimating the second integral, similarly as before, using the Lipschitz estimate \eqref{Lip-bound} for $\psi$ and the contraction estimate
\eqref{Errorbnd},
we get
\begin{align} \int_{\mathbb C} (\psi_{2^{-j}}*\nu_\lambda)(z)\,d\nu_\lambda(z)&\le 2^{2j} \int_\Omega\int_\Omega
\psi\!\left(2^j(\Pi^\lambda(\omega_1)-\Pi^\lambda(\omega_2))
\right)e_j(\omega_1,\omega_2,\lambda)\,
d\mu_{\lambda_0}(\omega_1)d\mu_{\lambda_0}(\omega_2)
\notag\\ &\quad+ C2^{3j-\kappa\widetilde c j}
\left(1+2^{Q\xi\widetilde c j}\right). \label{eqconvolutionfinal}
\end{align}
Note that
\beq \label{eqerr}
C2^{3j-\kappa\widetilde c j}\left(1+2^{Q\xi\widetilde c j}\right)\preceq 2^{(3+Q\xi\wt c - \kappa \wt c)j} \le 2^{(-2-2\gam)j},
\eeq
since $\wt c(\kappa-Q\xi)\ge 5+2\gamma$ by \eqref{ctildechoicecomplex}.

Combining \eqref{eqerr} with \eqref{eqLPenergy} and \eqref{eqconvolutionfinal}, and recalling that the sum over $j<0$ in \eqref{eqLPenergy} converges, we obtain
\begin{align}
\int_J \|\nu_\lambda\|_{2,\gamma}^{2}\rho(\lambda)\,dA(\lambda)
&\preceq \sum_{j=0}^{\infty} 2^{2j\gamma} \int_J
\int_{\mathbb C} (\psi_{2^{-j}}*\nu_\lambda)(z)\,d\nu_\lambda(z)\,
\rho(\lambda)\,dA(\lambda) \notag\\ &\preceq
 \sum_{j=0}^{\infty} 2^{2j\gamma}  \int_J
\bigg[2^{2j}\! \iint\limits_{\Om\times\Om}
\psi\bigl(2^j(\Pi^\lambda(\omega_1)-\Pi^\lambda(\omega_2))
\bigr)\notag
e_j(\omega_1,\omega_2,\lambda)\,
d\mu_{\lambda_0}(\omega_1)d\mu_{\lambda_0}(\omega_2)\notag\\
&\hspace{1cm}+ 2^{(-2-2\gam)j}
\bigg]\rho(\lambda)\,dA(\lambda)\notag\\
& = \sum_{j=0}^{\infty} 2^{2j\gamma} 
2^{2j}\! \int_J \iint\limits_{\Om\times\Om}
\psi\bigl(2^j(\Pi^\lambda(\omega_1)-\Pi^\lambda(\omega_2))
\bigr)\notag
e_j(\omega_1,\omega_2,\lambda)\,
d\mu_{\lambda_0}(\omega_1)d\mu_{\lambda_0}(\omega_2)\notag\\
& \quad+ \sum_{j=0}^{\infty}
2^{-2j}\int_J \rho(\lambda)\,dA(\lambda). \notag
\end{align}
Since $\rho$ is compactly supported in $J$, the last term is bounded. Hence, after absorbing this bounded quantity into the implicit constant and changing the order of
integration, we get
\begin{align}\label{eqenergyreduction}
\int_J \|\nu_\lambda\|_{2,\gamma}^{2}\rho(\lambda)\,dA(\lambda)
&\preceq \sum_{j=0}^{\infty} 2^{j(2\gamma+2)}
\iint\limits_{\Omega\times\Omega} \left| \int_J
\psi\!\left(2^j(\Pi^\lambda(\omega_1)-\Pi^\lambda(\omega_2))
\right)e_j(\omega_1,\omega_2,\lambda)\rho(\lambda)\,dA(\lambda)
\right| \notag\\
&\hspace{8cm}
 d\mu_{\lambda_0}(\omega_1)d\mu_{\lambda_0}(\omega_2).
\end{align}

To finish the proof of Theorem \ref{EnergyTHM}, it is enough to
prove the following proposition. Recall that $\xi$ is chosen by
\eqref{eqxichoice}, and 
  $J\Subset U$ is  convex and sufficiently small, so that \eqref{def:J} is satisfied
 and the estimates from Proposition \ref{projectionregularity} 
and the transversality bound \eqref{conditiontransbeta} hold on $J$.

\begin{proposition}\label{propparameterintegral} {\em 
 Suppose that we are in the setting of Theorem \ref{EnergyTHM}.
There exists a constant $C$, independent of $j,\om_1,\om_2$, such that for any distinct
$\omega_1,\omega_2\in\Omega$ and any $j\in\mathbb N$, we have
\beq \label{parameterintegral}
\left| \int_J\psi\!\left( 2^j(\Pi^\lambda(\omega_1)-\Pi^\lambda(\omega_2))
\right) e_j(\omega_1,\omega_2,\lambda)\rho(\lambda)\,dA(\lambda)
\right| \le
C\,\widetilde c j\, 2^{Q(2+c)\xi\widetilde c j}
\left(1+2^j d_{\lambda_0}(\omega_1,\omega_2)^{1+5\beta}
\right)^{-q}.
\eeq
}
\end{proposition}

\begin{proof}[Derivation of Theorem~\ref{EnergyTHM} assuming the proposition]
If \eqref{parameterintegral} holds, then by
\eqref{eqenergyreduction} we obtain
\begin{align}
\int_J \|\nu_\lambda\|_{2,\gamma}^{2}\rho(\lambda)\,dA(\lambda)
&\preceq C\widetilde c \sum_{j=0}^{\infty}
j\,2^{j(2\gamma+2)} 2^{Q(2+c)\xi\widetilde c j} \notag\\
&\quad\times \int_\Omega\int_\Omega
\left(1+2^j d_{\lambda_0}(\omega_1,\omega_2)^{1+5\beta}
\right)^{-q} d\mu_{\lambda_0}(\omega_1)d\mu_{\lambda_0}(\omega_2).
\end{align}
Using the definition of  energy, we have
$$\int_\Omega\int_\Omega\left(
1+2^j d_{\lambda_0}(\omega_1,\omega_2)^{1+5\beta}\right)^{-q}
d\mu_{\lambda_0}(\omega_1)d\mu_{\lambda_0}(\omega_2)\le
2^{-jq}\Ek_{q(1+5\beta)}(\mu_{\lambda_0},d_{\lambda_0}).$$
Therefore,
\begin{align}
\int_J\|\nu_\lambda\|_{2,\gamma}^{2}\rho(\lambda)\,dA(\lambda)
&\preceq C\widetilde c
\sum_{j=0}^{\infty}j\,2^{j(2\gamma+2+Q(2+c)\xi\widetilde c-q)}
\Ek_{ q(1+5\beta)}(\mu_{\lambda_0},d_{\lambda_0})\notag\\&\le
C\widetilde c \sum_{j=0}^{\infty}
j\,2^{j(2\gamma +2+\varepsilon/2-q)}\Ek_{q(1+5\beta)}(\mu_{\lambda_0},d_{\lambda_0})\notag\\&\le C\widetilde c
\sum_{j=0}^{\infty} j\,2^{-\varepsilon j/2}
\Ek_{q(1+5\beta)}(\mu_{\lambda_0},d_{\lambda_0}).
\end{align}
Here we used \eqref{ctildechoicecomplex}, which gives
$Q(2+c)\xi\widetilde c\le \frac{\varepsilon}{2},$
and the assumption $ q>2+2\gamma+\varepsilon. $
Since
$$ \sum_{j=0}^{\infty}j\,2^{-\varepsilon j/2}<\infty,$$
the estimate \eqref{want:est} follows, and Theorem \ref{EnergyTHM} is proved.
\end{proof}

\subsection{Proof of Proposition \ref{propparameterintegral}}
This proof is rather long and technical; it is here that most of the specifics of complex-valued IFS and complex parameter dependence appear.

\smallskip

Fix distinct $\omega_1,\omega_2\in\Omega$, and put
$r=d_{\lambda_0}(\omega_1,\omega_2).$
For short, write $ e_j(\lambda):=e_j(\omega_1,\omega_2,\lambda)$. Recall that  $J\Subset U$ is  a convex open neighbourhood of $\lam_0$
on which the estimates \eqref{est1} and \eqref{eqprojectionderivativevariation}, as well as the transversality bound, are satisfied.
Let $\rho \in C_c^\infty (\mathbb{C})$  be a smooth function, such that 
$0\le \rho \le 1$ and $\supp(\rho)\subset J$, as in the assumptions of Theorem~\ref{EnergyTHM}.
Let $I=\operatorname{supp}(\rho)$.
Since $J$ is open and $I$ is compact, there exists $K=K(\rho)\ge1$ such that
$ N_{2K^{-1}}(I)\subset J$.

We may assume, without loss of generality, that
\beq\label{eqnontrivialcaseA11}
2^j r^{1+5\beta}>1.
\eeq
Indeed, if $2^j r^{1+5\beta}\le1$, then, using the bound $|e_j(\lambda)|\le 2^{Q\xi\widetilde c j},$
we get
$$
\left|\int_J\psi\!\left(
2^j(\Pi^\lambda(\omega_1)-\Pi^\lambda(\omega_2))\right)
e_j(\lambda)\rho(\lambda)\,dA(\lambda)\right|
\le\|\psi\|_\infty \|\rho\|_\infty A(J)\,
2^{Q\xi\widetilde c j}
$$
and the desired estimate follows after increasing $C$.
Let
$$\varphi\in C_c^\infty(\mathbb C),  \qquad  0\le \varphi\le1,$$
be such that $$  \varphi\equiv1 \quad \text{on}\ \  B(0,1/2),~\text{and}~ \operatorname{supp}(\varphi)\subset B(0,1).$$
Define $$\Phi(\lam)=\Phi_\lambda(\omega_1,\omega_2) :=
 \frac{\Pi^\lambda(\omega_1)-\Pi^\lambda(\omega_2)}{r}\,.$$
 Near the zeros, we will use the ``isolating complex zeros'' lemma and the property \eqref{eqpsizeromean}.
We write
\begin{align}
&\int_J \rho(\lambda)\psi\!\left(
2^j(\Pi^\lambda(\omega_1)-\Pi^\lambda(\omega_2))\right)
e_j(\lambda)\,dA(\lambda)\notag\\&=\int_J \rho(\lambda)
\psi(2^jr\Phi(\lam)) e_j(\lambda)
\varphi(Kc_\beta^{-1}r^{-\beta}\Phi(\lam)) \,dA(\lambda)
\notag\\ &\quad+ \int_J \rho(\lambda)
\psi(2^jr\Phi(\lam)) e_j(\lambda)
\left[1-\varphi(Kc_\beta^{-1}r^{-\beta}\Phi(\lam))
\right] \,dA(\lambda) \notag\\ &=: A_1+A_2,
\end{align}
where $c_\beta$ is the constant from \eqref{conditiontransbeta}.
We first estimate $A_2$. The factor
$$ 1-\varphi(Kc_\beta^{-1}r^{-\beta}\Phi(\lam))~\text{is zero whenever}~|Kc_\beta^{-1}r^{-\beta}\Phi(\lam)|\le \frac12.$$
Thus, on the support of the integrand in $A_2$, we have $|\Phi(\lam)| \ge \frac12 K^{-1}c_\beta r^\beta$, whence
$  |2^jr\Phi(\lam)|  \ge  \frac12 K^{-1}c_\beta 2^j r^{1+\beta}. $
By the rapid decay of $\psi$, see \eqref{rapid}, 
$$ |\psi(2^jr\Phi(\lam))| \le C_q
 \left( 1+\shalf K^{-1}c_\beta 2^j r^{1+\beta}
 \right)^{-q}.$$
Using also
$|e_j(\lambda)|\le 2^{Q\xi\widetilde c j},$
we obtain
$$
|A_2|\le  C_q
\int_J |\rho(\lambda)|\,|e_j(\lambda)|
\left(1+\shalf K^{-1}c_\beta 2^j r^{1+\beta}
\right)^{-q} \,dA(\lambda)
\preceq 2^{Q\xi\widetilde c j}
\left(1+2^j r^{1+\beta}\right)^{-q}.
$$
Since  $0<r\le1$, we have
$ r^{1+\beta}\ge r^{1+5\beta}.$
Thus,
$\left(1+2^j r^{1+\beta}\right)^{-q}\le \left(1+2^j r^{1+5\beta}\right)^{-q}$, and
consequently,
$$ |A_2| \preceq C\,2^{Q\xi\widetilde c j}
 \left(1+2^j r^{1+5\beta}\right)^{-q}.$$
This is bounded by the right-hand side of
\eqref{parameterintegral}, after increasing $C$. 

Now, it remains
to estimate $A_1$. Here, Proposition~\ref{prop:isolate} plays an important role.
Recall that
$$ A_1=\int_J\rho(\lambda)\,\psi(2^j r\Phi(\lam))\,
e_j(\lambda)\,\phi(Kc_\beta^{-1}r^{-\beta}\Phi(\lam))\,dA(\lambda).$$
Let
$$\mathcal J_\beta:=\left\{
\lambda\in J:|\Phi(\lam)|<K^{-1}c_\beta r^\beta \right\}$$
be the ``small-value set,'' as in  Proposition~\ref{prop:isolate}.
Since
$\operatorname{supp}(\phi)\subset B(0,1),$
the integrand in $A_1$ is supported on
$\mathcal J_\beta\cap I$, where $I=\supp(\rho)$.

Next, we split the ``small-value set'' into the ``very small-value set''
and the remaining part. Namely, define
$$ S_\beta :=
\left\{\lambda\in I: |\Phi(\lam)|\le   \squart a_\beta c_\beta r^{3\beta} \right\},$$
again as in  Proposition~\ref{prop:isolate}, and decompose
$$ \mathcal J_\beta\cap I=S_\beta
\cupdot\bigl((\mathcal J_\beta\cap I)\setminus S_\beta\bigr).$$
By Proposition~\ref{prop:isolate}, the set $S_\beta$ can be covered by finitely many zero-centred
disks
$$ D_k:=B(\lambda_k^0,\shalf a_\beta r^{2\beta}),
\qquad k=1,\ldots,N_\beta, $$
where
$ \Phi_{\lambda_k^0}=0.$
Moreover, 
$N_\beta\le C_Ja_\beta^{-2}r^{-4\beta}.$
Also, on each $D_k$ holds
$|\Phi(\lam)| \le \frac12K^{-1}c_\beta r^\beta.$

Let $\chi\in C_c^\infty(\mathbb C)$ be such that
$$ 0\le \chi\le 1, \qquad \chi(z)\equiv 1 \ \text{for } |z|\le \squart a_\beta,\ \ \ \ \mbox{and}\ \ \ \supp(\rho) 
\subset B(0, \shalf a_\beta).$$
For $k=1,\ldots,N_\beta$, define
$$\chi_k(\lam):=\chi\!\left(r^{-2\beta}(\lam-\lam_k^0)\right),$$
so that
$\operatorname{supp}(\chi_k)\subset D_k.$
After normalising 
$
 \eta_k:= \chi_k/\sum_{j=1}^{N_\beta} \chi_k,
$
we obtain  a smooth partition of unity on a neighbourhood of $S_\beta$: functions $\eta_k\in C_c^\infty(\mathbb C)$, $k\le N_\beta$, such that
$$ 0\le \eta_k\le 1,\qquad \operatorname{supp}(\eta_k)\subset D_k, 
\qquad  0 \le \sum_{k=1}^{N_\beta}\eta_k(\lambda) \le 1\quad \mbox{for all}\ \lam\in \C,
$$ and
$$\sum_{k=1}^{N_\beta}\eta_k(\lambda) \equiv 1 \quad
\text{for all } \lambda\in S_\beta. $$

We now decompose $A_1$ as follows:
$$\begin{aligned}
A_1 &= \sum_{k=1}^{N_\beta}
\int_J \rho(\lambda)\eta_k(\lambda)
\psi(2^jr\Phi(\lam)) e_j(\lambda)
\phi(Kc_\beta^{-1}r^{-\beta}\Phi(\lam)) \,dA(\lambda)
\\ &\quad+\int_J \rho(\lambda)
\Bigl(\textstyle{1-\sum\limits_{k=1}^{N_\beta}\eta_k(\lambda)}\Bigr)
\psi(2^jr\Phi(\lam))e_j(\lambda)
\phi(Kc_\beta^{-1}r^{-\beta}\Phi(\lam))\,dA(\lambda)
\\&=:\sum_{k=1}^{N_\beta}A_1^{(k)}+B.\end{aligned}$$
  
  Let us first estimate $B$,  which is similar to the estimate of $A_2$ above. On the support of the integrand in $B$, we have
$ \phi(Kc_\beta^{-1}r^{-\beta}\Phi(\lam))\neq 0.$
Since $\operatorname{supp}(\phi)\subset B(0,1)$, this implies
$|\Phi(\lam)|<K^{-1}c_\beta r^\beta,$
and hence $ \lambda\in \mathcal J_\beta .$
Moreover, since $\rho$ is supported on
$I=\operatorname{supp}(\rho),$ we also have $\lambda\in I$ on the support of the integrand.
On the other hand, the factor
$1-\sum_{k=1}^{N_\beta}\eta_k(\lambda)$
can be non-zero only away from the region where the partition of unity is equal to one, hence
$$  \lambda\in (\mathcal J_\beta\cap I)\setminus S_\beta.$$
By the definition of $S_\beta$, this gives
$ |\Phi(\lam)|> \squart a_\beta c_\beta r^{3\beta}$
on the support of the integrand in $B$.
It follows that
$$|2^jr\Phi(\lam)|\ge  \squart a_\beta c_\beta 2^j r^{1+3\beta}.$$
Hence, by the rapid decay of $\psi$, 
$$|\psi(2^jr\Phi(\lam))| \le C_q
 \left(1+ \squart a_\beta c_\beta 2^j r^{1+3\beta}\right)^{-q}.$$
Using \eqref{Errorbnd} and the boundedness of $\rho$ and $\phi$, we obtain
$$ \begin{aligned}
 |B| &\le C_q \int_J |\rho(\lambda)|
 \Bigl|\textstyle{1-\sum\limits_{k=1}^{N_\beta}\eta_k(\lambda)}\Bigr| |e_j(\lambda)|\,
 |\psi(2^jr\Phi(\lam))|\,|\phi(Kc_\beta^{-1}r^{-\beta}\Phi(\lam))|\,dA(\lambda)\\&\preceq 2^{Q\xi \tilde c j} \left(1+ \squart a_\beta c_\beta 2^j r^{1+3\beta}\right)^{-q}.
\end{aligned}$$
Absorbing $ \squart a_\beta c_\beta$ into the constant, we get
\beq \label{eq:Bbound}
|B| \le  C\,2^{Q\xi \tilde c j}
 \left(1+2^j r^{1+3\beta}\right)^{-q}.
 \eeq
 Since  $0<r\le1$, we have
$r^{1+3\beta}\ge r^{1+5\beta}$,
 hence $|B|$ is dominated by the right-hand side of \eqref{parameterintegral}, as desired.

Now we turn to estimating the integrals $A_1^{(k)}$. We estimate one typical term uniformly in $k$. The sum over
$k\le N_\beta$ will then be controlled using
$N_\beta\le C_Ja_\beta^{-2}r^{-4\beta}.$

For simplicity, we fix $k=1$. Let $\lambda_1^0$ be the corresponding zero, so that
$\Phi(\lambda_1^0)=0.$
Recall that
$$ D_1=B(\lambda_1^0, \shalf a_\beta r^{2\beta}).$$
By Proposition~\ref{prop:isolate}, on $D_1$ we have
\begin{equation}\label{eqPhismallonD1}
 |\Phi(\lam)| \le
 \frac12 K^{-1}c_\beta r^\beta .
\end{equation}
Moreover,
\begin{equation}\label{eqderivativeboundsonD1}
 \frac12 c_\beta r^\beta  \le
 |\partial_\lambda\Phi(\lam)| \le C_{\beta,1}r^{-\beta}
 \qquad\text{for all } \lambda\in D_1 .
\end{equation}
Since $\operatorname{supp}(\eta_1)\subset D_1$, it follows from
\eqref{eqPhismallonD1} that
$$ |Kc_\beta^{-1}r^{-\beta}\Phi(\lam)|\le \frac12 \qquad
 \text{on } \operatorname{supp}(\eta_1).$$
Since $\phi\equiv 1$ on $B(0,1/2)$, we obtain
\begin{equation}\label{eqcutoffidentity}
 \eta_1(\lambda) =\eta_1(\lambda)\,
 \phi(Kc_\beta^{-1}r^{-\beta}\Phi(\lam)).
\end{equation}
Therefore, by the definition of $A_1^{(1)}$ and \eqref{eqcutoffidentity}, we have
\begin{equation}\label{eqA11beforechange}
 A_1^{(1)} = \int_J\rho(\lambda)\eta_1(\lambda)e_j(\lambda)
 \psi(2^jr\Phi(\lam))\,dA(\lambda).
\end{equation}
We now make a change of variable. By  Proposition~\ref{prop:isolate}, the map
$\lambda\mapsto \Phi(\lam) $
is biholomorphic on $D_1$ and there exists a holomorphic inverse branch
$$ H_1:\Phi(D_1)\to D_1$$
such that
 $$\Phi(H_1(w))=w  \qquad \text{for all } w\in \Phi(D_1),$$
and, since $\Phi(\lambda_1^0)=0$, we have
$
 H_1(0)=\lambda_1^0.
$
Thus, on the support of $\eta_1$, we may write
\begin{equation}\label{eqchangeofvariable}
 w=\Phi(\lam), \qquad \lambda=H_1(w).
\end{equation}
Here $w=u+iv\in\mathbb C$ and $dA(w)=du\,dv$. Since $H_1$ is conformal,
the Jacobian is
\begin{equation}\label{eqjacobian}
 dA(\lambda)=|H_1'(w)|^2\,dA(w).
\end{equation}
Using \eqref{eqchangeofvariable} and \eqref{eqjacobian} in
\eqref{eqA11beforechange}, we obtain
\begin{align}\label{eqA11change}
 A_1^{(1)} &=\int_{\Phi(D_1)}
 \rho(H_1(w))\,\eta_1(H_1(w))\,e_j(H_1(w))\, \psi(2^jrw)\,
 |H_1'(w)|^2\,dA(w) \notag\\&=\int_{\mathbb C} F_1(w)\,\psi(2^jrw)\,dA(w),
\end{align}
where $F_1$ is defined by
\begin{equation}\label{eqF1definition}
 F_1(w):=\rho(H_1(w))\,\eta_1(H_1(w))\, e_j(H_1(w))\, |H_1'(w)|^2,\quad w\in \Phi(D_1),
\end{equation}
 and $F_1(w)\equiv 0$ outside of $\Phi(D_1)$.
Differentiating the identity $\Phi(H_1(w)) \equiv w$, we get
\beq \label{DH1}
H_1'(w)=\frac{1}{\partial_\lambda\Phi(H_1(w))}.
\eeq
Since $H_1(w)\in D_1$, the lower bound in
\eqref{eqderivativeboundsonD1} gives 
\beq \label{H1bound}
 |H_1'(w)|\le 2c_\beta^{-1}r^{-\beta}.
\eeq
Since $\rho$ and $\eta_1$ are bounded by one,  we obtain from \eqref{Errorbnd}, \eqref{eqF1definition} and
\eqref{H1bound}, that
\begin{equation}\label{eqF1infinityboundsimple}
 \|F_1\|_\infty \le
 C\,c_\beta^{-2}r^{-2\beta}\,2^{Q\xi\widetilde c j}\preceq
 r^{-2\beta}\,2^{Q\xi\widetilde c j}.
\end{equation}
The property \eqref{eqpsizeromean} of the Littlewood-Paley kernel implies
$$ \int_{\mathbb C}F_1(0)\psi(2^jrw)\,dA(w) = F_1(0)(2^jr)^{-2}
 \int_{\mathbb C}\psi(z)\,dA(z)=0,$$
hence
\begin{equation}\label{eqA11subtractF10}
 A_1^{(1)}=\int_{\mathbb C}\bigl(F_1(w)-F_1(0)\bigr)
\psi(2^jrw)\,dA(w).
\end{equation}
We split the integral in
\eqref{eqA11subtractF10} into two parts:
\begin{align}\label{eqsplitB1B2}
 A_1^{(1)} &= \int_{|w|<(2^jr)^{-1+\varepsilon'}}
 \bigl(F_1(w)-F_1(0)\bigr)\psi(2^jrw)\,dA(w)\notag\\
 &\quad+\int_{|w|\ge (2^jr)^{-1+\varepsilon'}}\bigl(F_1(w)-F_1(0)\bigr)\psi(2^jrw)\,dA(w)\notag\\&:=B_1+B_2,
\end{align}
where $\eps'>0$ is chosen so that 
\beq\label{def:vareps}
q<(1-\varepsilon')(2+\theta)
\eeq
(we recall that $q$ in Theorem~\ref{EnergyTHM} is fixed to satisfy
$
2+2\gamma+\varepsilon < q < 2+\theta.
$)

We first estimate $B_2$, again making use of the  rapid decay of $\psi$. For every $M_0>2$ there exists a constant $C_{M_0}>0$ such that
$$|\psi(2^jrw)|\le C_{M_0}(1+2^jr|w|)^{-M_0}.$$
Using also
$ |F_1(w)-F_1(0)|\le 2\|F_1\|_\infty \preceq r^{-2\beta}2^{Q\xi\widetilde c j},$
we obtain
\begin{align} \notag
 |B_2|&\le C_{M_0}r^{-2\beta}2^{Q\xi\widetilde c j}
 \int_{|w|\ge (2^jr)^{-1+\varepsilon'}}
 (1+2^jr|w|)^{-M_0}\,dA(w).
\end{align}
Now make the change of variables
$z=2^jrw.$
Since $w,z\in\mathbb C$, we have
$dA(w)=(2^jr)^{-2}\,dA(z).$
Moreover,
$$|w|\ge (2^jr)^{-1+\varepsilon'}
 \quad\Longleftrightarrow\quad
 |z|\ge (2^jr)^{\varepsilon'}.$$
Therefore,
\begin{align} \notag
 |B_2| &\le C_{M_0}r^{-2\beta}2^{Q\xi\widetilde c j}
 (2^jr)^{-2} \int_{|z|\ge (2^jr)^{\varepsilon'}} (1+|z|)^{-M_0}\,dA(z).
\end{align}
Integrating in polar coordinates gives
$$ \int_{|z|\ge R}(1+|z|)^{-M_0}\,dA(z)
 \le C_{M_0}(1+R)^{2-M_0}, \qquad M_0>2.$$
Applying this with $R=(2^jr)^{\varepsilon'}$, we get
\begin{equation} \notag
 |B_2|\le C_{M_0}r^{-2\beta}2^{Q\xi\widetilde c j}
 (2^jr)^{-2} \left(1+(2^jr)^{\varepsilon'}\right)^{2-M_0}.
\end{equation}
  By \eqref{eqnontrivialcaseA11},  
 we have $2^jr\ge 1$, hence
$ \left(1+(2^jr)^{\varepsilon'}\right)^{2-M_0} \le
 C(2^jr)^{-\varepsilon'(M_0-2)}.$
Therefore,
\begin{equation} \notag
 |B_2| \le C_{M_0}r^{-2\beta}2^{Q\xi\widetilde c j}
 (2^jr)^{-2-\varepsilon'(M_0-2)}.
\end{equation}
Choose $M_0=M_0(q,\varepsilon')$ sufficiently large, so that
$ 2+\varepsilon'(M_0-2)\ge q.$
Then, in view of $2^jr\ge 1$, we have
$$(2^jr)^{-2-\varepsilon'(M_0-2)}\le(2^jr)^{-q},$$
and hence
\begin{equation} \label{B2bound}
 |B_2|\le C_{M_0}r^{-2\beta}2^{Q\xi\widetilde c j}
 (2^jr)^{-q}.
\end{equation}

In order to estimate $B_1$, we estimate the modulus of continuity of the function $F_1$ defined in \eqref{eqF1definition}. We write
$$ F_1(w) =G_1(w)G_2(w)G_3(w)G_4(w),$$
where
$$ G_1(w):=\rho(H_1(w)), \qquad G_2(w):=\eta_1(H_1(w)), $$
$$ G_3(w):=e_j(H_1(w)), \qquad G_4(w):=|H_1'(w)|^2 .$$
Then
\begin{align}
F_1(w)-F_1(0) &=\bigl(G_1(w)-G_1(0)\bigr)G_2(w)G_3(w)G_4(w)
\notag\\ &\quad+ G_1(0)\bigl(G_2(w)-G_2(0)\bigr)G_3(w)G_4(w)
\notag\\ &\quad+ G_1(0)G_2(0)\bigl(G_3(w)-G_3(0)\bigr)G_4(w)
\notag\\ &\quad+ G_1(0)G_2(0)G_3(0)\bigl(G_4(w)-G_4(0)\bigr). \label{eq:sum}
\end{align}

In view of \eqref{H1bound}, we have
\begin{equation}\label{eqH1distancebound}
 |H_1(w)-H_1(0)|  \le  2c_\beta^{-1}r^{-\beta}|w|.
\end{equation}
For the first factor  in the first product in \eqref{eq:sum}, using the smoothness of $\rho$, we get
$$
|G_1(w)-G_1(0)|= |\rho(H_1(w))-\rho(H_1(0))|
\le \|\nabla\rho\|_\infty |H_1(w)-H_1(0)|,
$$
hence, by \eqref{eqH1distancebound},
\begin{equation}\label{eqG1differencebound}
|G_1(w)-G_1(0)| \preceq c_\beta^{-1}r^{-\beta}|w|.
\end{equation}
Next, by the construction of the cutoff $\eta_1$, which is supported on a disk of radius comparable to $r^{2\beta}$, we have
$\|\nabla \eta_1\|_\infty\preceq r^{-2\beta}$, and therefore,
\begin{eqnarray}
|G_2(w)-G_2(0)| =  |\eta_1(H_1(w))-\eta_1(H_1(0))|
& \le &\|\nabla\eta_1\|_\infty |H_1(w)-H_1(0)| \notag \\
& \preceq & c_\beta^{-1}r^{-3\beta}|w|. \label{eqG2differencebound}
\end{eqnarray}

We now estimate $G_3$, which contains the dependence of the measures on the
parameter. Recall that $n=\widetilde c j$. If
$$ \mu_{\lambda_0}([\omega_1|n])\mu_{\lambda_0}([\omega_2|n])=0,$$
then, by (M), the corresponding cylinder masses vanish for all parameters and $e_j\equiv 1$, so the estimate below is trivial. Thus we may assume that the above product is non-zero.
Here, we write
$$ W_\ell=[\omega_\ell|n],
\qquad \ell=1,2, $$
and set
$$ \lambda(w):=H_1(w), \qquad
\lambda(0):=H_1(0)=\lambda_1^0. $$
Then
$G_3(w)=e_j(\lambda(w))$ and
$G_3(0)=e_j(\lambda(0))$.
Using the definition of $e_j$ in \eqref{def:error} and \eqref{Errorbnd}, we have
\begin{align}\label{eqG3firstratio}
|G_3(w)-G_3(0)|= |G_3(0)|\cdot \left|\frac{G_3(w)}{G_3(0)}-1\right|
\le 2^{Q\xi\widetilde c j} \left|
\frac{\mu_{\lambda(w)}(W_1)\mu_{\lambda(w)}(W_2)}
     {\mu_{\lambda(0)}(W_1)\mu_{\lambda(0)}(W_2)}-1\right|.
\end{align}
Now put
$$ R_\ell(w):= \frac{\mu_{\lambda(w)}(W_\ell)}
     {\mu_{\lambda(0)}(W_\ell)}, \qquad \ell=1,2,$$
and write
$$ \left|R_1(w)R_2(w)-1\right| \le
|R_1(w)|\,|R_2(w)-1|+|R_1(w)-1|.$$
By Assumption (M), for $\ell=1,2$,
$$ 2^{-{Qc\widetilde c} j|\lambda(w)-\lambda(0)|^\theta} \le
R_\ell(w) \le 2^{{Qc\widetilde c} j|\lambda(w)-\lambda(0)|^\theta}. $$
 Hence
\begin{align}\label{eqRelldifference}
|R_\ell(w)-1| &\le \max\left\{2^{{Qc\widetilde c}j|\lambda(w)-\lambda(0)|^\theta}-1,\, 1-2^{-{Qc\widetilde c}j|\lambda(w)-\lambda(0)|^\theta} \right\} \notag\\ &\le
C\,{Qc\widetilde c}j\,2^{{Qc\widetilde c}j\xi} |\lambda(w)-\lambda(0)|^\theta .
\end{align}
Here we used that $\lambda(w)$ and $\lambda(0)$ lie in the fixed small parameter neighbourhood $J$, in fact, $|\lambda(w)-\lambda(0)|^\theta\le \xi/2c$ by \eqref{def:J}.
Combining \eqref{eqG3firstratio} and \eqref{eqRelldifference}, we get
$$ |G_3(w)-G_3(0)|  \,\preceq\,j\,2^{Q(2+c)\xi\widetilde c j}
|\lambda(w)-\lambda(0)|^\theta. $$
Finally, using \eqref{eqH1distancebound}, we obtain
\begin{equation}\label{eqG3differencebound}
|G_3(w)-G_3(0)| \preceq\, C\,j\,2^{Q(2+c)\xi\widetilde c j}
c_\beta^{-\theta}r^{-\beta\theta}|w|^\theta .
\end{equation}

Now we estimate the factor with the Jacobian
$G_4(w)=|H_1'(w)|^2.$
Recalling \eqref{DH1} and the lower derivative bound in \eqref{eqderivativeboundsonD1}, we obtain
\beq \label{H1prime}
|H_1'(w)-H_1'(0)| = \left| \frac{1}{\partial_\lambda\Phi(H_1(w))}
- \frac{1}{\partial_\lambda\Phi(H_1(0))} \right| \preceq r^{-2\beta} \left| \partial_\lambda\Phi(H_1(w))
-\partial_\lambda\Phi(H_1(0)) \right|.
\eeq
Using equation \eqref{eqprojectionderivativevariation}, we get
$$
\left| \partial_\lambda\Phi(H_1(w))
-\partial_\lambda\Phi(H_1(0)) \right| \le C_{\beta,2}r^{-\beta}|H_1(w)-H_1(0)|,
$$
which together with \eqref{eqH1distancebound}  and \eqref{H1prime} yields
\begin{equation}\label{eqH1primedifferencebound}
 |H_1'(w)-H_1'(0)| \preceq r^{-4\beta}|w|.
\end{equation}
Since
$ |H_1'(w)|\le C r^{-\beta}$ by \eqref{H1bound},
we obtain
\begin{eqnarray} 
|G_4(w)-G_4(0)|&=&\left||H_1'(w)|^2-|H_1'(0)|^2\right|  \notag \\
 &\le  & \left(|H_1'(w)|+|H_1'(0)|\right)|H_1'(w)-H_1'(0) \notag\\ 
 & \preceq  & r^{-5\beta}|w|. \label{eqG4differencebound}
\end{eqnarray}
Combining \eqref{eqG1differencebound},\eqref{eqG2differencebound},
\eqref{eqG3differencebound}, and \eqref{eqG4differencebound}, together with the bounds
$$ |G_1(w)|\le 1,\qquad |G_2(w)|\le 1,$$
$$ |G_3(w)|\le C2^{Q\xi\widetilde c j}, \qquad
 |G_4(w)|\le Cr^{-2\beta}, $$
we obtain
\begin{equation}\label{eqF1differencebound}
 |F_1(w)-F_1(0)| \preceq j\,2^{Q(2+c)\xi\widetilde
 c j} r^{-5\beta} \left(|w|+|w|^\theta\right).
\end{equation}

Now we are now ready to estimate $B_1$. By \eqref{eqsplitB1B2} and  
\eqref{eqF1differencebound}, since $\psi$ is bounded, we obtain
$$ |B_1| \preceq j\,2^{Q(2+c)\xi\widetilde c j}
r^{-5\beta} \int_{|w|<(2^jr)^{-1+\varepsilon'}}
\left(|w|+|w|^\theta\right)\,dA(w). $$
Using polar coordinates in $\mathbb C\simeq\mathbb R^2$, for every $\alpha>-2$ we have
$$ \int_{|w|<R}|w|^\alpha\,dA(w)
\le C_\alpha R^{2+\alpha}. $$
Taking
$ R=(2^jr)^{-1+\varepsilon'},$
we obtain
$$ \begin{aligned}
|B_1| &\preceq j\,2^{Q(2+c)\xi\widetilde c j}
r^{-5\beta} \left[
(2^jr)^{-3(1-\varepsilon')}
+ (2^jr)^{-(1-\varepsilon')(2+\theta)}\right].
\end{aligned}$$
Since $0<\theta\le 1$, the second term gives the weaker decay. Therefore,
\begin{equation}\label{eqB1beforea0}
|B_1| \preceq j\,2^{Q(2+c)\xi\widetilde c j}
r^{-5\beta} (2^jr)^{-(1-\eps')(2+\theta)}.
\end{equation}

Combining \eqref{eqB1beforea0} with \eqref{B2bound} we obtain
\begin{eqnarray*}
|A_1^{(1)}|\le |B_1| + |B_2| & \preceq & j\,2^{Q(2+c)\xi\widetilde c j} r^{-5\beta} (2^jr)^{-(1-\eps')(2+\theta)} +
r^{-2\beta}2^{Q\xi\widetilde c j}
 (2^jr)^{-q}.
\end{eqnarray*}
Recall that we assume $(2^jr)\ge 1$, $r\in (0,1]$, and $q< (1-\eps')(2+\theta)$, see \eqref{def:vareps}, hence
$$
|A_1^{(1)}| \preceq j\,2^{Q(2+c)\xi\widetilde c j} \cdot  (2^jr)^{-q}\cdot 2\,r^{-5\beta}.
$$
Recall further that 
$$ A_1=\sum_{k=1}^{N_\beta}A_1^{(k)}+B.$$
The estimate for $B$, see \eqref{eq:Bbound}, has been already taken care of. 
For each $k$ the bound of $A_1^{(k)}$ is the same, hence
\begin{eqnarray}
\sum_{k=1}^{N_\beta}|A_1^{(k)}|& \preceq & N_\beta\cdot \left(j\,2^{Q(2+c)\xi\widetilde c j} \cdot  (2^jr)^{-q}\cdot 2r^{-5\beta}\right) \notag \\ 
&   \preceq & j\,2^{Q(2+c)\xi\widetilde c j} \cdot  (2^jr)^{-q}\cdot r^{-9\beta}.
  \label{esto1}
\end{eqnarray}
using that $N_\beta\le C_J a_\beta^{-2}r^{-4\beta}$ by \eqref{eqCjbnd}. Finally, $r^{-9\beta}\le r^{-5\beta q}$, since $q>2$, hence
$$
\sum_{k=1}^{N_\beta}|A_1^{(k)}| \preceq  j\,2^{Q(2+c)\xi\widetilde c j} \cdot (1+2^jr^{1+5\beta})^{-q}.
$$
In view of $r=d_{\lambda_0}(\omega_1,\omega_2),$, t
his is the required upper bound in \eqref{parameterintegral}, and the proof of Proposition~\ref{propparameterintegral} is complete. \qed

\bigskip

\subsection{Proof of Theorem \ref{thmsobolevdimension}}  We need the following lemma.

\begin{lemma}\label{correlationdimcontinuity}
Let $\{f_j^\lambda\}_{j\in\mathcal A}$ be a parametrized holomorphic conformal IFS satisfying Assumptions {\rm (HA1)-(HA4)}. Let $\{\mu_\lambda\}_{\lambda\in U}$ be a collection of finite Borel measures on $\Omega$ satisfying $(M)$. Then the map
$ U\ni \lambda \longmapsto \dim_{\mathrm{cor}}(\mu_\lambda,d_\lambda)$ is continuous.
\end{lemma}

 We give a brief proof for the reader's convenience. Note also that in \cite[Prop.\,4.1]{BSSS2},
continuity of the correlation measure for conformal parametrized IFS on $\R$, is shown under the weaker condition (M0) instead of (M), which should extend easily to our setting.

\begin{proof}
Fix $\lambda_0\in U$. Let $J\Subset U$ be a sufficiently small convex neighbourhood
of $\lambda_0$, so that the parametric bounded distortion estimate from Lemma \ref{parametricBD} holds on $J$,  and $\diam(J)<1$.
Fix arbitrary $\alpha>0$ and $\varepsilon>0$. It is enough to prove that there exists a constant $\widehat C>0$ such that
\begin{equation}\label{eqenergycontinuitycomparison}
 \mathcal E_\alpha(\mu_\lambda,d_\lambda)
 \le \widehat C \mathcal E_{\alpha+\varepsilon}(\mu_{\lambda'},d_{\lambda'})
\end{equation}
whenever $\lambda,\lambda'\in J$ are sufficiently close.

By the definition of $d_\lambda$, we have
\begin{equation}\label{eqenergycylinderdecomposition}
 \mathcal E_\alpha(\mu_\lambda,d_\lambda) = \sum_{n=0}^{\infty}
 \sum_{u\in\mathcal A^n} \sum_{\substack{i,j\in\mathcal A\\ i\neq j}} \operatorname{diam}\bigl(f_u^\lambda(X)\bigr)^{-\alpha}
 \mu_\lambda([ui])\mu_\lambda([uj]).
\end{equation}
By the assumption (M), after increasing the constant $c>0$ if necessary, we have
\begin{equation}\label{eqmeasurecomparisonM}
 \mu_\lambda([ui])\mu_\lambda([uj]) \le
 C e^{c n|\lambda-\lambda'|^\theta}
 \mu_{\lambda'}([ui])\mu_{\lambda'}([uj])
\end{equation}
for all $u\in\mathcal A^n$, $i,j\in\mathcal A$, and all
$\lambda,\lambda'\in J$. Here the constant $C$ absorbs the extra factor coming from the lengths $n+1$ of the words $ui$ and $uj$.

Next, by the parametric bounded distortion estimate, Lemma
\ref{parametricBD}, there exist
constants $C_{22}>0$ and $c_{22}>0$ such that
\begin{eqnarray} 
 \operatorname{diam}\bigl(f_u^\lambda(X)\bigr)^{-\alpha}  & \le & 
 C_{22} e^{c_{22} n|\lambda-\lambda'|}
 \operatorname{diam}\bigl(f_u^{\lambda'}(X)\bigr)^{-\alpha} \notag \\ & \le & 
 C_{22} e^{c_{22} n|\lambda-\lambda'|^\theta} \operatorname{diam}\bigl(f_u^{\lambda'}(X)\bigr)^{-\alpha},
\label{eqdiametercomparisontheta}
\end{eqnarray}
 where we used that $0<\theta\le1$ and $\diam(J)<1$.

Combining \eqref{eqenergycylinderdecomposition},
\eqref{eqmeasurecomparisonM}, and
\eqref{eqdiametercomparisontheta}, we obtain
\begin{align}
\mathcal E_\alpha(\mu_\lambda,d_\lambda) &\le
\widehat C \sum_{n=0}^{\infty}
\sum_{u\in\mathcal A^n} \sum_{\substack{i,j\in\mathcal A\\ i\neq j}} e^{(c+c_{22})n|\lambda-\lambda'|^\theta}
\operatorname{diam}\bigl(f_u^{\lambda'}(X)\bigr)^{-\alpha}
\times
\mu_{\lambda'}([ui])\mu_{\lambda'}([uj]).
\label{eqenergycomparisonbeforeabsorption}
\end{align}
By Assumption $(\rm HA4)$ and since $\operatorname{diam}(X)=1$, we have
$\operatorname{diam}\bigl(f_u^{\lambda'}(X)\bigr) \le \gamma_2^n$,
hence $\operatorname{diam}\bigl(f_u^{\lambda'}(X)\bigr)^{-\varepsilon}  \ge \gamma_2^{-\varepsilon n}.$ Choose $\lambda,\lambda'\in J$ sufficiently close so that
$e^{(c+c_{22})|\lambda-\lambda'|^\theta} \le \gamma_2^{-\varepsilon}.$
Then $$ e^{(c+c_{22})n|\lambda-\lambda'|^\theta} \le
 \gamma_2^{-\varepsilon n} \le \operatorname{diam}\bigl(f_u^{\lambda'}(X)\bigr)^{-\varepsilon}.$$
Using this in \eqref{eqenergycomparisonbeforeabsorption}, we get 
$$
\mathcal E_\alpha(\mu_\lambda,d_\lambda) \le
\widehat C \sum_{n=0}^{\infty} \sum_{u\in\mathcal A^n}
\sum_{\substack{i,j\in\mathcal A\\ i\neq j}}
\operatorname{diam}\bigl(f_u^{\lambda'}(X)\bigr)^{-(\alpha+\varepsilon)}
\mu_{\lambda'}([ui])\mu_{\lambda'}([uj])
= \widehat C
\mathcal E_{\alpha+\varepsilon}(\mu_{\lambda'},d_{\lambda'}),
$$
 as desired. This completes the proof of the lemma.

\end{proof}

\begin{proof}[Proof of Theorem \ref{thmsobolevdimension}]

The main goal is to prove that the inequality \eqref{Sob:bound}:
$$
 \dim_S\bigl((\Pi^\lambda)_*\mu_\lambda\bigr) \ge
 \min\left\{\dim_{\mathrm{cor}}(\mu_\lambda,d_\lambda),  2+\theta \right\}
$$
holds for almost every $\lam\in \wtil U= \left\{\lambda\in U:\dim_{\mathrm{cor}}(\mu_\lambda,d_\lambda)>2\right\}$.

Set $D(\lambda):=\dim_{\mathrm{cor}}(\mu_\lambda,d_\lambda), ~\nu_\lambda:=(\Pi^\lambda)_*\mu_\lambda.$
Fix $\lambda_0\in \wt U$ such that
$ D(\lambda_0)>2.$ Let $\varepsilon>0$ be small enough, so that
$$ \gamma:= \frac{
 \min\{D(\lambda_0),2+\theta\}-4\varepsilon-2}{2}>0.$$
Let $q:=2+2\gamma+2\varepsilon\ =\min\{D(\lambda_0),2+\theta\}-2\varepsilon$.
 Further, let $\beta>0$ be sufficiently small, so that 
$$
q(1+5\beta)  \le
 \min\{D(\lambda_0),2+\theta\}-\varepsilon.
$$
Since
$ q(1+5\beta)<D(\lambda_0),$
we have $\mathcal E_{q(1+5\beta)}(\mu_{\lambda_0},d_{\lambda_0})<\infty.$
By Theorem \ref{EnergyTHM}, there exists a sufficiently small
neighbourhood $J\Subset U$ of $\lambda_0$ such that, for every
$\rho\in C_c^\infty(\mathbb C)$ satisfying
$0\le \rho\le1, ~
 \operatorname{supp}(\rho)\subset J,$
there exist constants $\widetilde C_1,\widetilde C_2>0$ such that
$$ \int_J \|\nu_\lambda\|_{2,\gamma}^{2}\rho(\lambda)\,dA(\lambda)
 \le \widetilde C_1  \mathcal E_{q(1+5\beta)}(\mu_{\lambda_0},d_{\lambda_0})
 +\widetilde C_2\  < \infty.$$
Choose an open neighbourhood $I\Subset J$ of $\lambda_0$ and a function
$\rho\in C_c^\infty(\mathbb C)$ such that
$$ 0\le \rho\le1, \qquad
 \operatorname{supp}(\rho)\subset J, \qquad
 \rho\equiv1 \quad \text{on } I.$$
Then  $$\int_I \|\nu_\lambda\|_{2,\gamma}^{2}\,dA(\lambda) \le
 \int_J \|\nu_\lambda\|_{2,\gamma}^{2}\rho(\lambda)\,dA(\lambda)<\infty,$$
hence $\|\nu_\lambda\|_{2,\gamma}<\infty$
for Lebesgue a.e.\ $\lambda\in I$,  and by the definition of the
Sobolev dimension on $\mathbb C\simeq\mathbb R^2$, we have
$$
\dim_S(\nu_\lambda)\ge 2+2\gamma = \min\{D(\lambda_0),2+\theta\}-4\varepsilon
$$
for Lebesgue a.e.\ $\lambda\in I$. 
By Lemma \ref{correlationdimcontinuity}, the map
$\lambda\mapsto D(\lambda)=\dim_{\mathrm{cor}}(\mu_\lambda,d_\lambda) $
is continuous. Thus, after possibly shrinking $I$, we may assume that
$|D(\lambda)-D(\lambda_0)|<\varepsilon$ 
 for all $\lambda\in I$,  whereas
 $$
 \dim_S(\nu_\lambda)
\ge \min\{D(\lambda),2+\theta\}-5\varepsilon = \min\left\{ \dim_{\mathrm{cor}}(\mu_\lambda,d_\lambda),
 2+\theta \right\}-5\eps,\ \ \ \mbox{for a.e.}\ \lam\in I.
 $$
 Since $\lam_0\in \wt U$ is arbitrary and $\eps>0$ can be chosen arbitrarily small, by a standard density point argument this implies that for Lebesgue a.e.\ 
 $\lam\in \wt U$ holds
 $$
 \dim_S(\nu_\lambda)\ge \min\{D(\lambda),2+\theta\}>2,
 $$
 confirming \eqref{Sob:bound}. Finally, by the Sobolev dimension criterion \cite{PM} on $\mathbb C\simeq\mathbb R^2$, it follows that
$\nu_\lambda=(\Pi^\lambda)_*\mu_\lambda $
is absolutely continuous with respect to the Lebesgue measure and has an $L^2$-density for Lebesgue almost every such $\lambda$.
 This completes the proof of Theorem
\ref{thmsobolevdimension}. \end{proof}

\subsection{Proof of Theorem \ref{thmgibbs}}
Assume that $\{\mu_\lambda\}_{\lambda\in U}$ is a family of shift-invariant Gibbs measures on $\Omega$ corresponding to a family of continuous potentials $\phi^\lambda:\Omega\to\mathbb R$ satisfying \eqref{eqpotentialsymbolicregularity} and \eqref{eqpotentialparameterregularity}. The constants $\alpha,b,c_0$, and $\theta$ are those appearing in these assumptions.

\begin{proposition}\label{gibbssatisfiesM}
{\em For every $0<\theta'<\theta$, there exists $c>0$ such that for every $\lambda,\tau\in U$ and every $\mathbf i\in\Omega^*$, $|\mathbf i|\ge1$, we have
$$ e^{-c|\lambda-\tau|^{\theta'}|\mathbf i|} \mu_\tau([\mathbf i])
 \le \mu_\lambda([\mathbf i]) \le e^{c|\lambda-\tau|^{\theta'}|\mathbf i|} \mu_\tau([\mathbf i]),$$
 that is, the family $\{\mu_\lambda\}_{\lambda\in U}$ satisfies the assumption (M) with every exponent $0<\theta'<\theta$.}
\end{proposition}

\begin{proposition}\label{largesubmeasures}
{\em Let $\{f_j^\lambda\}_{j\in\mathcal A}$ be a parametrized holomorphic conformal IFS satisfying Assumptions {\rm (HA1)-(HA4)}. Let $\{\mu_\lambda\}_{\lambda\in U}$ be a family of shift-invariant Gibbs measures on $\Omega$ corresponding to a family of
continuous potentials $\phi^\lambda:\Omega\to\mathbb R$ satisfying
\eqref{eqpotentialsymbolicregularity} and \eqref{eqpotentialparameterregularity}.
Then for every $\lambda_0\in U$,  $\varepsilon>0$, 
$\varepsilon'>0$, and $0<\theta'<\theta$, there exist $\xi>0$, $c>0$, and a set $A\subset\Omega$ such that for every
$\lambda\in B(\lambda_0,\xi)\Subset U $
we have $\mu_\lambda(A)\ge 1-\varepsilon', $
and the measures
$\widetilde\mu_\lambda:=\mu_\lambda|_A $
satisfy
$$ \dim_{\mathrm{cor}}(\widetilde\mu_\lambda,d_\lambda)
 \ge  \frac{h_{\mu_\lambda}}{\chi_{\mu_\lambda}}-\varepsilon, $$
and
$$ e^{-c|\lambda-\lambda_0|^{\theta'}|\mathbf i|}
 \widetilde\mu_\lambda([\mathbf i])
 \le \widetilde\mu_{\lambda_0}([\mathbf i])
 \le e^{c|\lambda-\lambda_0|^{\theta'}|\mathbf i|}
 \widetilde\mu_\lambda([\mathbf i])$$
for every $\mathbf i\in\Omega^*$, $|\mathbf i|\ge1$.}
\end{proposition}

 These propositions 
are direct analogs of Propositions 8.3 and 8.4 in \cite{BSSS}, where the case of conformal IFS on $\R$ was considered.
They are purely symbolic in nature and depend only on the Gibbs property, the H\"older dependence of the potentials on the parameter, and the parametric
bounded distortion estimate. They follow the proofs in \cite{BSSS} almost verbatim, so we omit them. (Actually, the proof of \cite[Prop.\,8.3]{BSSS} is
rather straightforward, but the proof of \cite[Prop.\,8.4]{BSSS} is rather long. It requires a quantitative approach in constructing ``Egorov-like'' sets for all
parameters in a small neighborhood simultaneously. See \cite{BSSS} for details.)

\begin{proof}[ Proof of Theorem \ref{thmgibbs}]
Let $0<\theta'<\theta$. By Proposition \ref{gibbssatisfiesM}, the family of Gibbs measures $\{\mu_\lambda\}_{\lambda\in U}$ satisfies assumption (M) with exponent
$\theta'$. Therefore, Theorem \ref{thmsobolevdimension} gives
$\dim_S\bigl((\Pi^\lambda)_*\mu_\lambda\bigr) \ge
 \min\left\{\dim_{\mathrm{cor}}(\mu_\lambda,d_\lambda),
 2+\theta'\right\}$  for a.e.\ $\lam\in \wt U$.

Since $\theta'<\theta$ can be chosen arbitrarily close to $\theta$, we obtain
$$ \dim_S\bigl((\Pi^\lambda)_*\mu_\lambda\bigr) \ge
 \min\left\{\dim_{\mathrm{cor}}(\mu_\lambda,d_\lambda),
 2+\theta\right\}$$
for Lebesgue almost every $\lambda\in \wt U$, and hence the Sobolev dimension assertion follows. 
It remains to prove the absolute continuity statement in terms of entropy and the Lyapunov exponent. Fix $\varepsilon>0$, and consider the set 
$$U_\varepsilon := \left\{ \lambda\in U:
 \frac{h_{\mu_\lambda}}{\chi_{\mu_\lambda}}>2+\varepsilon
 \right\}.$$
Fix also $\varepsilon'>0$. By Proposition \ref{largesubmeasures}, for every
$\lambda_0\in U_\varepsilon$ there exist a neighbourhood
$B(\lambda_0,\xi)\Subset U$ and a Borel set
$A=A(\lambda_0,\varepsilon,\varepsilon')\subset\Omega$ such that, for every $\lambda\in B(\lambda_0,\xi)$, we have
$\mu_\lambda(A)\ge 1-\varepsilon',$ and the measures
$\widetilde\mu_\lambda:=\mu_\lambda|_A$
satisfy assumption (M) on $B(\lambda_0,\xi)$. Moreover, applying Proposition \ref{largesubmeasures}, with the smaller value of $\varepsilon$, we have
$$ \dim_{\mathrm{cor}}(\widetilde\mu_\lambda,d_\lambda) \ge
 \frac{h_{\mu_\lambda}}{\chi_{\mu_\lambda}}-\frac{\varepsilon}{2}
 >2~ \text{for every} ~\lambda\in B(\lambda_0,\xi)\cap U_\varepsilon.$$
Now, applying Theorem \ref{thmsobolevdimension} to the family
$\{\widetilde\mu_\lambda\}$, we obtain
$\dim_S\bigl((\Pi^\lambda)_*\widetilde\mu_\lambda\bigr)>2$ for Lebesgue a.e.\ 
$\lambda\in B(\lambda_0,\xi)\cap U_\varepsilon.$
Since the projected measures live on $\mathbb C\simeq\mathbb R^2$, this implies that
$(\Pi^\lambda)_*\widetilde\mu_\lambda$
is absolutely continuous with respect to Lebesgue measure, with an $L^2$-density, for Lebesgue almost every $\lambda\in B(\lambda_0,\xi)\cap U_\varepsilon.$
Since $U_\varepsilon$ can be covered by countably many such neighbourhoods, it follows that for Lebesgue almost every $\lambda\in U_\varepsilon$, the projected restricted measure
$(\Pi^\lambda)_*\widetilde\mu_\lambda $ is absolutely continuous. We now pass from the large restricted measures to the full measure. Let $\varepsilon'_m\downarrow0.$
For each $m$, let $A_m\subset\Omega$ be the corresponding set given by Proposition \ref{largesubmeasures}, so that
$ \mu_\lambda(A_m)\ge 1-\varepsilon'_m.$
After taking a countable intersection of full-measure parameter sets, we may assume
that for every $m$, $(\Pi^\lambda)_*(\mu_\lambda|_{A_m})$ is absolutely continuous for planar Lebesgue almost every $\lambda\in U_\varepsilon$.
Let $B\subset\mathbb C$ be a Borel set with
$ dA(B)=0.$
Since $(\Pi^\lambda)_*(\mu_\lambda|_{A_m})$
is absolutely continuous, we have
$\mu_\lambda\bigl(A_m\cap(\Pi^\lambda)^{-1}(B)\bigr)=0.$
Therefore,
$$
(\Pi^\lambda)_*\mu_\lambda(B)=
\mu_\lambda\bigl((\Pi^\lambda)^{-1}(B)\bigr)
\le \mu_\lambda(\Omega\setminus A_m) 
\le \varepsilon'_m.$$ Letting $m\to\infty$, we obtain
$ (\Pi^\lambda)_*\mu_\lambda(B)=0$,
hence $(\Pi^\lambda)_*\mu_\lambda $
is absolutely continuous with respect to Lebesgue measure for  Lebesgue a.e.\ $\lambda\in U_\varepsilon$.
Finally, since
$$\left\{\lambda\in U:
 \frac{h_{\mu_\lambda}}{\chi_{\mu_\lambda}}>2\right\}
 =\bigcup_{k=1}^{\infty}\left\{\lambda\in U:\frac{h_{\mu_\lambda}}{\chi_{\mu_\lambda}}>2+\frac1k\right\},$$
we conclude that $(\Pi^\lambda)_*\mu_\lambda$ is absolutely continuous with respect to Lebesgue measure for Lebesgue almost every $\lambda$ in the set
$$ \left\{\lambda\in U:
 \frac{h_{\mu_\lambda}}{\chi_{\mu_\lambda}}>2\right\}.$$
This completes the proof of Theorem \ref{thmgibbs}.
\end{proof}


\section{The Multiparameter case}

 In this section we generalize the main results of the paper from the one-parameter case to the case of several parameters. The general
scheme is analogous to \cite{BSSS2}, but dealing with complex variables requires extra care.
We continue to use the notation introduced in Section \ref{Notation}, with some obvious modifications.
We now consider
$$ \lambda= (\lambda_1,\ldots,\lambda_d)\in U\subset\mathbb C^d, ~~ d\ge2,$$
where $U$ is bounded and open. 
 As before, $X\subset \C$ is a compact set of diameter one and $V$ is an open neighborhood of $X$.
  For every $\lambda\in U$ and $j\in\mathcal A$, the map $f_j^\lambda:V\to\mathbb C$ is holomorphic and injective, with
$ f_j^\lambda(X)\subset X,~~f_j^\lambda(V)\Subset V.$ 
 We use the Euclidean norm $\|\cdot\|$ on $\mathbb C^d$ and denote the $2d$-dimensional Lebesgue measure by $dV_{2d}$. 
For $1\le i\le d$, let $\partial_{\lambda_i}$ denote the
complex  partial derivative with respect to the $i$-th parameter coordinate. For a holomorphic function $F:U\to\mathbb C$,  
its complex differential at $\lambda \in U$, denoted by $D_\lambda F(\lambda)$, is given by
$$ D_\lambda F(\lambda)[h]
= \sum_{i=1}^{d}
\partial_{\lambda_i}F(\lambda)\,h_i,~~ h=(h_1,\ldots,h_d)\in\mathbb C^d.$$
Its norm is given by
$$ \|D_\lambda F(\lambda)\|
= \sup_{\|h\|=1}|D_\lambda F(\lambda)[h]|
= \left(\sum_{i=1}^{d}
|\partial_{\lambda_i}F(\lambda)|^2
\right)^{1/2}.$$
For a function $g:V\to\mathbb C$, we set $\|g\|_{\infty,V}:=\sup_{z\in V}|g(z)|.$
The following assumptions extend ${\rm(HA1)-(HA4)}$ of Section \ref{Notation} to the multiparameter case.
\begin{enumerate}
    \item[{\rm (MA1)}]
The second derivatives with respect to $z$ satisfy
$$ M_1 :=\sup_{\lambda\in U}
\max_{j\in\mathcal A} \|\partial_z^2f_j^\lambda\|_{\infty,V}<\infty.$$
There exist constants $C_1,C_2>0$ such that
$$
\begin{aligned}
\left| \partial_z^2f_j^\lambda(z)
- \partial_z^2f_j^\lambda(w)
\right| &\le C_1|z-w|,\\
\left| \partial_z^2f_j^\lambda(z)-
\partial_z^2f_j^{\lambda'}(z) \right|
&\le C_2\|\lambda-\lambda'\|
\end{aligned}
$$
for all $z,w\in V$, $j\in\mathcal A$, and
$\lambda,\lambda'\in U$.

\item[{\rm (MA2)}]
For every $z \in V$ $j\in\mathcal A$, the map
$ z\longmapsto f_j^\lambda(z) $
is holomorphic on $U \subset \mathbb{C}^d$. Moreover,
$ M_\lambda
:= \max_{1\le i\le d}
\sup_{\lambda\in U}
\max_{j\in\mathcal A}
\|\partial_{\lambda_i}f_j^\lambda\|_{\infty,V}
<\infty. $
There exists a constant $C_3>0$ such that
$$ \left|
\partial_{\lambda_i}f_j^\lambda(z)
- \partial_{\lambda_i}f_j^{\lambda'}(z)
\right| \le C_3\|\lambda-\lambda'\| $$
for all $z\in V$, $j\in\mathcal A$,
$\lambda,\lambda'\in U$, and $1\le i\le d$.

\item[{\rm (MA3)}]
The mixed complex derivatives
$\partial_z\partial_{\lambda_i}f_j^\lambda(z)
~~\text{and}~~\partial_{\lambda_i}\partial_zf_j^\lambda(z)$ are continuous on $U\times V$ and satisfy
$\partial_z\partial_{\lambda_i}f_j^\lambda(z)
=\partial_{\lambda_i}\partial_zf_j^\lambda(z)$
for every $j\in\mathcal A$ and $1\le i\le d$.
Also, $$ M_2 := \max_{1\le i\le d} \sup_{\lambda\in U}
\max_{j\in\mathcal A}
\|\partial_z\partial_{\lambda_i}f_j^\lambda\|_{\infty,V} <\infty. $$
There exist constants $C_4,C_5>0$ such that
$$
\begin{aligned}
\left| \partial_z\partial_{\lambda_i}f_j^\lambda(z)
- \partial_z\partial_{\lambda_i}f_j^\lambda(w)
\right| &\le C_4|z-w|,\\
\left| \partial_z\partial_{\lambda_i}f_j^\lambda(z)
- \partial_z\partial_{\lambda_i}f_j^{\lambda'}(z)
\right| &\le C_5\|\lambda-\lambda'\|
\end{aligned}
$$
for all $z,w\in V$, $j\in\mathcal A$,
$\lambda,\lambda'\in U$, and $1\le i\le d$.

\item[{\rm (MA4)}]
The family is uniformly conformal and contractive,  namely, there exist
constants $0<\gamma_1\le\gamma_2<1$ such that
$ \gamma_1 \le |\partial_zf_j^\lambda(z)|
\le \gamma_2 $
for all $j\in\mathcal A$, $z\in V$, and $\lambda\in U$.
We also assume $ |f_j^\lambda(z)-f_j^\lambda(w)|
\le \gamma_2|z-w| $
for all $z,w\in X$, $j\in\mathcal A$, and $\lambda\in U$.  (If $X$ is convex, the last inequality follows from the upper bound on $|\partial_zf_j^\lambda(z)|$.)
\end{enumerate}
The constants in ${\rm (MA1)-(MA4)}$ are uniform in all the indicated indices, points, and parameters, but may depend on $d$. Under the same geometric assumptions, the estimates \eqref{twopointbdp} and \eqref{diamterderivacomp} from Section \ref{Notation} remain valid for the multiparameter family, with constants uniform on compactly contained parameter neighbourhoods. Moreover, the coordinatewise bounds in $(\rm MA2)$ and $(\rm MA3)$ yield the corresponding estimates in every unit complex direction, uniformly in the direction.
By $(\rm MA2)$ and $(\rm MA4)$, for every $\omega\in\Omega$, the map $\lambda\mapsto\Pi^\lambda(\omega)$ is
holomorphic on $U$. Since $X$ is compact, Cauchy's estimates give locally uniform bounds for its first and second parameter derivatives, independently of $\omega$.

\smallskip

{\em Multiparameter transversality}: we replace condition $(\rm T)$ by the following assumption:
\begin{enumerate}
    \item [{\rm (MT)}]
    There exists $\eta>0$ such that, for every $\lambda\in U$ and every $\omega,\tau\in\Omega$ with $\omega_1\ne\tau_1$,
$$ |\Pi^\lambda(\omega)-\Pi^\lambda(\tau)|<\eta \quad\Longrightarrow\quad
\left\| D_\lambda
\bigl(\Pi^\lambda(\omega)-\Pi^\lambda(\tau)\bigr)
\right\| \ge\eta. $$
\end{enumerate}
Here the lower bound concerns the norm of the full complex differential and is not required separately for each
parameter coordinate.

\smallskip

{\em Parameter-dependent measures}: Let $\{\mu_\lambda\}_{\lambda\in U}$ be a family of finite nonnegative Borel measures on $\Omega$, and write
$\nu_\lambda:=(\Pi^\lambda)_*\mu_\lambda.$
We retain condition $(\rm M)$ from Section \ref{Notation}, with
$|\lambda-\lambda'|$ replaced by
$\|\lambda-\lambda'\|$, the Euclidean distance in $\mathbb C^d$.  We recall it here for convenience:

\smallskip

 $(\rm M)$ There exist  $c>0$ and $\theta\in(0,1]$ such that for every
$u\in\Omega^*$, $|u|\ge1$, and all $\lambda,\lambda'\in U$,
\beq\label{eq:MM}
 e^{-c\|\lambda-\lambda'\|^\theta|u|}
 \mu_{\lambda'}([u])\le
 \mu_\lambda([u])\le
 e^{c\|\lambda-\lambda'\|^\theta|u|}
 \mu_{\lambda'}([u]).
 \eeq
 
\subsection{Statement of results}
\begin{theorem}\label{thmsobolevdimensionmulti} Let $\{f_j^\lambda\}_{j\in\mathcal A}$, $\lambda\in U\subset\mathbb C^d$, $d\ge2$, be a parametrized holomorphic conformal IFS satisfying Assumptions
{\rm (MA1)-(MA4)} and the multiparameter transversality condition {\rm (MT)} on $U\subset\mathbb C^d$, $d\ge2$.
Let $\{\mu_\lambda\}_{\lambda\in U}$ be a collection of finite Borel measures on $\Omega$ satisfying {\rm (M)}.
Set
$$ \wt {U}:=
\left\{\lambda\in U:
\dim_{\mathrm{cor}}(\mu_\lambda,d_\lambda)>2
\right\}. $$
Then
\begin{equation}\label{Sbboundmulti}
\dim_S\bigl((\Pi^\lambda)_*\mu_\lambda\bigr) \ge \min\left\{
\dim_{\mathrm{cor}}(\mu_\lambda,d_\lambda), 2+\theta \right\}
\end{equation}
for Lebesgue almost every $\lambda\in\wt U.$ (Here the Lebesgue measure on the parameter space $\mathbb C^d$ is $2d$-dimensional.)
Consequently, $(\Pi^\lambda)_*\mu_\lambda$
is absolutely continuous with an $L^2$-density for Lebesgue almost every $\lambda\in\wt U$.
\end{theorem}

The next theorem is the multiparameter analog of Theorem~\ref{thmgibbs}.

\begin{theorem} \label{thmgibbs:multi}
Let $U\subset \C^d$, $d\ge 2$, be a bounded open set. Let $\{\mu_\lam\}_{\lam \in U}$ be a family of shift-invariant Gibbs 
probability measures on $\Om$, corresponding to continuous real-valued potentials
$$
\phi^\lam:\Om\to \R.
$$
Assume that there exist $0 < \alpha<1$, $c_0>0$, and $0 \le \theta\le 1$, such that
\beq \label{gib1}
\sup_{\lam\in U} \mbox{\rm var}_k \le b\alpha^k\ \ \ \ \ \ \ (k\ge 1)
\eeq
and
\beq \label{gib2}
\sup_{\om\in \Om} |\phi^\lam(\om) - \phi^{\lam'}(\om)| \le c_0 \|\lam-\lam'\|^\theta \ \ \ \ \ \ \ (\lam,\lam'\in U).
\eeq
Then the multiparameter version of condition (M), see \eqref{eq:MM}, holds for every exponent $0 < \theta'<\theta$.
Thus, if the multiparameter transversality condition (MT) is satisfied, then the conclusions of Theorem~\ref{thmsobolevdimensionmulti} hold. 

Moreover, if (MT) holds, then 
$(\Pi^\lambda)_*\mu_\lambda$
is absolutely continuous with an $L^2$-density for Lebesgue almost every $\lambda$ in the set $\{\lam\in U:\ h_{\mu_\lam}/\chi_{\mu_\lam}>2\}$.
\end{theorem}

\begin{proof}[Derivation of Theorem~\ref{thmgibbs:multi} from Theorem~\ref{thmsobolevdimensionmulti}]
The proof is exactly the same as the proof of Theorem~\ref{thmgibbs}, using the identification $\C^d\equiv \R^{2d}$ and replacing $|\lam' - \lam|$ with $\|\lam- \lam'\|$.

More precisely, the proof of the first claim follows the argument of Proposition~\ref{gibbssatisfiesM}, for which we referred
the reader to \cite[Prop.\,8.3]{BSSS}. It does not rely on Theorem~\ref{thmsobolevdimensionmulti}. The main claim, on
the absolute continuity of the projected measure requires an analog of Proposition~\ref{largesubmeasures}, which is more
complicated. For its proof, the reader was directed to \cite[Prop.\,8.4]{BSSS}, covering the one-parameter real-valued IFS case.
In the multi-parameter real-valued IFS case, a sketch of the proof may be found in \cite[Section 6]{BSSS2}.

In the concluding step of the derivation we apply Theorem~\ref{thmsobolevdimensionmulti}, analogously to 
the proof of Theorem~\ref{thmgibbs}, at the end of Section 3.5.
The details are left to the reader. 
\end{proof}

\subsection{Complex slicing lemma}
To prove Theorem \ref{thmsobolevdimensionmulti}, the key step is to reduce the estimation of pairwise parameter integrals to one-parameter estimates over disks in suitable complex lines.  The following lemma allows us to reduce the multiparameter transversality condition to a one-complex-parameter condition along suitable complex slices. It will be used to establish transversality of degree $\beta$ for multiparameter case, allowing us to apply the one-parameter estimates developed earlier.

\begin{lemma} \label{lemcomplexslicing}
Let $\{f_j^\lambda\}_{j\in\mathcal A}$,
$\lambda\in U\subset\mathbb C^d$, $d\ge2$, be a parametrized holomorphic conformal IFS satisfying
Assumptions ${\rm (MA1)-(MA4)}$ and the transversality condition ${\rm (MT)}$, with a constant $\eta>0$.
Then, for every $\lambda_0\in U$, there exists $\varepsilon_0>0$ such that
$B(\lambda_0,\varepsilon_0)\Subset U$
and the following property holds. For every $\omega,\tau\in\Omega$ with $\omega_1\ne\tau_1$, there
exists a unit vector $e\in\mathbb C^d$ such that, for every
$v\in(\mathbb Ce)^\perp,~~
\|v\|<\varepsilon_0$
the one-parameter family
$$ \left\{f_j^{\lambda_0+v+te}\right\}_{j\in\mathcal A},
\qquad t\in J_v, $$
where the set
\beq\label{def:Jv}
J_v := \left\{ t\in\mathbb C:
\lambda_0+v+te\in B(\lambda_0,\varepsilon_0) \right\}
= B_{\mathbb C}\Bigl(
0,\sqrt{\varepsilon_0^2-\|v\|^2} \Bigr),
\eeq
satisfies
$$
\left|
\Pi^{\lambda_0+v+te}(\omega)
- \Pi^{\lambda_0+v+te}(\tau)
\right| <\frac{\eta}{2}
\quad\Longrightarrow\quad
\left| \partial_t
\left( \Pi^{\lambda_0+v+te}(\omega)
- \Pi^{\lambda_0+v+te}(\tau)
\right) \right|
\ge\frac{\eta}{2}
$$
 for every $t\in J_v$.
Here $\partial_t$ denotes the complex derivative, and
$ (\mathbb Ce)^\perp
:= \left\{ v\in\mathbb C^d:
\sum_{i=1}^{d}v_i\overline{e_i}=0
\right\} $
is the Hermitian orthogonal complement of the complex line $\mathbb Ce$. The radius $\varepsilon_0$ is independent
of $\omega,\tau$. The vector $e$ may depend on $\lambda_0,\omega,\tau$, but not on $v$ or $t$.
\end{lemma}

This lemma is an extension of \cite[Lemma 5.9]{BSSS2} from the real to the complex case. Not surprisingly, the direction of $e$, 
depending on $\om,\tau$, $\om_1\ne \tau_1$,
is (the complex conjugate of) the direction of the gradient $\nabla_{\lam_0} (\Pi^\lam(\om)-\Pi^\lam(\tau))$. We provide complete details below.

\begin{proof}
Fix $\lambda_0\in U$, and choose $R>0$ such that $
\overline{B(\lambda_0,2R)}\subset U.$
For $\omega,\tau\in\Omega$, write
$$ F_{\omega,\tau}(\lambda)
:= \Pi^\lambda(\omega)-\Pi^\lambda(\tau). $$
Since the map $\lambda\mapsto\Pi^\lambda(\omega)$
is holomorphic on $U$ for every $\omega\in\Omega$,
the function $F_{\omega,\tau}$ is also holomorphic on $U$. Moreover, since the coding maps take values in $X$ and $\operatorname{diam}(X)=1$, we have
 $ |F_{\omega,\tau}(\lambda)|
= |\Pi^\lambda(\omega)-\Pi^\lambda(\tau)|
\le 1 $
for all $\lambda\in U$. Since $\overline{B(\lambda_0,2R)}\subset U$,
Cauchy's estimates give uniform bounds for the first and second parameter derivatives of $F_{\omega,\tau}$
on $B(\lambda_0,R)$, independently of $\omega,\tau$. Integrating along the line segment joining $\lambda_0$ to $\lambda$, we obtain constants
$L_0,L_1>0$, independent of $\omega,\tau$, such that $$
|F_{\omega,\tau}(\lambda)-F_{\omega,\tau}(\lambda_0)|
\le L_0\|\lambda-\lambda_0\|
$$
and
$$
\left\|
D_\lambda F_{\omega,\tau}(\lambda)
-
D_\lambda F_{\omega,\tau}(\lambda_0)
\right\|
\le L_1\|\lambda-\lambda_0\|
$$
for every $\lambda\in B(\lambda_0,R)$. Choose $ 0<\varepsilon_0<
\min\left\{
R,\frac{\eta}{2L_0},\frac{\eta}{2L_1}
\right\}. $
This choice is independent of the symbolic pair, and
$B(\lambda_0,\varepsilon_0)\Subset U$. Now fix $\omega,\tau\in\Omega$ with
$\omega_1\ne\tau_1$, and write
$F:=F_{\omega,\tau}$. If
$ |F(\lambda)|\ge\frac{\eta}{2}
~~ \text{for every }\lambda\in B(\lambda_0,\varepsilon_0), $
then the required implication holds trivially for any choice of the unit vector $e$.  We may therefore assume that there
exists $\lambda_*\in B(\lambda_0,\varepsilon_0)$ such that
$|F(\lambda_*)|<\eta/2$. By the choice of $\varepsilon_0$,
$$
|F(\lambda_0)|
\le
|F(\lambda_*)|
+
|F(\lambda_0)-F(\lambda_*)|
<
\frac{\eta}{2}+L_0\varepsilon_0
<\eta.
$$
Condition $(\rm MT)$, applied at $\lambda_0$, now gives
$ \|D_\lambda F(\lambda_0)\|\ge\eta. $
Let us set
$$ a_i:=\partial_{\lambda_i}F(\lambda_0),
~~ S:= \left(\sum_{i=1}^{d}|a_i|^2\right)^{1/2}
= \|D_\lambda F(\lambda_0)\|, $$
and define
$$
e:= \frac{(\overline{a_1},\ldots,\overline{a_d})}{S}. $$
Since $S\ge\eta>0$, the vector $e$ is well defined and
$\|e\|=1$. Also,
$
D_\lambda F(\lambda_0)[e]
=
\sum_{i=1}^{d}a_i\frac{\overline{a_i}}{S}
=
S.
$
Therefore, for every
$\lambda\in B(\lambda_0,\varepsilon_0)$,
$$
\begin{aligned}
|D_\lambda F(\lambda)[e]|
&\ge
|D_\lambda F(\lambda_0)[e]|
-
\left|
\bigl(
D_\lambda F(\lambda)-D_\lambda F(\lambda_0)
\bigr)[e]
\right|
\\
&\ge
S-
\left\|
D_\lambda F(\lambda)-D_\lambda F(\lambda_0)
\right\|\|e\|
\\
&\ge
S-L_1\|\lambda-\lambda_0\|
\\
&>
S-\frac{\eta}{2}
\ge\frac{\eta}{2}.
\end{aligned}
$$
Thus, the chosen direction $e$ gives
the  lower bound on the derivative throughout the parameter ball. 
Fix $v\in(\mathbb Ce)^\perp$ with $\|v\|<\varepsilon_0$. Since $\|e\|=1$ and $v$ is orthogonal to $\mathbb Ce$, we have
$
\|v+te\|^2=\|v\|^2+|t|^2.
$
Consequently,
$$
J_v
= \Bigl\{
t\in\mathbb C:
|t|<\sqrt{\varepsilon_0^2-\|v\|^2}
\Bigr\}
= B_{\mathbb C}
\Bigl(0,\sqrt{\varepsilon_0^2-\|v\|^2}\Bigr).
$$ 
The function
$ g_v(t):=F(\lambda_0+v+te), ~~ t\in J_v, $
is holomorphic. By the complex chain rule,
$$ g_v'(t) = D_\lambda F(\lambda_0+v+te)[e]. $$
Since
$\lambda_0+v+te\in B(\lambda_0,\varepsilon_0)$,
the preceding derivative estimate gives
$$
|g_v'(t)|\ge\frac{\eta}{2}
~~\text{for every }t\in J_v.
$$
In particular, this holds whenever
$|g_v(t)|<\eta/2$, as required. By construction, the radius $\varepsilon_0$ is independent
of $\omega,\tau$, whereas the direction $e$ is fixed for all parallel slices associated with the chosen
pair. This completes the proof.
\end{proof}
\subsection{Transversality of degree $\beta$ along complex slices}
\begin{lemma}
\label{lemcslicedtransverbeta}
Let $\{f_j^\lambda\}_{j\in\mathcal A}$,
$\lambda\in U\subset\mathbb C^d$, $d\ge2$, be a parametrized holomorphic conformal IFS satisfying
Assumptions ${\rm (MA1)-(MA4)}$ and the transversality condition $(\rm MT)$. For every $\lambda_0\in U$ and every $\beta>0$, there
exist constants $\varepsilon_0>0$ and $c_\beta>0$ such that $
J:=B(\lambda_0,\varepsilon_0)\Subset U $
has the following property.
For every pair of distinct sequences
$\omega,\tau\in\Omega$, there exists a unit vector $e\in\mathbb C^d$ such that, for every
$ v\in(\mathbb Ce)^\perp,
~~ \|v\|<\varepsilon_0,$
$$
\begin{aligned}
&
\left|
\Pi^{\lambda_0+v+te}(\omega)
-
\Pi^{\lambda_0+v+te}(\tau)
\right|
<
c_\beta d_{\lambda_0}(\omega,\tau)^{1+\beta}
\\
&\qquad\Longrightarrow\quad
\left|
\partial_t
\left(
\Pi^{\lambda_0+v+te}(\omega)
-
\Pi^{\lambda_0+v+te}(\tau)
\right)
\right|
\ge
c_\beta d_{\lambda_0}(\omega,\tau)^{1+\beta}
\end{aligned}
$$
holds for every $t\in J_v$, where  $J_v$ is from \eqref{def:Jv}.
Here $\partial_t$ denotes the complex derivative,
$(\mathbb Ce)^\perp$ is the Hermitian orthogonal complement defined in Lemma \ref{lemcomplexslicing}, and $d_{\lambda_0}$ is the metric defined in \eqref{def:metric} at the reference parameter $\lambda_0$. The constants $\varepsilon_0$ and $c_\beta$ are independent of $\omega,\tau,v,t$. The direction $e$ may depend on
$\lambda_0,\beta,\omega,\tau$, but not on $v$ or $t$.
\end{lemma}

 This lemma is an extension of \cite[Prop.\,5.10]{BSSS2} from the setting of conformal IFS on $\R$ to our current holomorphic setting. Here we do provide a 
complete proof, since the sketch of the proof in \cite{BSSS2} is very terse and lacks detail.

\begin{proof}
Fix $\lambda_0\in U$ and $\beta>0$, and let $\eta>0$ be the constant in $(\rm MT)$.  Let $ J_*:=B(\lambda_0,R_*)\Subset U$, where $R_*>0$
satisfies the conclusion of the Lemma \ref{lemcomplexslicing}.
We first recall the regularity estimates needed in the argument and explain their uniformity. For a unit vector $h\in\mathbb C^d$, write
$\partial_h G(\lambda):=D_\lambda G(\lambda)[h].$ The coordinatewise bounds in (MA2) and (MA3) give
the corresponding directional bounds, since $ \sum_{i=1}^{d}|h_i|\le\sqrt d. $
Moreover, $\|(\lambda_0+v+th)-(\lambda_0+v+sh)\|=|t-s|. $
Thus, on each complex slice, the maps
$t\mapsto f_j^{\lambda_0+v+th}$
satisfy the corresponding one-parameter
regularity assumptions, with constants independent of the unit direction $h$ and the transverse variable $v$. By the same chain-rule arguments as in Lemma \ref{Complexregularity} and Proposition \ref{Piparameterregularity},
applied to the families restricted to slices, there exist constants $B,L\ge1$ such that
\begin{equation}
\label{eqmulticompoderibd}
\begin{aligned}
|(f_{\mathbf a}^\lambda)''(z)|f
&\le B|(f_{\mathbf a}^\lambda)'(z)|,\\
|\partial_z\partial_h f_{\mathbf a}^\lambda(z)| &\le
L|\mathbf a|\,|(f_{\mathbf a}^\lambda)'(z)|
\end{aligned}
\end{equation}
for every finite word $\mathbf a \in \Om^*, z\in V, \lambda\in J_*$, and every unit vector $h$. Here primes denote derivatives with respect to $z$. (Recall that $V$ is an open neighborhood of $X$, mapped into a compact subset of $V$ by all the maps of the IFS $f_j^\lam$.)
Likewise, the argument of Proposition \ref{Piparameterregularity}, applied in unit complex parameter directions, gives a constant $P\ge1$ such that
\begin{equation}
\label{eqmulticodirbd}
|\partial_h\Pi^\lam(\varpi)|\le P
\end{equation}
for every $ \varpi\,\in\Omega$, $\lambda\in J_*$, and
$\|h\|=1$.
The constant $P$ is independent of  $\varpi$, 
$\lambda$, and the unit direction $h$. For a word $\mathbf a$ of length $n$,
\eqref{eqmulticompoderibd} gives
$ \left|
\frac{\partial_h(f_{\mathbf a}^\lambda)'(z)}
     {(f_{\mathbf a}^\lambda)'(z)}
\right|
\le Ln.$
Integrating the logarithm of the derivative modulus
along parameter segments in the convex ball $J_*$,
as in Lemma \ref{parametricBD}, yields
\begin{equation}
\label{eqmultiparamdericomparison}
e^{-Ln\|\lambda-\lambda'\|}
\le
\frac{|(f_{\mathbf a}^\lambda)'(z)|}
     {|(f_{\mathbf a}^{\lambda'})'(z)|}
\le
e^{Ln\|\lambda-\lambda'\|}
\end{equation}
for all $\lambda,\lambda'\in J_*$ and $z\in X$.  Choose $0<\varepsilon_0<R_*$ sufficiently small, so that
$  L\varepsilon_0
\le -\frac{\beta}{4}\log\gamma_2, $
and write
$ J:=B(\lambda_0,\varepsilon_0). $ Now  fix distinct $\omega,\tau\in\Omega$, and write
$ \mathbf a:=\omega\wedge\tau, ~~
n:=|\mathbf a|, ~~ r:=d_{\lambda_0}(\omega,\tau)
= \operatorname{diam}\bigl(f_{\mathbf a}^{\lambda_0}(X)\bigr). $
By the uniform contraction $(\rm MA4)$, since $\operatorname{diam}(X)=1$, we have
$0<r\le\gamma_2^n\le1.$
Our choice of $\varepsilon_0$ therefore gives $ e^{-Ln\varepsilon_0}
\ge\gamma_2^{n\beta/4}\ge r^{\beta/4}$ and
$e^{Ln\varepsilon_0}
\le\gamma_2^{-n\beta/4}\le r^{-\beta/4}.$
Combining these inequalities with
\eqref{eqmultiparamdericomparison}
and  \eqref{diamterderivacomp}, we obtain a constant $0<c_1\le1$ such that
\begin{equation}
\label{eqmultiprefixderibd} 
c_1r^{1+\beta/4}
\le |(f_{\mathbf a}^\lambda)'(z)|
\le c_1^{-1}r^{1-\beta/4}
\end{equation}
for every $z\in X$ and $\lambda\in J$.
After decreasing $c_1$ if necessary, from \eqref{twopointbdp} we get
\begin{equation}
\label{eqmultiptwoptbd}
|f_{\mathbf a}^\lambda(x)-f_{\mathbf a}^\lambda(y)|
\ge c_1r^{1+\beta/4}|x-y|
\end{equation}
for all $x,y\in X$ and $\lambda\in J$.
The constant $c_1$ is independent of $\omega,\tau$.  We next establish estimates for the variation of the derivatives of $f_{\mathbf a}^\lambda$ at 
nearby points of $X$. Choose $a_X>0$ such that
$ \{z\in\mathbb C:\operatorname{dist}(z,X)\le a_X\}
\subset V.$ If $x,y\in X$ and $|x-y|<a_X$, then the line segment joining
$x$ and $y$ lies in $V$.
The first estimate in
\eqref{eqmulticompoderibd},
integrated along this line segment, gives
$ |(f_{\mathbf a}^\lambda)'(x+s(y-x))|
\le e^{Ba_X}|(f_{\mathbf a}^\lambda)'(x)|, ~~ 0\le s\le1. $
Using this bound together with
\eqref{eqmultiprefixderibd}, integration
along the same line segment yields
\begin{equation}
\label{eqcloseptesti}
\begin{aligned}
|\partial_h f_{\mathbf a}^\lambda(x)
-\partial_h f_{\mathbf a}^\lambda(y)|
&\le
Cn r^{1-\beta/4}|x-y|,\\
|(f_{\mathbf a}^\lambda)'(x)
-(f_{\mathbf a}^\lambda)'(y)|
&\le C r^{1-\beta/4}|x-y|
\end{aligned}
\end{equation}
whenever $|x-y|<a_X$.
The constant $C\ge1$ is independent of the symbolic pair, $\lambda\in J$, and the unit direction $h$. Now, we apply Lemma \ref{lemcomplexslicing} to the shifted pair $\sigma^n\omega,~~\sigma^n\tau, $
whose first symbols are different, and let $e$ be the resulting unit vector.
Set $x_\lambda:=\Pi^\lambda(\sigma^n\omega),
~~ y_\lambda:=\Pi^\lambda(\sigma^n\tau),
~~ \Delta(\lambda):=x_\lambda-y_\lambda. $
Since $J\subset J_*$, Lemma \ref{lemcomplexslicing} gives
\begin{equation}
\label{eqmultishiftedtransv}
|\Delta(\lambda)|<\frac{\eta}{2}
\quad\Longrightarrow\quad
|\partial_e\Delta(\lambda)|\ge\frac{\eta}{2}
\end{equation}
for every $\lambda\in J$.
Indeed, every point of $J$ lies on one of the parallel complex slices associated with $e$.
This is the step at which Lemma
\ref{lemcomplexslicing} replaces condition (T)
in the one-parameter argument. Now, write
$ F(\lambda):=\Pi^\lambda(\omega)-\Pi^\lambda(\tau)
= f_{\mathbf a}^\lambda(x_\lambda)
- f_{\mathbf a}^\lambda(y_\lambda). $
By the chain rule,
\begin{equation}
\label{eqmultitransvdecomps}
\partial_eF(\lambda)=A_1+A_2+A_3,
\end{equation}
where
$$
\begin{aligned}
A_1&:=
(\partial_e f_{\mathbf a}^\lambda)(x_\lambda) - (\partial_e f_{\mathbf a}^\lambda)(y_\lambda),\\
A_2&:= (f_{\mathbf a}^\lambda)'(x_\lambda)
\,\partial_e\Delta(\lambda),\\
A_3&:= \left(
(f_{\mathbf a}^\lambda)'(x_\lambda)
- (f_{\mathbf a}^\lambda)'(y_\lambda)
\right)\partial_e y_\lambda.
\end{aligned} $$
Here $\partial_e f_{\mathbf a}^\lambda$ denotes directional derivative with respect to the parameter while holding its argument fixed. 
By \eqref{eqmultiprefixderibd},
$ |A_2| \ge c_1r^{1+\beta/4}|\partial_e\Delta(\lambda)|.$
Also, by \eqref{eqmulticodirbd}
and \eqref{eqcloseptesti},
after increasing $C$ if necessary,
$ |A_1|+|A_3|
\le C(n+1)r^{1-\beta/4}|\Delta(\lambda)|$
whenever $|\Delta(\lambda)|<a_X$.
Let $ H_\beta:=
\sup_{n\ge0}(n+1)\gamma_2^{n\beta/4}<\infty, $
and choose
$$ c_\beta:= \min\left\{
\frac{c_1a_X}{2}, \frac{c_1\eta}{4},
\frac{\eta c_1^2}{4CH_\beta} \right\}>0.$$
All quantities in this choice are independent of the symbolic pair and the slice.
Suppose that
$|F(\lambda)|<c_\beta r^{1+\beta} $
for some $\lambda\in J$.
By \eqref{eqmultiptwoptbd},
$ |\Delta(\lambda)|
< \frac{c_\beta}{c_1}r^{3\beta/4} \le
\frac{c_\beta}{c_1}. $
The choice of $c_\beta$ ensures that
$|\Delta(\lambda)|<a_X,~~
|\Delta(\lambda)|<\frac{\eta}{2}.$
Thus \eqref{eqmultishiftedtransv} applies, and
$|\partial_e\Delta(\lambda)|\ge\frac{\eta}{2}.$
Using \eqref{eqmultitransvdecomps}
and the bounds above, we obtain
$$\begin{aligned}
|\partial_eF(\lambda)|
&\ge |A_2|-|A_1|-|A_3|\\
&\ge \frac{c_1\eta}{2}r^{1+\beta/4}
- C(n+1)r^{1-\beta/4}|\Delta(\lambda)|\\
&\ge \frac{c_1\eta}{2}r^{1+\beta/4}
- \frac{Cc_\beta}{c_1}(n+1)r^{1+\beta/2}\\
&= c_1r^{1+\beta/4}
\left[ \frac{\eta}{2}
- \frac{Cc_\beta}{c_1^2}(n+1)r^{\beta/4}
\right].
\end{aligned}$$
Since
$ (n+1)r^{\beta/4}
\le (n+1)\gamma_2^{n\beta/4}
\le H_\beta, $
our choice of $c_\beta$ gives
$$ |\partial_eF(\lambda)|
\ge \frac{c_1\eta}{4}r^{1+\beta/4}
\ge c_\beta r^{1+\beta}.
$$
The last inequality uses $0<r\le1$ and
$c_\beta\le c_1\eta/4$. Finally, for $v\in(\mathbb Ce)^\perp$ with
$\|v\|<\varepsilon_0$ and $t\in J_v$, the  chain rule gives
$$ \partial_tF(\lambda_0+v+te)
=D_\lambda F(\lambda_0+v+te)[e]
=\partial_eF(\lambda_0+v+te).$$
The preceding estimate therefore proves the required implication on every slice.
The case $n=0$ is also covered, since
$f_{\mathbf a}^\lambda=\mathrm{id}$, $r=1$, and $A_1=A_3=0$. In this case, the required estimate follows directly from Lemma \ref{lemcomplexslicing}.
Finally, the constants $\varepsilon_0$ and $c_\beta$ are independent of $\omega,\tau,v,t$, while the direction $e$ is fixed for all slices associated with the chosen pair.
\end{proof}


\subsection{Average Sobolev norm estimates}

\begin{theorem}\label{thmenergymultip}
    Let $\{f_j^\lambda\}_{j\in\mathcal A}$,
$\lambda\in U\subset\mathbb C^d$, $d\ge2$, be a parametrized holomorphic conformal IFS satisfying Assumptions ${\rm (MA1)-(MA4)}$ and the transversality condition $(\rm MT)$.
Let $\{\mu_\lambda\}_{\lambda\in U}$ be a collection of finite Borel measures on $\Omega$ satisfying ${\rm (M)}$. Fix $\lambda_0\in U$, $\beta>0$, $\gamma>0$,
$\varepsilon>0$, and $q>1$ such that
$2+2\gamma+\varepsilon<q<2+\theta,$
where $\theta$ is the exponent in \textnormal{(M)}. Then there exists a sufficiently small open ball
$J=B(\lambda_0,R)\Subset U$
such that, for every smooth function
$\rho\in C_c^\infty(\mathbb C^d)$ with
$0\le\rho\le 1 ~~\text{and}~~
\operatorname{supp}(\rho)\subset J,$
there exist constants $\widetilde C_1>0$ and $\widetilde C_2>0$ such that
\begin{equation}
\label{eqenergymultip}
\int_J
\|\nu_\lambda\|_{2,\gamma}^{2}\,
\rho(\lambda)\,dV_{2d}(\lambda)
\le
\widetilde C_1\,
\mathcal E_{q(1+5\beta)}(\mu_{\lambda_0},d_{\lambda_0})
+
\widetilde C_2,
\end{equation}
where $\nu_\lambda=(\Pi^\lambda)_*\mu_\lambda$.
Here $dV_{2d}$ denotes the $2d$-dimensional Lebesgue measure
on the parameter space $\mathbb C^d$.
\end{theorem}

To prove Theorem \ref{thmenergymultip},
we follow the proof of the one-parameter energy estimate \eqref{want:est} up to the  ``adjustment kernel''  $e_j(\omega,\tau,\lambda)$,
defined  as in \eqref{def:error}, at the depth $n_j=\widetilde c\,j$, for $\lambda\in J\subset\mathbb C^d$.

Let $\varepsilon_0>0$ be as in
Lemma \ref{lemcslicedtransverbeta}.
Choose $R>0$ sufficiently small that
$$ 2R<\varepsilon_0, ~~ 2c(4R)^\theta\le\xi,$$
where $c,\theta$ are from (M) and $\xi$ is chosen as above. Let
$$ J:=B(\lambda_0,R),~~
\widehat J:=B(\lambda_0,2R).$$
Thus, the transversality of degree $\beta$ and the required uniform regularity estimates hold on $\widehat J$, whereas
$\operatorname{supp}(\rho)\subset J\Subset\widehat J$.

As in the proof of Theorem \ref{EnergyTHM}, the energy estimate reduces to a pairwise kernel estimate. The same argument applies in the multiparameter setting, with integration taken with respect to $dV_{2d}$.
It therefore suffices  to establish the following. 

\begin{proposition}
\label{proppairwisemulti}
{\em Suppose that we are in the setting of
Theorem \ref{thmenergymultip}.
There exists a constant $C>0$, independent of
$j,\omega,\tau$, such that for every pair of distinct $\omega,\tau\in\Omega$ and every $j\in\mathbb N$,
\begin{equation}
\label{eqpairwisemultip}
\begin{aligned}
&\left|
\int_J
\psi\! \left(
2^j\bigl(
\Pi^\lambda(\omega)-\Pi^\lambda(\tau)
\bigr) \right)
e_j(\omega,\tau,\lambda)
\rho(\lambda)\,dV_{2d}(\lambda)
\right|
\\ &\qquad\le C\,\widetilde c\,j\,
2^{Q(2+c)\xi\widetilde c j}
\left( 1+ 2^j
d_{\lambda_0}(\omega,\tau)^{1+5\beta}
\right)^{-q}.
\end{aligned}
\end{equation}
}
\end{proposition}

\begin{proof}
Let $\omega,\tau\in\Omega$, $\om\ne \tau$, and $r:=d_{\lambda_0}(\omega,\tau).$
Let $e\in\mathbb C^d$ be the unit direction given by Lemma \ref{lemcslicedtransverbeta}
for this pair. We use the orthogonal decomposition
$\mathbb C^d=(\mathbb Ce)^\perp\oplus\mathbb Ce$
and write
$\lambda=\lambda_0+v+te,~~
v\in(\mathbb Ce)^\perp,~~ t\in\mathbb C.$
Since this is a unitary change of coordinates, we have
$ dV_{2d}(\lambda)
= dV_{2d-2}(v)\,dA(t).$
For fixed $v$, let
$$ \lambda_v(t):=\lambda_0+v+te,
~~ \rho_v(t):=\rho(\lambda_v(t)), $$
and define
$$ \Phi_v(t):=
\frac{ \Pi^{\lambda_v(t)}(\omega)
- \Pi^{\lambda_v(t)}(\tau) }{r}.
$$
By Lemma \ref{lemcslicedtransverbeta},
on every relevant complex slice we have
$$
|\Phi_v(t)|<c_\beta r^\beta
\quad\Longrightarrow\quad
|\partial_t\Phi_v(t)|
\ge c_\beta r^\beta .
$$
Moreover, the estimates from Proposition \ref{projectionregularity}, applied in unit complex directions as explained above, give a constant $C_\beta>0$, independent of $\omega,\tau,v,e$,
such that
$$ |\partial_t\Phi_v(t)|
\le C_\beta r^{-\beta} \ \ \ \ \ \mbox{and}\ \ \ \ \ \ 
 |\partial_t\Phi_v(t)-\partial_t\Phi_v(s)|
\le C_\beta r^{-\beta}|t-s|$$
for all $s,t\in J_v$.
Here we use the fact that $\|e\|=1$ and
$\|\lambda_v(t)-\lambda_v(s)\|=|t-s|.$
Thus, the same regularity estimates used in the proof of \eqref{parameterintegral} hold uniformly on the complex slices, with the fixed reference metric $d_{\lambda_0}$.

Furthermore, condition $(\rm M)$ holds uniformly along every complex slice. Since the reference measure remains $\mu_{\lambda_0}$, the same
bounds for $e_j$, including its parameter variation, remain valid with constants independent of $v$ and $e$. We apply the one-parameter argument on the sliced disks $J_v$, using the regularity and transversality estimates available on the corresponding slices of the larger ball $\widehat J$.

To control the supports of the sliced cutoffs, set
$$ \delta_\rho:= \operatorname{dist}
\bigl( \operatorname{supp}\rho,
\mathbb C^d\setminus J
\bigr)>0.$$
For every transverse variable $v$ with
$\rho_v\not\equiv0$, we have

$$
\supp(\rho_v)\subset J_v +(\lam_0+v) \subset J \implies \dist\bigl(\supp(\rho_v), \C^d\setminus (J_v+(\lam_0+v)\bigr) \ge \delta_\rho.
$$

Thus the supports of the sliced cutoffs remain uniformly separated from the boundaries of their respective disks. Moreover, the derivatives of
$\rho_v$ with respect to the real and imaginary parts of $t$ are uniformly bounded in $v$ and $e$, since $\rho$ is smooth and $\|e\|=1$.
These properties, together with the uniform regularity estimates and transversality of degree $\beta$ established above, allow us to repeat the proof of the one-parameter estimate
\eqref{parameterintegral} on every relevant slice. Here the reference quantities $\mu_{\lambda_0}$
and $r=d_{\lambda_0}(\omega,\tau)$ remain fixed.  Thus, the isolating-zeros argument, the
holomorphic inverse branches, the planar change of variables in the $t$-plane, etc., imply, as in the proof of Proposition~\ref{propparameterintegral},
 the inequality
$$
\left| \int_{J_v}
\psi\!\left(
2^j\bigl( \Pi^{\lambda_v(t)}(\omega)
- \Pi^{\lambda_v(t)}(\tau)
\bigr) \right)
e_j(\omega,\tau,\lambda_v(t))
\rho_v(t)\,dA(t) \right| \le
C\,\widetilde c\,j\,
2^{Q(2+c)\xi\widetilde c j} \left(
1+2^jr^{1+5\beta} \right)^{-q},
$$
where $C$ is independent of $v$, $\omega$, $\tau$, and $j$. In particular, the constant is uniform in the chosen unit direction $e$.
Finally, Fubini's theorem and the  local decomposition of the parameter space give
$$
\begin{aligned}
& \left| \int_J
\psi\!\left( 2^j\bigl(
\Pi^\lambda(\omega)-\Pi^\lambda(\tau) \bigr) \right)
e_j(\omega,\tau,\lambda)
\rho(\lambda)\,dV_{2d}(\lambda)
\right| \\
&\quad\le \int_{B(0,R)\cap(\mathbb Ce)^\perp}
\left| \int_{J_v}
\psi\!\left(
2^j\bigl( \Pi^{\lambda_v(t)}(\omega)
-\Pi^{\lambda_v(t)}(\tau)
\bigr) \right)
e_j(\omega,\tau,\lambda_v(t))
\rho_v(t)\,dA(t)
\right| dV_{2d-2}(v).
\end{aligned}
$$
The $(2d-2)$-dimensional volume of
$B(0,R)\cap(\mathbb Ce)^\perp$ is finite and
independent of the unit direction $e$.
Integrating the preceding uniform slice-wise estimate, we obtain  \eqref{eqpairwisemultip}, as desired.

Although $e$ may depend on the symbolic pair
$(\omega,\tau)$, it is fixed for all corresponding parallel slices, and the final constant is independent of this choice.
\end{proof}
\begin{lemma}
\label{correlationdimcontinuitymulti}
Let $\{f_j^\lambda\}_{j\in\mathcal A}$,
$\lambda\in U\subset\mathbb C^d$, $d\ge2$, be a parametrized holomorphic conformal IFS satisfying Assumptions ${\rm (MA1)-(MA4)}$.
Let $\{\mu_\lambda\}_{\lambda\in U}$ be a collection of finite Borel measures on $\Omega$ satisfying ${\rm (M)}$.
Then the map $U\ni\lambda \longmapsto
\dim_{\mathrm{cor}}(\mu_\lambda,d_\lambda)$
is continuous.
\end{lemma}
\begin{proof}
The proof is very similar to that of Lemma \ref{correlationdimcontinuity}, so we will be brief.
Let $\lambda_0\in U$ and choose a sufficiently small open ball $J\Subset U$, centered at $\lam_0$.
As in the one-parameter case,
is suffices  to show that there exists a constant $\widehat C>0$ such that for arbitrary positive $\alpha$ and $\eps$ we have
$
 \mathcal E_\alpha(\mu_\lambda,d_\lambda)
 \le \widehat C \mathcal E_{\alpha+\varepsilon}(\mu_{\lambda'},d_{\lambda'}),
$
for all $\lambda,\lambda'\in J$ sufficiently close. 
The inequality \eqref{eqmultiparamdericomparison},
together with \eqref{diamterderivacomp}, gives
constants $C\ge1$ and $L>0$ such that
\beq \label{dicom}
 \operatorname{diam}\bigl(f_u^\lambda(X)\bigr)
\ge C^{-1}e^{-Ln\|\lambda-\lambda'\|}
\operatorname{diam}\bigl(f_u^{\lambda'}(X)\bigr)
\eeq
for every $u\in\mathcal A^n$, $n\ge0$, and all
$\lambda,\lambda'\in J$. The constants $C$ and $L$ are independent of the
word $u$, its length $n$, and the parameter vectors $\lambda,\lambda'\in J$. We have
\begin{eqnarray*}
 \mathcal E_\alpha(\mu_\lambda,d_\lambda) & = & \sum_{n=0}^{\infty}
 \sum_{u\in\mathcal A^n} \sum_{\substack{i,j\in\mathcal A\\ i\neq j}} \operatorname{diam}\bigl(f_u^\lambda(X)\bigr)^{-\alpha}
 \mu_\lambda([ui])\mu_\lambda([uj]) \\
 & \le & \sum_{n=0}^{\infty}
 \sum_{u\in\mathcal A^n} \sum_{\substack{i,j\in\mathcal A\\ i\neq j}} \operatorname{diam}\bigl(f_u^\lambda(X)\bigr)^{-\alpha}
 e^{2c(n+1)\|\lambda-\lambda'\|^\theta}
\mu_{\lambda'}([ui])\mu_{\lambda'}([uj]) \\
& \le & C^\alpha \sum_{n=0}^{\infty}
 \sum_{u\in\mathcal A^n} \sum_{\substack{i,j\in\mathcal A\\ i\neq j}} \operatorname{diam}\bigl(f_u^{\lambda'}(X)\bigr)^{-\alpha}
 e^{n\alpha L\|\lam-\lam\|'+2c(n+1)\|\lambda-\lambda'\|^\theta}
\mu_{\lambda'}([ui])\mu_{\lambda'}([uj]),
\end{eqnarray*}
where we used (M) and \eqref{dicom}. Noting that $\diam\bigl(f_u^{\lambda'}(X)\bigr)\le \gam_2^n$, we obtain 
$$
 \mathcal E_\alpha(\mu_\lambda,d_\lambda) \le \what C \sum_{n=0}^\infty \sum_{u\in\mathcal A^n} \sum_{\substack{i,j\in\mathcal A\\ i\neq j}} 
 \diam\bigl(f_u^{\lambda'}(X)\bigr)^{-(\alpha+\eps)} 
\mu_{\lambda'}([ui])\mu_{\lambda'}([uj]) =\what C \mathcal E_{\alpha+\varepsilon}(\mu_{\lambda'},d_{\lambda'}),
$$
for $\lam,\lam'$ sufficiently close and appropriate $\what C>0$, as desired.
\end{proof}
\begin{proof}[On the proof of Theorem~\ref{thmsobolevdimensionmulti}] 
The goal is to prove \eqref{Sbboundmulti} for a.e.\ $\lam\in \wtil U$. This is done similarly to the proof of 
Theorem~\ref{thmsobolevdimension}, applying 
Theorem~\ref{thmenergymultip} and Lemma~\ref{correlationdimcontinuitymulti}
We omit the details.
\end{proof}

\section{Examples}

We focus on {\em natural measures} corresponding to conformal IFS on $X\subset \C$.
Recall that the natural measure for a (general) conformal IFS $\{f_j\}_{j\in \Ak}$ on the Euclidean space
is the push-forward $\nu = (\Pi_\Fk)_*\mu$
where $\mu$ is the Gibbs measure
on $\Om = \Ak^\N$, corresponding to the {\em geometric potential} $\Psi_\Fk$, given by
$$
\Psi_\Fk(\om) = s\log|f_{\om_1}'(\Pi_\Fk(\sig\om))|,\ \ \om\in \Om.
$$
 This measure is sometimes called the {\em geometric measure}, see \cite[Chapter 9]{PU}.
Here $s=s(\Fk$),   called the {\em conformal dimension}
of the IFS,
is the solution of Bowen's equation $P_\Fk(s)=0$, where
$P_\Fk$ is the pressure function, which can be defined by
$$
P_\Fk(t)=\lim_{n\to\infty} \frac{1}{n} \log\sum_{W\in \Ak^n} \|f_W'\|^t.
$$

Moreover, $s(\Fk)$ is the local dimension of the measure $\mu$  with respect to the metric $d$ corresponding to the IFS, see \eqref{def:metric},
which exists at {\em every} point in $\Om$: in fact,
$$
\mbox{for all}\ \om \in \Om,\ \ \ \ \lim_{n\to \infty} \frac{\log \mu([\om_1\ldots \om_n])}{\log(\diam_d([\om_1\ldots \om_n]))}
= \lim_{n\to \infty} \frac{\log \mu([\om_1\ldots \om_n])}{\log|f_{\om_1\ldots \om_n}(X)|} = s(\Fk),
$$
and hence 
\beq \label{corrdimnat}
\dim_{\rm corr} (\mu,d) = s(\Fk),
\eeq
(as well as all other versions of dimension of $\mu$). This fact is a special property of the geometric measure, which is well-known. 
See, e.g., the proof of \cite[Theorem 14.2.2]{BSSbook} on p.\,401; Section 14 in \cite{BSSbook} is concerned with conformal IFS on $\R$, but everything immediately
extends to the case of
conformal IFS on $\C$ or on $\R^d$, for $d\ge 2$. For an earlier reference in a closely related context, see \cite[Theorem 9.1.6]{PU}, which considers
conformal repellers in $\R^d$.

We will also need to verify that  geometric Gibbs measures corresponding to parametrized families of IFS satisfy the properties needed for the application of 
Theorem~\ref{thmgibbs}.

\begin{proposition} \label{prop:helpgibbs}
{\em Let $\{f_j^\lambda\}_{j\in\mathcal A}$ be a parametrized holomorphic conformal IFS satisfying Assumptions {\rm (HA1)-(HA4)}. Let $\{\mu_\lambda\}_{\lambda\in U}$ be a family of shift-invariant Gibbs measures on $\Omega$ corresponding to the 
continuous potentials given by
$$
\phi^\lam:=\Psi_{\Fk^\lam}(\om) = s(\Fk^\lam)\cdot\log|(f^\lam)'_{\om_1}(\Pi_{\Fk^\lam}(\sig\om))|,\ \ \om\in \Om.
$$
Then the family of Gibbs measures satisfies the properties \eqref{gib1} and \eqref{gib2}.
}
\end{proposition}

\begin{proof}[About the proof]
The proof is exactly as in \cite[Theorem 10.3]{BSSS}. In the proof of that theorem there is also the assumption of (T), but it is needed only for the concluding step of
absolute continuity claim; the verification of \eqref{eqpotentialsymbolicregularity} and \eqref{eqpotentialparameterregularity} is completely general. Lemma 8.2 in \cite{BSSS},
which is used in the proof, is purely symbolic, and does not depend on the dimension of the underlying space.
\end{proof}

\subsection{One-parameter case}
\textbf{Absolute continuity of the natural measure for some complex non-uniform self-similar measures.}

Consider the IFS family $$\Fk^{\lam,\gam} = \{\lam z, \gam z+1\},\ \ \mbox{with}\ \ \lam,\gam\in \D,$$
in the complex plane. This is a non-homogeneous self-similar IFS (for $\gam\ne e^{it} \lam$). The similarity dimension of the IFS is
$$
s=s_{\lam,\gam}>0,\ \ \mbox{such that}\ \ |\lam|^s + |\gam|^s = 1.
$$
Given a probability vector $\bp = (p_1,p_2)>0$, we consider the corresponding 
self-similar measure $\nu_{\lam,\gam}^\bp$.
The similarity dimension of this measure is
$$
s_\bp(\lam,\gam) = \frac{p_1\log p_1 + p_2\log p_2}{p_1\log |\lam| + p_2 \log|\gam|}\,.
$$
In the paper Solomyak and {\'S}piewak \cite{SS25}, it was shown that given $\bp>0$, for Lebesgue a.e.\ $(\lam,\gam)$, such that $s_\bp(\lam,\gam)>2$,
the measure $\nu_{\lam,\gam}^\bp$ is absolutely continuous with respect to the planar Lebesgue measure. We focus on the {\em
natural self-similar measure} $\wt\nu_{\lam,\gam}$ for the IFS, which maximizes the similarity dimension.
It is well-known that this dimension is equal to $s=s_{\lam,\gam}$,
obtained with the choice of probabilities $p_1=|\lam|^s,\ p_2=|\gam|^s$. It is expected that $\wt\nu_{\lam,\gam}$ is absolutely continuous for a.e.\ $(\lam,\gam)$, such that 
$s_{\lam,\gam}>2$. (Note that this does not follow from the results of \cite{SS25}, since there the probabilities are fixed in advance, and the special choice of $\bp$ for the
natural measure may turn out to be in the set of exceptions in Fubini's Theorem.) Here we obtain a partial result in this direction.

\begin{proposition} {\em
Fix $c\in (c_0,1)$, where $c_0=(\frac{5^{5/4}}{4}-1)^{1/2}\approx 0.9323$, 
and consider the family $\Fk_c^\lam:=\Fk^{\lam,c\lam} = \{\lam z, c\lam z+1\}$, with a single complex parameter $\lam\in \D$. 
We claim that the corresponding natural measure $\wt\nu_{\lam,c\lam}$ is absolutely continuous,  with an $L^2$-density, for a.e.\ $\lam\in \D\setminus \R$, such that 
\beq \label{annulus}
\frac{1}{(1+c^2)^{1/2}} < |\lam| < 2\times 5^{-5/8} \approx 0.73143.
\eeq
}
\end{proposition}

\begin{proof}
 Assumptions (HA1)-(HA4) are easily checked. We can apply Theorem~\ref{thmsobolevdimension}, avoiding the use of thermodynamic formalism, since there is
an easy formula for the natural measures and condition (M) may be verified directly. 
Alternatively, we may apply Theorem~\ref{thmgibbs}, relying on Proposition~\ref{prop:helpgibbs}.
 The main difficulty is to show the transversality condition.

We use the alphabet $\Ak=\{0,1\}$, and denote $\lam_0:=\lam,\ \lam_1:= c\lam,\ a_0:= 0,\ a_1:=1$, so that the IFS can be written
$$
\Fk_c^{\lam}=\{\lam_j z  + a_j\}_{j\in \{0,1\}}.
$$
Then we can write for $\om\in \Ak^\N$:
\begin{eqnarray}
\Pi^\lam(\om) & = & a_{\om_1} + \lam_{\om_1}\bigl(a_{\om_2} + \lam_{\om_2}(a_{\om_3}+ \ldots)\bigr) \notag \\
& = & \sum_{n=0}^\infty b_n \lam^n,\ \ \mbox{where}\ \ b_n\in \{0, c^k,\ k\ge 0\}. \label{series}
\end{eqnarray}
For the purpose of checking transversality, we can assume that $\om\in [1],\ \tau\in [0]$, and consider the function $F_{\om,\tau}(\lam) = \Pi^\lam(\om) - \Pi^\lam(\tau)$.
Transversality (T) in a region $G\subset \D$ follows from the condition that the functions $F_{\om,\tau}(\lam)$ have no double zeros in $G$, for all $\om\in [1],\ \tau\in [0]$,
see e.g., the proof of \cite[Lemma 5.2]{BS2}. Now, \eqref{series} implies for $\om\in [1],\ \tau\in [0]$:
$$
F_{\om,\tau}(\lam) = \Pi^\lam(\om) - \Pi^\lam(\tau) = 1 + \sum_{n=1}^\infty b_n \lam^n,$$
where
$$
b_n\in \{0, \pm c^k, \pm (c^k-c^\ell),\ k,\ell\ge 0\}\subset [-1,1].
$$
It is proved in \cite[Theorem 2]{BBBP} that a power series of the form $1+\sum_{n=1}^\infty b_n\lam^n$, with $b_n\in [-1,1]$ cannot have a non-real double zero of
modulus less than $2\times 5^{-5/8}$. Hence the transversality condition for the family $\Fk_c^\lam$ holds in the disk $\{\lam\in \C: |\lam|< 2\times 5^{-5/8}\}$ for all $c<1$.

 Now we can apply Theorem~\ref{thmsobolevdimension} in the appropriate range of parameters.
 In order to confirm a.e.\ absolute continuity with an $L^2$ density we need to have $\dim_{\rm cor}(\mu^\lam_c)>2$, where $\mu_{\lam,c}$ is the Bernoulli measure
with the weights $|\lam|^s$ and $(c|\lam|)^s$ such that $|\lam|^s+(c|\lam|)^s=1$.
In view of \eqref{corrdimnat}, 
this is equivalent to  $s(\Fk_c^\lam)>2$, which can be written as
$$
|\lam|^2 + c^2|\lam|^2 >1.
$$

This yields the lower bound in \eqref{annulus}, and the condition on $c_0$ comes from the requirement that the annulus in \eqref{annulus} is nonempty.
The proof is complete.
\end{proof}

\subsection{Multiparameter case}

\subsubsection{Translation families} 
The simplest class of parameterized IFS's, for which the transversality condition may be verified under certain assumptions, consists of {\em translation families},
namely, we fix an IFS $\{\phi_1,\ldots,\phi_d\}$ and consider the family of perturbations $\{\phi_1 + \lam_1,\ldots, \phi_d + \lam_d\}$, with a $d$-dimensional parameter
$\lam=(\lam_1,\ldots,\lam_d)$. Such families were studied in \cite{SSU1,SSU2} and many other papers, see also \cite[Section 14]{BSSbook}.

Suppose that $\{\phi_1,\ldots,\phi_d\}$ is a contractive conformal IFS on a bounded open set $X\subset \C$. Consider the IFS family
$$
\Fk^{\small \blam} = \{\phi_1(z) + \lam_1,\ldots, \phi_d(z) + \lam_d\},\ \ \ \mbox{where}\ \ \ \blam = (\lam_1,\ldots,\lam_d) \in U\subset \C^d,
$$
is such that $\Fk^{\small \blam}$ is still an IFS on $X$.

\begin{lemma} \label{lem:mpt}
Suppose that for any $i\ne j$ holds
\beq \label{eq:mpt1}
\|\phi'_i\|_\infty + \|\phi'_j\|_\infty <1.
\eeq
Then the family $\Fk^{\small \blam}$ satisfies the multiparameter transversality condition (MT).
\end{lemma}

\begin{remark} (a) It is possible to weaken the assumption \eqref{eq:mpt1} by requiring the inequality only on the set 
$$
\{z\in X: \phi_i(z) + \lam_i \in \phi_j(X) + \lam_j\}\ \ \ \mbox{for all $i\ne j$ and $\blam \in B(\blam_0,\eps)$, for all $\blam_0\in U$.}
$$

(b)
It is possible to reduce the number of parameters from $d$ to $d-1$, since the IFS $\{\phi_1(z) + \lam_1,\ldots, \phi_d(z) + \lam_d\}$ is conjugate to the IFS
$\{\phi_1(z), \phi_2(z) + (\lam_2-\lam_1),\ldots, \phi_d(z) + (\lam_d-\lam_1)\}$ via a linear change of coordinates; however, then our method would require a stronger assumption
on the IFS to ensure (MT).
\end{remark}

The proof is analogous to \cite[Theorem 14.5.2]{BSSbook}, which deals with hyperbolic IFS on the line, so we leave it to the reader (the changes are simply to replace the 
real variable of the IFS functions and real parameters by complex ones).

\begin{example}
Let 
$$
\phi_j^{\blam}(z) = \lam_j + e^{i\theta_j}\cdot \frac{2z}{5} + \frac{z^2}{20},\ \ \ \mbox{where}\ \ \ \theta_j\in [0,2\pi),\ \ |\lam_j|\le \frac{1}{4}\,,\ \ j=1,\ldots,d,
$$
with $d\ge 2$. We have $|z|\le \half \implies |\phi_j^{\blam}(z)|<\half$, hence this is a $d$-parameter family of conformal IFS on the disk $B(0,\half)$. Further,
$$
\frac{31}{80}=\frac{2}{5} - \frac{1}{80}\le \bigl|\bigl(\phi_j^{\blam}\bigr)'(z)\bigr| \le \frac{2}{5} + \frac{1}{80} < \half,\ \ \ z\in B(0,1/2),
$$
for all $j\le d$.
It follows that \eqref{eq:mpt1} holds, so the multiparameter transversality condition (MT) is satisfied. 

Now we are going to show that the {\em natural measure}, associated with $\Fk^{\blam}$, is absolutely continuous with respect to
the planar Lebesgue measure,  with a density in $L^2$, for a.e.\ $\blam \in \ov B(0,1/4)^d$, whenever $d\ge 7$.

Recall that the natural measure for a (general) conformal IFS $\Fk=\{f_j\}_{j\in \Ak}$ on a compact set $\ov X\subset \C$ with a nonempty interior,
is the push-forward $\nu = (\Pi_\Fk)_*\mu$
where $\mu$ is the Gibbs measure
on $\Om = \Ak^\N$, corresponding to the geometric potential $\Psi_\Fk$, given by
$$
\Psi_\Fk(\om) = \log|f_{\om_1}'(\Pi_\Fk(\sig\om))|^s,\ \ \om\in \Om.
$$
Here $s=s_\Fk$  (sometimes called the {\em conformal dimension}
of the IFS)
is the solution of Bowen's equation $P_\Fk(s)=0$, where
$P_\Fk$ is the pressure function, which can be defined by
$$
P_\Fk(t)=\lim_{n\to\infty} \frac{1}{n} \log\sum_{W\in \Ak^n} \|f_W'\|^t.
$$
The measure $\mu$ is exact-dimensional, of dimension $s$, with respect to the metric corresponding to the IFS, see \eqref{def:metric}.

\begin{lemma} \label{lem:confdim}
If $\Fk = \{f_j\}_{j\in \Ak}$ is a conformal IFS on $\ov X$ and 
$$
\sum_{j\in \Ak} \bigl(\min_{z\in \ov X} |f'_j(z)|\bigr)^\gam =1,
$$
then $s_\Fk\ge \gam$.
\end{lemma}

This is a standard fact, but we provide a brief sketch for completeness.

\begin{proof}
Using the Bounded Distortion Principle, one can show, similarly to \cite[Section 14.2]{BSSbook}, that $s_\F = \lim_{n\to \infty} s_n$, where $s_n$ is such that
$$
\sum_{W\in \Ak^n} \|f_W'\|^{s_n}=1.
$$
Denote $r_j^{\min}:=  \min_{z\in \ov\D} |f'_j(z)|$. By the Chain Rule, given $W = w_1\ldots w_n$, we have $$\|f_W'\|\ge r^{\min}_{w_1}\cdots r_{w_n}^{\min},$$
hence
$$
\sum_{W\in \Ak^n} \|f_W'\|^\gam \ge \Bigl(\sum_{j\in \Ak}(r_j^{\min})^\gam\Bigr)^n=1.
$$
Therefore, $s_n\ge \gam$ for all $n$, and hence $s_\F = \lim_{n\to \infty} s_n\ge \gam$. 
\end{proof}

To justify the typical absolute continuity claim in the example, note that 
$$
\min\left\{\bigl|\bigl(\phi_j^{\blam}\bigr)'(z)\bigr|^2:\ z\in \ov{B(0,1/2)}\right\} \ge (31/80)^2>0.15,
$$
hence the conformal dimension of the IFS is greater than 2, when $d\ge 7$, in view of Lemma~\ref{lem:confdim}.

 Now, Theorem~\ref{thmgibbs:multi}, together with Proposition~\ref{prop:helpgibbs},
 implies that for a.e.\ $\blam\in B(0,1/4)^d$, the natural invariant measure for the IFS $\Fk^{\blam}$ is absolutely continuous with respect
to $\Lk^2$, as desired.
\end{example}

\subsection{Families with translations in the variable} Another class of IFS families is a (partial) generalization of the class from \cite[Proposition 7.2]{SSU1} from the real to complex variable case (``partial'' because here we do not deal with parabolic IFS's, only with hyperbolic ones).

Let $\ov X\subset \C$ be a convex compact set with nonempty interior, and let $Y\Subset \Int(X)$. We assume that $\phi:\ov X\to Y$ is a conformal map. Let $a_1,\ldots,
a_d\in \C$ be such that $\ov Y + a_j\Subset X$ for all $j\le d$. Then the IFS
$\Phi=\{\phi_1,\ldots,\phi_d\}$, given by
$$
\phi_j(z) = \phi(z+a_j),\ \ a_j\in \C,
$$
is well-defined on $\ov Y$.
Consider the ``small perturbation family''
$$
\Phi^{\small \blam} = \{\phi(z +a_1+ \lam_1),\ldots, \phi(z +a_d+ \lam_d)\},\ \ \ \mbox{where}\ \ \ \blam = (\lam_1,\ldots,\lam_d) \in U=B_\C(0,\eps)^d\subset \C^d,
$$
for $\eps>0$ sufficiently small, so that $\ov Y + a_j+\lam_j\Subset X$ for all $j\le d$.

For such families it will be useful to have a ``slicing version'' of the multiparameter transversality condition (MT).
This is a condition which  asserts that the conclusion of  the complex slicing lemma Lemma \ref{lemcomplexslicing} holds.

\begin{lemma} \label{lem:mpt2}
Suppose that $\|\phi'(z)\|_\infty = \sup_{z\in \ov X}|\phi'(z)| <\half$, and there exist $\theta\in [0,2\pi)$ and $\eta_1>0$, such that
\beq \label{eq:mpt2}
\re(e^{i\theta}\phi'(z)) > \eta_1,\ \ \ \mbox{for all}\ \ z\in \ov X.
\eeq
Then the family $\Phi^{\small \blam}$ on $Y$ 
satisfies the ``slicing version'' of the multiparameter transversality condition (MT) for $\blam\in U=B_\C(0,\eps)^d$, for $\eps>0$ sufficiently small
(such 
that the inequalities in the lemma persist for the perturbed functions).
\end{lemma}

\begin{proof}[Proof sketch]
We will show that for every $\blam_0\in U$ there exists $\eps_0>0$ such that $\ov B(\blam_0,\eps_0) \subset U$ and the following property holds. There exists
$C_T>0$ such that for every $\om,\tau\in \Om$
with $\om_1\ne \tau_1$, there exists a unit vector $\bbe\in \C^d$, such that for every $\bv\in (\C \bbe)^\perp$ and $\|\bv\|<\eps_0$, the one-parameter family
$$
\Phi^{\blam_0+\bv+ t\bbe},\ \ \ t\in J_\bv = B_\C\Bigl(0, \sqrt{\eps_0^2-\|\bv\|^2}\Bigr),
$$
satisfies
\beq \label{tran:ver2}
 \Lk^1\Bigl\{t\in J_\bv: \bigl|\Pi^{\blam_0+\bv+ t\bbe}(\om) - \Pi^{\blam_0+\bv+ t\bbe}(\tau)\bigr|\le r\Bigr\}\le C_T\cdot r,\ \ \ \mbox{for all}\ \ r>0
\eeq
In fact, we can choose $\bbe = \bbe_{\om_1}$ or $\bbe = \bbe_{\tau_1}$, where  $\bbe_k$ denotes the $k$-th coordinate unit vector in $\C^d$.
We emphasize that $C_T$ should be independent of $\om$ and $\tau$. 

This one-parameter transversality condition is different from that in Lemma~\ref{lemcomplexslicing},
but these conditions are equivalent, as shown in \cite[Lemma 10.7]{BSSS}.
Observe that 
\beq \label{eq:Pi}
\Pi^{\blam}(\om)  = \phi_{\om_1}\bigl(\lam_{\om_1} + \phi_{\om_2}(\lam_{\om_2} + \cdots ) \bigr) = \phi_{\om_1}\bigl(\lam_{\om_1} + \Pi^{\blam}(\sig\om)\bigr)
=\phi\bigl(a_{\om_1}+\lam_{\om_1} + \Pi^{\blam}(\sig\om)\bigr).
\eeq
Let $z_1 = a_{\om_1}+\lam_{\om_1} + \Pi^{\blam}(\sig\om)$ and $z_2 = a_{\tau_1}+\lam_{\tau_1} + \Pi^{\blam}(\sig\tau)$. By our assumptions, 
we have that $z_1, z_2\in X$, which is convex, so that we can write
$$
\phi(z_2) - \phi(z_1) =\int_{[z_1,z_2]}  \phi'(w)\,dw,
$$
where $[z_1,z_2]$ is the straight line segment, parametrized by 
$$
\gam(t)  = z_1 + (z_2-z_1)t,\ \ t\in [0,1].
$$
Therefore,
$$
\phi(z_2) - \phi(z_1) = (z_2-z_1)\cdot \int_0^1 \phi'(z_1 + (z_2-z_1)t)\,dt
$$
and
\begin{eqnarray*}
\left|\int_0^1 \phi'(z_1 + (z_2-z_1)t)\,dt\right| & = & \left|\int_0^1e^{i\theta} \phi'(z_1 + (z_2-z_1)t)\,dt\right| \\[1.1ex]
& \ge & \int_0^1 \re [e^{i\theta} \phi'(z_1 + (z_2-z_1)t)]\,dt \ge \eta_1>0,
\end{eqnarray*}
by \eqref{eq:mpt2}, hence
$$
|\phi(z_2) - \phi(z_1) |\ge \eta_1\cdot |z_2-z_1|.
$$
Combining this with \eqref{eq:Pi}, we obtain:
\beq \label{bum2}
\bigl|\Pi^{\blam}(\om) - \Pi^{\blam}(\tau)\bigr| \ge \eta_1\cdot \left|(\lam_{\om_1}  - \lam_{\tau_1}) + (a_{\om_1}-a_{\om_2}) + \Pi^{\blam}(\sig\om) -\Pi^{\blam}(\sig\tau)\right|
\eeq
Denote 
\beq\label{bum21}
E_{\om,\tau}^{\blam} := (\lam_{\om_1}  - \lam_{\tau_1}) + (a_{\om_1}-a_{\om_2})+\Pi^{\blam}(\sig\om) -\Pi^{\blam}(\sig\tau).
\eeq
We are going to demonstrate that
\beq \label{bum3}
\max\left\{\left|\partial_{\lam_{\om_1}} E_{\om,\tau}^{\blam}\right|, \left|\partial_{\lam_{\tau_1}} E_{\om,\tau}^{\blam}\right|\right\} \ge 
\frac{1 - 2{\|\phi'\|}_\infty}{1 - {\|\phi'\|}_\infty}>0,\ \ \ \mbox{for any}\ \ \blam\in U.
\eeq
This, together with \eqref{bum2}, will imply \eqref{tran:ver2}, in view of the equivalence of one-parameter transversality conditions in \cite[Lemma 10.7]{BSSS}.

We are going to use the Kronecker symbol $\delta_{j,k} =1$ or 0, depending on whether $j=k$ or not.
For any $j\le d$ and any $\blam\in U$ holds
\begin{eqnarray*}
\left|\partial_{\lam_j}\Pi^{\blam}(\sig\om)\right| &  = & \left|\bigl(\phi'(\lam_{\om_2} + a_{\om_2}+
\Pi^{\blam}(\sig^2\om)\bigr)\cdot \bigl(\delta_{\om_2,j} + \partial_{\lam_j}\Pi^{\blam}(\sig^2\om)\bigr)\right| \\
& \le & \|\phi'\|_\infty \cdot \left(\delta_{\om_2,j} + \bigl|\partial_{\lam_j}\Pi^{\blam}(\sig^2\om)\bigr| \right) \\
& \le & \cdots \ \ \le \sum_{\stackrel{\scriptstyle{n\ge 1}:}{\om_{n+1}=j}}{\|\phi'\|}_\infty^n,
\end{eqnarray*}
and a similar inequality holds for $\left|\partial_{\lam_j}\Pi^{\blam}(\sig\tau)\right|$. 
Thus, we obtain from \eqref{bum21}, using that $\om_1\ne \tau_1$ and ${\|\phi'\|}_\infty<\half$:
\begin{eqnarray*}
\left| \partial_{\lam_{\om_1}} E_{\om,\tau}^{\blam} - \partial_{\lam_{\tau_1}} E_{\om,\tau}^{\blam}\right| & \ge &
2 -\!\!\!\!\! \sum_{\stackrel{\scriptstyle{n\ge 1}:}{\om_{n+1}=\om_1}}{\|\phi'\|}_\infty^n -\!\!\!\!\! \sum_{\stackrel{\scriptstyle{n\ge 1}:}{\om_{n+1}=\tau_1}}{\|\phi'\|}_\infty^n
- \!\!\!\!\!\sum_{\stackrel{\scriptstyle{n\ge 1}:}{\tau_{n+1}=\om_1}}{\|\phi'\|}_\infty^n - \!\!\!\!\!\sum_{\stackrel{\scriptstyle{n\ge 1}:}{\tau_{n+1}=\tau_1}}{\|\phi'\|}_\infty^n \\
& \ge & 2 - 2\sum_{n\ge 1} {\|\phi'\|}_\infty^n \\
& = & 2\cdot \frac{1 - 2{\|\phi'\|}_\infty}{1 - {\|\phi'\|}_\infty}>0,
\end{eqnarray*}
and \eqref{bum3} follows. The lemma is proved.
\end{proof}

\begin{example}
We consider
$$
\phi(z) = -0.15 + \frac{2}{z+3}\,,
$$
so that the IFS will consist of linear fractional transformations (M\"obius maps). Define
$$
\ov X:=\bigl\{z\in \C:\ |z|\le 1,\ \re(z)\ge 0.15,\ |\arg z| \le \pi/6\bigr\}.
$$
\end{example}

\noindent First, we will verify that $\phi(\ov X)\Subset \Int(X)$. We have for $z=x+iy\in \ov X$:
$$
\phi(z) = -0.15 + 2\cdot \frac{x-iy+3}{|z+3|^2}.
$$
Thus, for $z\in \ov X$ we have
$$
\re(\phi(z)) = -0.15 + \frac{2(x+3)}{|z+3|^2}\ge -0.15+\frac{2\cdot 3.15}{4^2} > 0.24.
$$
Next,
$$
|\phi(z)|\le 0.15 + \frac{2}{|z+3|}\le 0.15 + \frac{2}{x+3} < 0.15 + \frac{2}{3.15}<0.8.
$$
Finally,
$$
|\arg\phi(z)| = \left|\arctan\frac{\im(\phi(z))}{\re(\phi(z))}\right| = \arctan\left(\frac{2y}{2(x+3)-0.15|z+3|^2}\right)\,.
$$
Note that $y=|z|\cos\theta\le \cos(\pi/6) = \half$, whereas
$$
2(x+3)-0.15|z+3|^2\ge 2\cdot 3.15 -  0.15\cdot 16 = 3.9.
$$
It follows  that $|\arg\phi(z)|\le \arctan (\frac{1}{3.9}) < \pi/12$. Thus, we can take
$$
\ov Y:= \bigl\{z\in \C:\ |z|\le 0.8,\ \re(z)\ge 0.24,\ |\arg z| \le \pi/12\bigr\}\Subset \Int(X),
$$
and the preliminary assumption of Lemma~\ref{lem:mpt2} will be satisfied.

It remains to verify the assumptions on $\phi'(z)=-\frac{2}{(z+3)^2}$.
We have for $z\in \ov X$:
$$
|\phi'(z)| = \frac{2}{|z+3|^2} \le \frac{2}{(x+3)^2} \le \frac{2}{3.15^2} < \half\,.
$$ 
Next,
$$
\re (-\phi'(z)) = \re \left(\frac{2\cdot(\ov z+3)^2}{|z+3|^4}\right) = \frac{2\cdot(|z|^2 + 6x + 9)}{|z+3|^4} >\frac{30}{16^2} = \frac{15}{128}=:\eta_1>0,
$$
so that \eqref{eq:mpt2} holds with $\theta = \pi$. This completes the verification of the assumptions of Lemma~\ref{lem:mpt2}.

Now we can define a (fixed) IFS on $\ov Y$:
$$
\Phi = \{\phi_1,\ldots,\phi_d\},\ \ \ \mbox{where}\ \ \phi_j(z) = \phi(z + a_j) = -0.15 + \frac{2}{z+3 + a_j},
$$
where $a_j\in \C,\ j=1,\ldots$, are such that $\ov Y + a_j \Subset \Int(X)$. Then the ``small perturbation'' family is
$$
\Phi^{\blam} = \{\phi_1(z+\lam_1),\ldots,\phi_d(z+\lam_d)\},
$$
where $\lam_j$ are sufficiently small to guarantee that $\ov Y + a_j  + \lam_j \Subset \Int(X)$, for $j\le d$. Denote by $U\subset \C^d$ the open set of such allowable
perturbations $\blam = (\lam_1,\ldots,\lam_d)$. Lemma~\ref{lem:mpt2} shows that the slicing version of the
(MT) condition holds for  sufficiently small perturbation family $\Phi^{\blam}$.

Our goal is to show that for $d$ sufficiently large the natural measure for the IFS $\Phi^{\blam}$ is absolutely continuous for a.e.\ $\lam\in U$.
To this end, we are going to use Lemma~\ref{lem:confdim}. We estimate for $z\in \ov Y$ and $j\le d$, so that $z+a_j + \lam_j\in X$:
$$
|\phi_j'(z)| = \frac{2}{|z+3+a_j + \lam_j|^2} \ge  \frac{2}{4^2} \implies |\phi_j'(z)|^2\ge \frac{1}{64}.
$$
Thus, by Lemma~\ref{lem:confdim}, the conformal dimension of $\Phi^{\blam}$ is greater than 2 whenever $d\ge 65$. 
Applying Theorem~\ref{thmgibbs:multi}, together with Proposition~\ref{prop:helpgibbs}, we
obtain the desired: the natural measure for the IFS $\Phi^{\blam}$ is absolutely continuous,  with an $L^2$-density, for a.e.\ $\lam\in U$.



\bigskip

\subsection*{Acknowledgements}  We are grateful to Bal\'{a}zs B\'{a}r\'{a}ny and Adam \'{S}piewak for helpful discussions and valuable comments.

	\bibliographystyle{amsplain}


 \end{document}